\documentclass[11pt,oneside,openany]{book}
\usepackage[letterpaper,left=1.12in,right=1.12in,top=1.07in,bottom=1.03in,headheight=16pt,headsep=18pt]{geometry}
\usepackage[T1]{fontenc}
\usepackage{amsmath,amsthm,amssymb,mathtools}
\usepackage[tt=false,semibold]{libertine}
\usepackage[libertine,timesmathacc,smallerops]{newtxmath}
\usepackage[lining,scaled=.8]{FiraMono}
\usepackage[cal=boondox,frak=euler]{mathalpha}
\usepackage{microtype,xcolor,enumitem}
\usepackage{booktabs,titlesec,fancyhdr,array,tabularx}
\definecolor{ink}{RGB}{28,74,98}
\usepackage[unicode,colorlinks,linkcolor=ink,citecolor=ink,urlcolor=ink,bookmarksnumbered]{hyperref}
\usepackage{bookmark}

\setlist{leftmargin=*,topsep=4pt,itemsep=2pt,parsep=1pt}
\allowdisplaybreaks[1]
\numberwithin{equation}{section}

\theoremstyle{plain}
\newtheorem{thm}{Theorem}[section]

\newtheorem{prop}[thm]{Proposition}
\newtheorem{lem}[thm]{Lemma}

\newtheorem{cor}[thm]{Corollary}
\newtheorem{mainthm}{Theorem}

\theoremstyle{definition}

\newtheorem{ex}[thm]{Example}
\newtheorem{rem}[thm]{Remark}

\titleformat{\chapter}[display]
  {\normalfont\bfseries\raggedright}
  {\small\color{ink}\MakeUppercase{\chaptertitlename}\enspace\thechapter}
  {7pt}{\huge}
\titlespacing*{\chapter}{0pt}{-16pt}{18pt}
\titleformat{\section}{\Large\bfseries\raggedright}{\thesection}{.65em}{}
\titlespacing*{\section}{0pt}{16pt plus 3pt minus 3pt}{6pt}
\titleformat{\subsection}{\large\bfseries\raggedright}{\thesubsection}{.6em}{}
\titlespacing*{\subsection}{0pt}{11pt plus 2pt minus 2pt}{4pt}

\newcommand{\F}{\mathbf F}
\newcommand{\C}{\mathbf C}
\newcommand{\R}{\mathbf R}
\newcommand{\Z}{\mathbf Z}

\newcommand{\cO}{\mathcal O}

\newcommand{\fp}{\mathfrak p}

\newcommand{\bk}{k}
\newcommand{\ol}{\overline}

\newcommand{\GL}{\mathrm{GL}}

\newcommand{\Mat}{\operatorname{Mat}}

\newcommand{\bG}{\mathbf G}

\newcommand{\bH}{\mathbf H}

\newcommand{\bM}{\mathbf M}

\newcommand{\bA}{\mathbf A}

\newcommand{\bT}{\mathbf T}

\newcommand{\g}{\mathfrak g}

\newcommand{\avec}{\mathfrak a}

\newcommand{\Hom}{\operatorname{Hom}}
\newcommand{\End}{\operatorname{End}}

\newcommand{\Ind}{\operatorname{Ind}}
\newcommand{\cind}{\operatorname{c\!-\!Ind}}
\newcommand{\Stab}{\operatorname{Stab}}
\newcommand{\Irr}{\operatorname{Irr}}
\newcommand{\Fix}{\operatorname{Fix}}

\newcommand{\Lie}{\operatorname{Lie}}
\newcommand{\Gal}{\operatorname{Gal}}
\newcommand{\gr}{\operatorname{gr}}

\newcommand{\tr}{\operatorname{tr}}
\newcommand{\Tr}{\operatorname{Tr}}
\newcommand{\diag}{\operatorname{diag}}
\newcommand{\Span}{\operatorname{span}}
\newcommand{\depth}{\operatorname{depth}}

\newcommand{\Supp}{\operatorname{Supp}}

\newcommand{\id}{\operatorname{id}}

\newcommand{\vol}{\operatorname{vol}}
\newcommand{\Tan}{\operatorname{Tan}}

\newcommand{\norm}[1]{\mathrm{N}_{#1}}

\newcommand{\half}{\tfrac12}

\newcommand{\nr}{\mathrm{nr}}

\newcommand{\Endsp}{E^{\rm last}}
\newcommand{\Cdir}{\mathcal C}

\newcommand{\cE}{\mathcal E}

\newcommand{\cB}{\mathcal B}

\newcommand{\cH}{\mathcal H}

\newcommand{\JJ}{\mathcal J}

\newcommand{\one}{\mathbf 1}

\newcommand{\sympV}{\mathsf{V}}

\newcommand{\arx}[1]{\href{https://arxiv.org/abs/#1}{\texttt{arXiv:#1}}}

\newcommand{\paperheader}[2]{%
\thispagestyle{empty}%
\begin{center}
\vspace*{12pt}
{\fontsize{25}{29}\selectfont\bfseries #1\par}
\vspace{16pt}
{\large #2\par}
\end{center}
\vspace{10pt}\noindent{\color{ink}\rule{\linewidth}{.5pt}}\par\medskip
\noindent\textsc{Abstract.}\enspace}

\newcommand{\introchapter}{%
\chapter*{Introduction}%
\phantomsection\label{I:intro}%
\markboth{Introduction}{}%
\addcontentsline{toc}{chapter}{Introduction}}

\newcommand{\BB}{\mathcal B^{\mathrm e}}
\newcommand{\s}{\mathfrak s}
\newcommand{\xto}{\xrightarrow{\ \sim\ }}
\newcommand{\pd}{\operatorname{pd}}
\newcommand{\Rep}{\operatorname{Rep}}
\newcommand{\Tor}{\operatorname{Tor}}
\newcommand{\Ch}{\operatorname{Ch}}
\newcommand{\T}{\mathcal T}
\newcommand{\Kref}{K_{\mathrm{ref}}}
\newcommand{\iso}{\xrightarrow{\ \sim\ }}

\newcommand{\orline}{\operatorname{or}}
\newcommand{\cS}{\mathcal S}
\newcommand{\cP}{\mathcal P}
\newcommand{\cD}{\mathcal D}
\newcommand{\cW}{\mathcal W}

\hypersetup{pdftitle={Construction of types},
  pdfauthor={Jiu-Kang Yu and Jun Yu}}
\usepackage{needspace}
\begin{document}
\paperheader{Construction of types}{Jiu-Kang Yu \quad and \quad Jun Yu}
Let $G$ be the group of rational points of a connected reductive
group over a nonarchimedean local field. We construct types for
all Bernstein components of $G$ by the same method that gives
the refined inducing pairs for supercuspidal representations.
We start with a point of the enlarged building and a path of
representations of its positive filtration groups. The directions
having a unique opposite in the residual link determine a Levi
subgroup up to conjugacy by the first positive filtration group.
We give a single fixed space condition for choosing the residual
representation. In the supercuspidal case we obtain the compact
constituents of the refined inducing pairs. When the center is
compact we obtain the pairs themselves.

We prove that every compact constituent of a refined inducing
pair in a Levi subgroup occurs as the Levi part of a cover
obtained by this construction. The cover works for all parabolic
subgroups with that Levi factor. We give an example in $\GL_4$
where the larger canonical type in the Levi admits no cover.
When opposite jumps coincide, we describe the subspace of
the path space that gives the cover.

For tame data with the full initial compact fixer we recover
the Kim--Yu pair at the given embedding. Conversely, in each
component admitting such data the two families of covers
coincide up to conjugacy. We give a necessary and sufficient
condition for the whole path space to give the prescribed cover
once the Levi subgroup has been recovered. Only the new root
spaces at each half-depth enter this condition. In general it
is strictly weaker than Kim--Yu genericity.

For every smooth representation we determine the images of
the costalks under Jacquet projection at every level. We recover the
terminal cosheaf in a Bernstein component from the types on
chambers of a flat. Its augmented cellular complex resolves the
corresponding summand of the representation by projectives.
For irreducible representations the length is optimal and equals
the dimension of the split center of the Levi subgroup.

\vfill
\noindent\small S.~Nie~\cite[Theorem~1.2]{N} proved the existence of
types and simultaneous covers for all Bernstein components.
Here we prescribe the type in the Levi subgroup. Our proofs
use the results of \cite{YYsc} on the canonical cosheaves of
M.~H.~Weissman~\cite{Wei} and are independent of~\cite{N}.\par
\normalsize
\clearpage
\tableofcontents

\introchapter

A feature of the construction of tame types is that one can use
the construction of tame supercuspidal representations almost
without change. Compare \cite[\S4 and Remark~15.4]{Yu} with
\cite[\S7.4 and the proof of Theorem~7.5]{KY}. Can one do the same
for the construction of supercuspidal representations in
\cite{YYsc}, without any hypotheses on ramification or residue
characteristic?

We obtain such a construction in Theorem~\ref{main:A} and
prescribe the type in the Levi subgroup in Theorem~\ref{main:B}.
In the tame case we can go back to the original pairs of
Kim and Yu. Theorem~\ref{main:C} identifies the subgroup and
its representation at the given point, and explains which of
the walls excluded by genericity require a change of space.

At a point $x$ of the enlarged building consider an irreducible
representation of the first positive Moy--Prasad group $G_{x,0+}$
satisfying opposition, as defined below. By \cite[Theorem~5.3.1]{YYsc},
it occurs in the canonical inducing space of a supercuspidal
representation at the image of $x$ if and only if \emph{no
direction in its residual link has a unique opposite}. What should we do if there are such
directions?

Our answer is to retain precisely these directions in completing
the representation. They form the unit sphere of a vector space
$V$. In a suitable apartment we will have
\[
                         V=\avec_M/\avec_G ,
\]
where $\avec_H$ denotes the space of real cocharacters of the
maximal split central torus of $H$. This determines a Levi subgroup
$M$ up to a specified conjugacy. The condition on the remaining
directions will turn out to be exactly the condition for a
supercuspidal completion in $M$.

\section*{One construction for supercuspidal representations and types}
\phantomsection\addcontentsline{toc}{section}{One construction for supercuspidal representations and types}

Let $\bG$ be a connected reductive group over a nonarchimedean
local field $F$ and put $G=\bG(F)$. All representations are
smooth and complex. Fix a point $x$ in the enlarged building
$\BB(G)$ and put
\[
             K_x=\Stab_G(x),\qquad N=G_{x,0+}.
\]
We take directions in the link of the image $\bar x$ in the
reduced building. Write $U_b$ for the unipotent radical defined by
a ray extending a unit germ $b$. Our sign is such that the
filtration groups on $U_b$ increase along the ray. We identify two unit-speed rays
from $\bar x$ if they agree on an initial interval of positive
length. The group $N$ is the pro-unipotent radical of the connected
parahoric at $\bar x$.

Write $\Irr H$ for the isomorphism classes of irreducible
representations of $H$. Choose $\tau\in\Irr N$ satisfying opposition. Thus for every
$t>0$ each member of
\[
                 X_t=\{b:\tau^{G_{x,t}\cap U_b}\ne0\}
\]
has an opposite in $X_t$. Two directions are opposite if they
are negatives in a common tangent apartment. The residual link
$X=X_{0+}$ is obtained by using $N$ in the test. Let $V$ be
the cone on the directions with a unique opposite in $X$, with
the origin included, and put
\[
                     S=\Fix_{K_x}(V)
\]
for the pointwise fixer on germs. In particular $N\subseteq S$.

Choose $\sigma\in\Irr S$ whose restriction to $N$ contains
$\tau$ and which satisfies
\begin{equation}\label{intro:rule}
 \boxed{\quad
      \{b:\sigma^{S\cap U_b}\ne0\}
           =\{b\in V:\|b\|=1\} .\quad}
\end{equation}
Both tests are independent of the extension of $b$, since the
radicals are $N$-conjugate and $N\subseteq S$
(\S\ref{sec:opposition}). Existence of $\sigma$ and an
equivalent test on a finite multiplicity space are proved in
\cite[Theorem~5.9.2]{YYsc}. Here we will also obtain existence
from supercuspidal completion in the Levi subgroup.

Choose a path $\gamma$ above $\tau$. This means following
irreducible constituents on successive distinct positive
filtration groups down to a group in the kernel of $\tau$.
Let $L=\sigma[\gamma]$ be the intersection of the full isotypic
spaces in $\sigma$ for the successive classes of $\gamma$. Put
\[
                 J=\Stab_S(\gamma),\qquad
                 \lambda(j)=\sigma(j)|_L\quad(j\in J).
\]
The translates of $L$ are the distinct path summands of
$\sigma$. In particular $\Ind_J^S\lambda\simeq\sigma$
(\S\ref{sec:choice}). The question is which component this
pair detects and when it already gives a cover.

Recall that a type for a Bernstein component consists of a compact
open subgroup and an irreducible representation of it occurring
in exactly the irreducible representations in that component.
We write $[M,\rho]_G$ for the inertial class of a supercuspidal
pair, up to $G$-conjugacy and unramified twisting in $M$, and
also for its component. We use covers in the sense of
Bushnell and Kutzko \cite[\S\S7--8]{BK}. By a simultaneous cover
we mean a single pair satisfying the cover conditions for every
parabolic with the given Levi factor. See Theorem~\ref{main:B}
for the factorization and restriction conditions and
\S\ref{sec:unit} for the Hecke algebra condition.

Let $(K,\rho_K)$ be a refined inducing pair in a Levi subgroup
as in \cite[Theorem~2.1.1]{YYsc}, and let $A$ be the maximal
compact subgroup of $K$.
We call $(A,\xi)$ a \emph{compact refined type} if $\xi$ is
an irreducible constituent of $\rho_K|_A$.

\begin{mainthm}[Common construction]\label{main:A}
For every $x$ and every $\tau$ satisfying opposition there is a
$\sigma$ satisfying \eqref{intro:rule}. For every such choice and
every path $\gamma$ above $\tau$ the following hold.
\begin{enumerate}[label=\textup{(\roman*)}]
\item Both $(S,\sigma)$ and $(J,\lambda)$ are types for a single
component $[M,\rho]_G$. In an apartment realizing $V$, take the
Levi subgroup whose roots are the roots vanishing on $V$. Then
$V=\avec_M/\avec_G$ and the ambiguity in $M$ is conjugation by $N$.
Every component occurs as the data vary.
\item The component is supercuspidal if and only if $V=0$.
In this case $(J,\lambda)$ is a compact refined type of
$G$. If the center of $G$ is compact, $(J,\lambda)$ itself
is the refined inducing pair and
$\cind_J^G\lambda$ is irreducible supercuspidal.
\item Suppose $V\ne0$. Choose a unit vector $v\in V$ on which
no root nonzero on $V$ vanishes. It has a ray extension with
radical $U$ such that $L_0=L^{J\cap U}\ne0$. For any such
extension take
\[
      J_0=\Stab_J(L_0),\qquad
      \lambda_0(j)=\lambda(j)|_{L_0}\quad(j\in J_0).
\]
After choosing the representative of $M$ compatibly with the
path and $U$, this is a simultaneous cover of a compact refined
type of $\rho$. Moreover $\Ind_{J_0}^J\lambda_0\simeq\lambda$.
\end{enumerate}
\end{mainthm}

We call the operation in \textup{(iii)} a \emph{polarization}. The
choice of a ray matters here since $J$ need not contain $N$.
There is a simple way to construct covers without ever taking
a proper subspace. Require that for some such $v$ and extension,
$J\cap U$ act trivially on $L$. This condition is empty for
$V=0$. Even with this requirement every Bernstein component
occurs. We can in fact prescribe the type to be covered.

\section*{Prescribing the Levi part}

Fix an $F$-Levi subgroup $\bM$ of $\bG$, let $M=\bM(F)$, and
fix an irreducible supercuspidal representation $\rho$ of $M$.
Put $\s=[M,\rho]_G$.

Choose a refined inducing pair $(\Kref,\kappa)$ for $\rho$ in the sense
of \cite[Theorem~2.1.1]{YYsc}. Let $A$ be the maximal compact
subgroup $\Kref^{\mathrm b}$ of $\Kref$ and choose
\[
              \xi\in\Irr A,\qquad \Hom_A(\xi,\kappa)\ne0 .
\]
Then $(A,\xi)$ is a type for $[M,\rho]_M$
\cite[Corollary~2.1.2]{YYsc}.

For $P=MU$ let $\delta_P(m)$ be the factor by which conjugation
by $m\in M$ multiplies Haar measure on $U$. Write
$r_P^G Y=\delta_P^{-1/2}\otimes Y_U$ for normalized Jacquet
restriction, and $j_P$ for the projection on vectors. Thus
$j_P(Y(m)y)=\delta_P(m)^{1/2}(r_P^G Y)(m)j_P(y)$ for $m\in M$.

\begin{mainthm}[Prescribed covers]\label{main:B}
For every choice of $(\Kref,\kappa)$ and $\xi$ as above there
is a choice in Theorem~\ref{main:A} for which the pair
$(J,\lambda)$ itself is an $\s$-type and a cover of $(A,\xi)$.
Each chamber of the flat over the canonical Levi point gives such
a choice. We specify the subdivision defining the chambers in
Lemma~\ref{lem:subdivision}.
In particular
\[
                  J\cap M=A,\qquad \lambda|_A\simeq\xi .
\]
For every parabolic $P=MU$ with opposite $\bar P=M\bar U$,
\[
       J=(J\cap\bar U)A(J\cap U),\qquad
       \lambda(J\cap U)=\lambda(J\cap\bar U)=1 .
\]
For every smooth $G$-module $Y$, Jacquet projection induces
a natural isomorphism
\[
       \Hom_J(\lambda,Y)\xto
       \Hom_A(\lambda|_A,r_P^G Y),\qquad f\longmapsto j_Pf .
\]
\end{mainthm}

There is no restriction on the characteristic of $F$ or its
residue field, or on ramification. Taking one cuspidal pair
in each inertial class gives types for all Bernstein components.
Nie~\cite[Theorem~1.2]{N} has proved this existence theorem,
including the simultaneous cover property and the Jacquet
isomorphism for all smooth modules. In his construction a compact
representation $\eta$ of a point fixer $D$ in $M$ is given, and
the Levi part of the cover induces $\eta$ \cite[Lemma~13.1]{N}.
We prescribe the subgroup of $D$ and the representation on it
before constructing the cover. The distinction is necessary.
In the example of \S\ref{sec:twelve} all six components with
Levi subgroup $\GL_2(F)\times\GL_2(F)$ exhibit this obstruction.
The compact type on $D$ admits no cover in $\GL_4(F)$, although
its refinement does (Proposition~\ref{prop:nocover}).
We make no assertion of uniqueness of the cover.

Bushnell and Kutzko construct semisimple types from simple
types \cite[\S\S1.3--1.5]{BKsemi}. For general linear groups
the prescribed inducing pair in the Levi subgroup is identified
with the extended maximal simple type in
\cite[Theorems~3.7.1 and 3.8.2]{YYsc}. For tame generic cuspidal
data in odd residue characteristic the comparison with Yu's
inducing pair is \cite[Theorem~3.4.1]{YYsc}. We next compare the
covers in the ambient group.

\section*{Comparison with Kim--Yu}
\phantomsection\addcontentsline{toc}{section}{Comparison with Kim--Yu}

In the tame case, do we recover the pairs constructed by Kim and
Yu? Which of their conditions on the embeddings are needed to
use the whole path space? To answer the second question we
separate the roots already present at a given step from those
appearing at the next step.

Use the hypotheses and the original construction of
Kim and Yu \cite[\S\S2.3 and 7]{KY}, with the same final character
on both sides. We specify the convention for this character in
\S\ref{ky:setup}. Let $M^0$ be the initial Levi subgroup of $G^0$.
Take the full compact fixer $D_0$ of the initial point in the
enlarged building of $M^0$. Write
\[
  G^0\subsetneq\cdots\subsetneq G^d=G,\qquad
  M^i=Z_{G^i}(\bA_{M^0}),\qquad M^d=M,\qquad s_i=r_i/2\quad(i<d),
\]
where $\bA_M=\bA_{M^0}$ is the maximal split central torus of
$\bM$ and $r_i$ is the depth of the $i$th generic character.
For $\g^i=(\Lie\bG^i)(F)$ and the image $x$ of the initial point put
\begin{equation}\label{intro:kygrade}
 E_i(x)=\gr_{x,s_i}\bigl((\g^{i+1}/\g^i)_{\ne0}\bigr).
\end{equation}
Here we take the sum of the nonzero $\bA_M$-weight spaces
before taking the Moy--Prasad grade at $s_i$, with its quotient
filtration as in \S\ref{ky:setup}. This is the part of the
Heisenberg space at step $i+1$ contributed by the two radicals.
Write $(A,\xi)$ for the Kim--Yu pair in $M$ obtained from the
restricted datum. Write $(K^d,\rho_d)$ for their final pair
in $G$. We use the convention $(J_0,\lambda_0)=(J,\lambda)$
if $M=G$.

\needspace{20\baselineskip}
\begin{mainthm}[Comparison with Kim--Yu]\label{main:C}
\leavevmode
\begin{enumerate}[label=\textup{(\roman*)}]
\item At the given Kim--Yu embedding there is a choice in
Theorem~\ref{main:A} giving the Kim--Yu pair itself,
\[
               J=K^d,\qquad \lambda\simeq\rho_d.
\]
It covers $(A,\xi)$, which is a compact refined type in $M$.
\item Keep the Levi data fixed and vary the embeddings, allowing
nongeneric points. Lift the path of $(A,\xi)$ as in
\S\ref{ky:path}. Then $V=\avec_M/\avec_G$ in the given
apartment if and only if
the embedding for $M^0\subset G^0$ is $0$-generic.
When this holds, the index of the subgroup giving the cover is
\[
       [J:J_0]=\frac{\dim L}{\dim\xi}
          =q^{\frac12\sum_{i<d}\dim_{\bk} E_i(x)},
\]
where $\bk$ is the residue field and $q=|\bk|$. Thus the
whole space gives the cover exactly when all $E_i(x)$ vanish.
\item In any component admitting such a Kim--Yu datum, the
Kim--Yu pairs with the full initial compact fixer are, up to
$G$-conjugacy, exactly the covers given by
Theorem~\ref{main:A}, including those obtained by polarization.
\end{enumerate}
\end{mainthm}

Kim--Yu genericity at $s_i$ excludes every jump outside $M^{i+1}$
in $G^{i+1}$. A root space already in $\g^i$ can jump at $s_i$
without contributing to $E_i(x)$. Thus the condition can be
weakened, even in the formulas of \cite[\S7.4]{KY}. In
Example~\ref{ex:kygl3} we compare two points for $\GL_3$ at
which genericity fails. The indices are $1$ and $q$.

We prove Theorem~\ref{main:C} in \S\ref{sec:ky}. The comparison
at a given point uses the pure lift of Lemma~\ref{lem:pure}
at \emph{each} positive filtration group. For the converse in \textup{(iii)}, one
uses the uniqueness of the refined inducing data in the Levi
subgroup and moves the point a little in its central flat.
The smaller initial subgroups allowed in \cite[\S7.1]{KY}
are treated in \S\ref{ky:smaller}. When $\bG$ splits tamely
and $p$ is odd and prime to the order of its absolute Weyl group,
\textup{(iii)} applies to every component by
\cite[Theorem~7.12]{Fin}.

\section*{Recovering and prescribing the Levi subgroup}

Starting with $x,\tau$ as in Theorem~\ref{main:A}, realize
$V$ in an apartment. Take opposite regular directions in $V$ if
$V\ne0$ and let $P=MU$, $\bar P=M\bar U$ be the associated
opposite parabolics. For $V=0$ take $P=\bar P=G$. The two fixed
spaces of $\tau$ for $N\cap U$ and $N\cap\bar U$ afford the same
irreducible representation $\theta$ of $N\cap M$.

Let $\Cdir_{0+}$ denote the cone on the residual link, with
the origin included. The local comparison near either direction
extends to the equality
\[
       \Cdir_{0+}^G(x,\tau)=V\times\Cdir_{0+}^M(x_M,\theta)
\]
(Proposition~\ref{prop:product}). Here $x_M$ maps to $x$ under
a compatible embedding. The point is that every admitted
direction lies on a sphere containing the chosen direction
\emph{and its specified opposite}. The Levi link therefore has no
direction with a unique opposite. Comparing the normalized
intertwiners on the two links identifies \eqref{intro:rule}
with the supercuspidal test in $M$. This proves existence and
recovers a compact type in $M$ (Theorem~\ref{thm:residual}).

Conversely start from the pair prescribed in
Theorem~\ref{main:B}. Choose a point $\bar x_M$ of the canonical orbit of $\rho$ in the
reduced building $\cB_M$ and let $W=W_\rho(\bar x_M)$ be its
inducing space. Consider the chain of distinct Moy--Prasad
groups from $M_{x_M,0+}$ through $M_{x_M,r+}$, where $x_M$
lifts $\bar x_M$ to the enlarged building and $r=\depth\rho$.
Choose an irreducible class at each group so that
the corresponding isotypic spaces in $W$ have nonzero intersection.
This list of classes is a path $\mu$. Write $W[\mu]$ for
the intersection. In the fixer $M_{[\bar x_M]}$ of the reduced
point, take the stabilizer of $\mu$. This subgroup and its
action on $W[\mu]$ give the refined inducing pair
(\S\ref{sec:three}). By the conjugacy in \cite[Theorem~2.1.1]{YYsc}
we may choose the point and path together to realize the
prescribed $(\Kref,\kappa)$.

Use the enlarged building $\BB(G)$. The points over $\bar x_M$
in $\BB(M)$ give a flat $\Pi$ in $\BB(G)$ under a compatible
embedding. Its direction space is $\avec_M=X_*(\bA_M)\otimes\R$,
where $\bA_M$ is the maximal split central torus of $\bM$. Write
$d_M=\dim\avec_M$. The pointwise fixer of $\Pi$ in $M$ is
$D=M_{[\bar x_M]}^{\mathrm b}$. Start with a copy of $\xi$ in
$W[\mu]$. Its $D$-span affords $\eta=\Ind_A^D\xi$
(Lemma~\ref{lem:input}).

Fix opposite parabolics $P=MU$ and $\bar P=M\bar U$ for this
prescribed Levi. At $x\in\Pi$ put $N=G_{x,0+}$ and $S_M=ND$. We will see when $S_M$ is the
group $S$ obtained from the link. By
Lemma~\ref{lem:pure} there is a unique isomorphism class of
irreducible representations $\Lambda$ of $S_M$ whose two opposite
fixed spaces for $N\cap U$ and $N\cap\bar U$ afford $\eta$.
It is independent of $P$. Apply the same operation to the
individual terms of the path. Lemma~\ref{lem:path} shows that the resulting
path $\gamma$ occurs in $\Lambda$. It has one term for each
distinct group from $N$ through $G_{x,r+}$, even when consecutive
groups have the same intersection with $M$.

Here is the use of the flat. As $x$ moves in $\Pi$ the Levi
filtration does not change. For any given $P$, two levels
coming from opposite radicals have slopes of opposite signs
in a direction defining $P$. We can therefore arrange that
at each positive jump at least one of the two radical factors
stays unchanged, simultaneously for all $P$. The exceptional loci
are contained in a locally finite arrangement of hyperplanes.
We call the relatively open cells of dimension $d_M$ in a
subdivision as in Lemma~\ref{lem:subdivision} its chambers.
Their set is denoted by $\Ch(\Pi)$.

For $x$ in a chamber $C$ let $J_C$ be the stabilizer of $\gamma$
in $S_M$ and $\lambda_C$ its action on the intersection of the isotypic
spaces along $\gamma$. These are the pairs of Theorem~\ref{main:B}.

At such a point the common construction recovers the prescribed
flat directions and the pure lift $\Lambda$ as its $\sigma$
(Proposition~\ref{prop:recover}).
The two procedures give the same pair, including the action
on the prescribed space. To see the role of genericity
let $\sympV_\gamma,\sympV_\mu$ be the symplectic spaces of the two
paths as in \cite[Theorem~2.4.1]{YYsc}. At any point of the flat
there is a natural orthogonal decomposition
\[
             \sympV_\gamma=\sympV_\mu\perp(\sympV^-\oplus\sympV^+),
\]
where the last two spaces are totally isotropic and in perfect
duality. The dimension of the path space is $|\sympV^+|\dim\xi$.
At a chamber point $\sympV_\mu=\sympV_\gamma$, just as in the
comparison of the Heisenberg spaces in \cite[Theorem~7.5]{KY}.
On a wall suppose that the initial lifted class still gives
$V=\avec_M/\avec_G$. Then the path space at a nearby chamber
point in the direction of $P$ identifies with $L^{J\cap U}$,
even if the first positive filtration group changes
(Proposition~\ref{prop:move}). For these matched paths the
original pair covers $(A,\xi)$ exactly when the two symplectic
spaces agree (Corollary~\ref{cor:exact}). For the Jacquet map
when they differ, see Corollary~\ref{cor:restriction}.

\section*{Jacquet projection and the terminal cosheaf}

By a cellular cosheaf we mean spaces attached to the relatively
open cells of a subdivision and maps from each cell to its faces,
compatible with composition and identities. The costalk at a
point is the space on the cell containing it. The support is
the union of the cells with nonzero costalk. We use equivariant
cosheaves, with the group acting by transport of these spaces
compatibly with the face maps.

For an irreducible representation $\pi$ let $\T^G(\pi)$ be the
pullback to $\BB(G)$ of the last cosheaf in the canonical
sequence of \cite[Theorem~1.1.1]{YYsc}. Its costalk at $x$ is
a subspace of $\pi$.
The local criterion of \cite[Theorem~2.7.1]{YYsc} describes this
space as the sum of the full isotypes of certain irreducible
representations of $G_{x,0+}$. The same prescription defines
$\T^G(Y)$ for any smooth $Y$, with inclusions as maps to faces
(Proposition~\ref{local:extension}).

For $P=MU$, let $q_P:\BB(G)\to\BB(M)$ be retraction along $U$.
Thus $q_P(x)$ is the unique point of the embedded building of
$M$ in the $U$-orbit of $x$, viewed in $\BB(M)$
(Lemma~\ref{local:retract}). We let $P$ act on $\BB(M)$
through $M$, and inflate $\delta_P$ to $P$ in the same way.

\begin{mainthm}\label{main:D}
Let $Y$ be smooth and $j:Y\to W'$ the composite of Jacquet
projection and an $M$-quotient $r_P^G Y\twoheadrightarrow W'$.
Then
\[
                j(\T_x^G(Y))=\T_{q_P(x)}^M(W')
                     \quad (x\in\BB(G)).
\]
On a common subdivision this gives an epimorphism of
$P$-equivariant cosheaves
\[
       \delta_P^{-1/2}\otimes\T^G(Y)|_P
                     \ \twoheadrightarrow\ q_P^*\T^M(W').
\]
For $\pi$ irreducible in the component of $\s=[M,\rho]_G$,
\[
              \Supp\T^G(\pi)=G\Pi,\qquad
              \dim\Supp\T^G(\pi)=d_M .
\]
The flats of dimension $d_M$ in this support are precisely
the translates of $\Pi$.
\end{mainthm}

There is also a numerical consequence at every level.
In the reduced buildings the support dimensions for $\pi$ are
those for $\rho$ increased by $d_M-d_G$. Thus their lists of
retained levels agree except for a possible extra zero for
$\pi$ (Corollary~\ref{cor:depth} and the rule following it).

Theorem~\ref{main:D} concerns the whole costalk, and the map
can have a kernel (Example~\ref{local:kernel}). Its proof
comes in two stages. Chapter~\ref{ch:local} proves the inclusion
from left to right for every $W'$, equality for admissible $W'$,
and the assertion on supports. This suffices for the proof of
Theorem~\ref{main:B}. In Chapters~\ref{ch:detect} and~\ref{ch:covers}
we first prove the cover theorem for the chamber pairs. The
comparison of paths in Chapter~\ref{ch:paths} will then finish
the proof of Theorem~\ref{main:A}.

Indeed over a relatively open subset of $\Pi$ the same $\Lambda$-isotype
belongs to every costalk. Suppose its image in a supercuspidal
Jacquet quotient for a parabolic with Levi $L$ is nonzero.
After a change of apartment this open set projects to a discrete
orbit in the reduced building of $L$, giving $\avec_M\subseteq
\avec_L$. The fixed space rule \eqref{intro:rule} gives the reverse
inclusion
(Lemma~\ref{lem:detect}). We can now count the contributing
orbits in a parabolically induced representation and apply the
geometric lemma (Proposition~\ref{prop:count}). This gives the
Jacquet isomorphism on simple modules. The compact reciprocity
square \eqref{eq:square} passes to the prescribed pair, and a
single positive element suffices to pass to arbitrary modules
(Theorem~\ref{thm:all}).

After constructing the covers we apply Theorem~\ref{thm:all}
in stages. Every Jacquet vector then has a lift fixed by
any prescribed compact subgroup of the opposite radical
(Proposition~\ref{rec:all}). This proves the equality in
Theorem~\ref{main:D} for arbitrary $W'$. In fact, for every
$s\ge0$ we obtain
\[
           j(E^G_{Y,x}(s))=E^M_{W',q_P(x)}(s),
\]
where $E^G_{Y,x}(s)$ is the costalk at level $s$ defined in
\eqref{app:costalk}. For $\pi$ irreducible in the component of
$[M,\rho]_G$, its support at each level is the union of the
$G$-translates of the support for $\rho$ at the same level
(Theorem~\ref{app:image}).

\section*{Recovering the costalks}

The support alone does not determine the component. Even a
single character of $G_{x,0+}$ in a terminal costalk can occur
in several components with different Levi subgroups. In
\S\ref{sec:twelve} we give an example for $\GL_4$ in which
there are twelve components. At that point the common rule
selects six of them. What do the covers tell us about
the costalks, in particular at the points passed over in
constructing them?

By the Bernstein decomposition \cite{BD} a smooth module $Y$
is the direct sum of its summands $Y_\s$ in the respective
components. Denote by $Y[\lambda_C]$ the sum of all copies of
$\lambda_C$ in $Y$. This space belongs to $Y_\s$ by
Corollary~\ref{cor:generator}. Keep the same compact constituent $\xi$ for all the chambers.

\begin{mainthm}\label{main:E}
For every smooth $G$-module $Y$ the terminal cosheaf of $Y_\s$
is given by
\[
         \T_x^G(Y_\s)=
         \sum_{\substack{C\in\Ch(\Pi),\ g\in G\\x\in g\ol C}}
                       Y(g)Y[\lambda_C] .
\]
The sum is taken inside $Y$. The formula is natural in $Y$
and respects the maps to faces.
\end{mainthm}

The inclusion from right to left follows by passing to faces.
For the other inclusion we must find enough types near $x$. Starting with an irreducible
summand under the compact fixer at $x$, we find a parabolic with
Levi subgroup as small as possible for which the radical fixed
space survives. The first interval of a segment from $x$ then
supplies a chamber whose type occurs in that summand. The
ambient component determines which Levi data to use, up to
conjugacy and unramified twist.

There are two ways of using the chambers. Keeping separate copies
of a fixed type indexed by $gJ_C\in G/J_C$, each supported
on $g\ol C$, gives
a cosheaf whose zeroth homology is a projective generator
(Proposition~\ref{rec:labeled}). Adding
the spaces in $Y$ as in Theorem~\ref{main:E} imposes relations.
With this second choice we obtain the following consequence
(Theorems~\ref{resol:complex} and \ref{resol:sharp}).

\medskip
\noindent\textbf{Corollary.}\enspace
\emph{The augmented cellular complex of $\T^G(Y_\s)$ with finite
supports is a functorial projective resolution of $Y_\s$ in the
component of $\s$, of length at most $d_M$. For every irreducible
$\pi$ in that component, with central character $\omega$,}
\[
       \pd_{\Rep(G)}\pi=d_M,\qquad
       \pd_{\Rep_\omega(G)}\pi=d_M-d_G .
\]

Here $\pd$ denotes projective dimension, $d_G$ is the dimension
of the maximal split central torus of $\bG$, and $\Rep_\omega(G)$ denotes the category in which the center
acts by $\omega$. In this category the reduced building suffices.
For $\pi$ supercuspidal the reduced resolution consists of the
compact induction of \cite[Theorem~1.1.2]{YYsc} in degree zero.

For the relation between the two dimensions and duality, see
Schneider and Stuhler \cite[Duality theorem, p.~133]{SS} and
Nori and Prasad \cite[Theorems~1 and~2]{NP}. Our purpose here
is to realize the length by a specific resolution. Its terms
are determined by the chamber types and its differentials by
inclusion of subspaces. We check sharpness directly by restricting
a Jacquet module to a lattice in the center of $M$.

\section*{Conventions and notation}

Write $v_F$ for the normalized valuation of $F$, $\varpi_F$
for a uniformizer, $\cO_F$ for the ring of integers, $\fp_F$
for its maximal ideal and $\bk$ for the residue field, of
characteristic $p$ and order $q$. Bold letters denote algebraic
groups and plain letters their groups of $F$-points. Write $\Rep(G)$ for
the category of smooth complex representations.
We often use the same letter for a representation and its space.
Direct sums are algebraic. We write $\Ind$ and $\cind$ for smooth
induction and compact induction. For $B$ compact, $e_B$ denotes
averaging with mass one. For $\theta\in\Irr B$ write $Y[\theta]$
for the sum of all copies of $\theta$ in $Y$ and $p_\theta$ for
the projection onto this space along the other isotypic spaces.
We put $\,{}^gB=gBg^{-1}$ and
$\,{}^g\theta(b)=\theta(g^{-1}bg)$ for $b\in{}^gB$.
We use $[a,b]=aba^{-1}b^{-1}$ for the group commutator.

A cell is relatively open, and $a\le b$ means $a\subseteq\ol b$.
A $d$-flat is an isometric image of the whole Euclidean space
$\R^d$. The flats constructed from Levi subgroups lie in
apartments. For arbitrary $d_M$-flats in the support considered
in Theorem~\ref{local:support}, this containment is part of the
conclusion.

For $y\in\BB(H)$
we use the Moy--Prasad filtration $H_{y,s}$, $s\ge0$, with
$H_{y,0}$ the connected parahoric and
$H_{y,s+}=\bigcup_{t>s}H_{y,t}$. In particular $H_{y,0+}$ is the
pro-unipotent radical of $H_{y,0}$. The depth of an irreducible
representation is the least $s\ge0$ for which it has nonzero
$H_{y,s+}$-fixed vectors at some $y$.

We use normalized parabolic induction $i_P^G$ and Jacquet
restriction $r_P^G$, with $j_P:Y\to r_P^G Y$ the ordinary
projection on vectors. Unramified characters and compact
subgroups of reduced point fixers are specified in
\S\ref{sec:fixers}. We use $J$ for the compact stabilizer of the
path in $S$ and $H=J\cap N$ for its positive part. These play the
roles of $K^{\mathrm b}$ and $J$ in the supercuspidal construction
of \cite[\S\S2.1--2.3]{YYsc}. We write $\Kref$ for the full
refined group.
\begin{center}\small
\renewcommand{\arraystretch}{1.07}
\begin{tabularx}{\linewidth}{@{}lXr@{}}
\toprule
Notation & Meaning & Reference\\ \midrule
$\BB(H),\ \cB_H$ & Enlarged and reduced buildings of $\bH$ & \S\ref{sec:fixers}\\
$F_y^H,\ K_y^H,\ N_y^H$ & Fixer of $\bar y$, fixer of $y$ and $H_{y,0+}$ & \S\ref{sec:fixers}\\
$X,\ V$ & Residual link and cone on its directions with a unique opposite & \eqref{eq:plane}\\
$S,\ \sigma$ & Pointwise fixer of $V$ in $K_x$ and a representation satisfying \eqref{intro:rule} & \S\ref{sec:choice}\\
$J,\ L,\ \lambda$ & Path stabilizer, simultaneous space and its action & \eqref{eq:out}\\
$\Pi,\ D,\ N_M$ & Flat over $\bar x_M$, its pointwise fixer in
$M$ and the group $M_{x_M,0+}$ & \eqref{eq:fiber}\\
$\mu,\ W[\mu]$ & Filtration path in $M$ and its summand in $W$ & \S\ref{sec:three}\\
$A\subseteq A_1\subseteq D$ & Compact stabilizers of the path,
its initial class and the point & \S\ref{sec:compact}\\
$B\subseteq E$ & Chosen copy of $\xi$ and its $D$-span, of class $\eta$ & Lemma~\ref{lem:input}\\
$(S_C,\Lambda_C)$ & Pure lift from $(D,\eta)$ on the chamber $C$ & \S\ref{sec:lifts}\\
$(J_C,\lambda_C)$ & Cover of $(A,\xi)$ on the same chamber & \eqref{eq:main}\\
$\T^G_x(Y)$ & Terminal costalk, a subspace of $Y$ & \eqref{local:def}\\
$q_P$ & Retraction along the radical of $P$ & Lemma~\ref{local:retract}\\
$p_x^\s$ & Projector onto the terminal costalk in the block & \eqref{resol:compact}\\
\bottomrule
\end{tabularx}
\end{center}

\bigskip
\noindent\textbf{Acknowledgments.}\enspace
Jun Yu's research is supported by NSFC Grants 12431001 and 11971036.
We used AI to assist with parts of the research and writing.

At the final stage of preparing this article, we learned of
S.~Nie's work on types and covers \cite{N}. Take $M$ in
\S\ref{sec:toral} as the ambient group. For the supercuspidal
component there, his type \cite[Proposition~11.1]{N} agrees
with our $(D,\eta)$ before refinement. It need not agree with
our refined type $(A,\xi)$, which specializes to the Kim--Yu
type by Theorem~\ref{main:C}. Indeed, for $n=2$ and $r=3$,
\eqref{toral:indices} gives $[D:A]=q^3(q-1)$. Thus the two
subgroups have different Haar measures and cannot be conjugate.

\chapter{The common construction}\label{ch:construction}

We construct the two compact pairs in $G$ by solving the
finite representation problem of \cite[Theorem~5.9.2]{YYsc}.
Our first task is to determine the Levi subgroup singled out
by these data. We will then identify the finite problem with
the problem of supercuspidal completion in this Levi subgroup.
Finally we must compare the two paths and prove the type
assertion in $G$.

\section{Two point fixers}\label{sec:fixers}

For a connected reductive $F$-group $\bH$ let $\bA_H$ be the
maximal $F$-split torus in its center. Write
\[
 \avec_H=X_*(\bA_H)\otimes_\Z\R,\qquad d_H=\dim\avec_H .
\]
The enlarged building $\BB(H)$ is a product of the reduced
building $\cB_H$ with an affine space under $\avec_H$. We write
$\bar y$ for the image of $y$ in $\cB_H$. The valuation
homomorphism $\nu_H:H\to\avec_H$ is characterized by
\[
 \langle\chi,\nu_H(h)\rangle=v_F(\chi(h))
 \qquad(\chi\in X^*_F(\bH)).
\]
The translation on the central factor is $-\nu_H(h)$. In particular the
image of $\nu_H$ is a lattice and $\nu_H(A_H)$ has finite
index in it. Indeed the restrictions of the rational characters
to $\bA_H$ span the rational character space of this torus,
and values of the split cocharacters on $\varpi_F$ give a full
lattice of translations. Write $X_{\nr}(H)$ for the characters
factoring through $\nu_H$. These are the unramified characters
used in inertial equivalence.

We will use both groups
\[
 F_y^H=H_{[\bar y]}=\Stab_H(\bar y),\qquad
 K_y^H=\Stab_H(y)=F_y^H\cap\ker\nu_H .
\]
Put $\Gamma_H=X_*(\bA_H)(\varpi_F)$. The quotient
$F_y^H/\Gamma_H$ is compact since $F_y^H$ is compact modulo the
center and $\Gamma_H$ is cocompact in the center. The quotient
map embeds $K_y^H$ as the kernel of the map to
$\nu_H(F_y^H)/\nu_H(\Gamma_H)$, since $\nu_H$ is injective on
$\Gamma_H$. Thus $K_y^H$ is compact and open. It contains
every compact subgroup of $F_y^H$, since a lattice has no nonzero
finite subgroup, and fixes $y+\avec_H$ pointwise.
For an open subgroup $R$ of $F_y^H$ we write
$R^{\mathrm b}=R\cap K_y^H$ for its unique maximal compact
subgroup. Indeed $R$ is also closed in $F_y^H$.
The Moy--Prasad groups depend only on $\bar y$. Write
$N_y^H=H_{y,0+}$ and omit the superscript $G$ on $K_y^G,N_y^G$.
In particular $K_y$ need not be the connected parahoric $G_{y,0}$.

\section{Opposition and the residual link}\label{sec:opposition}

For $x\in\BB(G)$ write $\bar x$ for its image in $\cB_G$.
In computing the cones we use the reduced building, as in
\cite[\S2.7]{YYsc}. For $\tau\in\Irr N_x$ and
$t>0$ let
\[
 \Cdir_t^G(x,\tau)=\{0\}\cup
 \{b\in\Tan_{\bar x}\cB_G\setminus\{0\}:
                \tau^{G_{x,t}\cap U_b}\ne0\}.
\]
Here $U_b$ is the radical for a ray extending the germ $b$.
Changing the extension changes the radical by $N_x$-conjugacy
\cite[\S1.2.2]{YYsc}, which does not affect the test. We call the members of this
cone \emph{admitted at $t$}. We use the subscript $0+$ when
$G_{x,t}=N_x$. Two vectors are opposite if they are negatives in
a common tangent apartment. A plane is a vector subspace of
a tangent apartment, possibly the zero space.

We say that $\tau$ is \emph{selected}, or that it satisfies
\emph{opposition}, if for every $t>0$ each nonzero member of
$\Cdir_t^G(x,\tau)$ has an opposite in that cone. An
irreducible representation of a subgroup of $K_x$ containing
$N_x$ is selected if one of its $N_x$-constituents is selected,
or equivalently if all are, by conjugacy. We always use the
reduced link, even for a point of the enlarged building.
Otherwise the central directions of $G$ would intervene in the
test for a supercuspidal representation of $G$.

We recall two consequences of the local criterion
\cite[Theorem~2.7.1]{YYsc}. We first explain why it applies
to abstract representations of $N_x$.

Any irreducible smooth representation $\delta$ of a compact open
subgroup $B$ occurs in the restriction of an irreducible $G$-module.
Indeed $\cind_B^G\delta$ is generated by its finite-dimensional
inducing space and hence has a simple quotient. The inducing space
maps injectively to this quotient, since it generates and is
irreducible under $B$.

For an abstract
$\tau\in\Irr N_x$ and $s\ge0$, opposition at every $t>s$ is
equivalent to the existence, at every $t>s$, of a plane in
$\Cdir_t^G(x,\tau)$ of the full dimension of that cone. Moreover,
if $s>0$ and these conditions hold, then
\begin{equation}\label{local:convex}
                     \Cdir_s^G(x,\tau)\ \text{is convex}.
\end{equation}
Indeed realize $\tau$ in a smooth irreducible $Y$ as above. By \cite[Theorem~2.7.1]{YYsc}
either condition is equivalent to $Y[\tau]\subseteq E_{Y,\bar x}(s)$,
where $E_{Y,\bar x}(s)$ is the costalk at $\bar x$ of the canonical
cosheaf $\cE_Y(s)$ at level $s$ (see also \eqref{app:costalk}).
Now apply \cite[Proposition~2.8.1]{YYsc} to a copy of $\tau$. The test
at $s$ itself was not required for \eqref{local:convex}.

For a finite test it suffices to check opposition on the admitted
vertices of the fine subdivision described below, at the jumps
$t>s$ up to the local depth of $\tau$ (the argument after
\cite[Corollary~2.9.4]{YYsc}). At a largest failing jump,
\eqref{local:convex} supplies the convexity needed for that test.

From now on suppose $\tau$ selected. Write $X=X(x,\tau)$ for
the unit link of $\Cdir_{0+}^G(x,\tau)$. We use the fine faces
in the link, cut out in each tangent apartment by all relative
root hyperplanes, including those whose affine walls miss the
point \cite[\S2.8]{YYsc}. The link $X$ is empty or is itself a
spherical building in the metric sense
\cite[Corollary~2.9.4]{YYsc}. In particular, any two of its fine
faces lie in a round sphere of maximal dimension in $X$. Define
\begin{equation}\label{eq:plane}
 V=\{0\}\cup
 \{\alpha b:\alpha>0,\ b\in X,\ b\text{ has exactly one opposite in }X\},
 \qquad S=\Fix_{K_x}(V).
\end{equation}

By \cite[\S\S5.4--5.5 and 5.9]{YYsc}, $V$ is a plane, the cone
on the round factor of $X$. Here the round factor is the sphere common to all apartments of
$X$, in the decomposition recalled in \cite[\S5.4]{YYsc}. We put
$V=0$ when this factor is absent or $X$ is empty.
In \eqref{eq:plane} we fix each germ in $V$. The compact open
group $S$ contains $N=N_x$, since $N$ acts trivially on the link.

\section{The representation and the path}\label{sec:choice}

We recall the construction of \cite[Theorem~5.9.2]{YYsc}, keeping
the same notation. The tests \eqref{intro:rule} and
\eqref{eq:test} are \cite[(5.9.3) and (5.9.4)]{YYsc}.
First choose $\sigma\in\Irr S$ containing $\tau$ on $N$ and
satisfying \eqref{intro:rule}. We will see that the requirement
of nonvanishing in the directions of $V$ costs nothing.
The problem is to exclude all other directions.

Let $r$ be the smallest $s\ge0$ with $G_{x,s+}$ in the kernel of
$\tau$. List the distinct groups of the positive filtration
\[
              N=N_1\supsetneq\cdots\supsetneq N_{l+1}=G_{x,r+}.
\]
A path above $\tau$ is a tuple $\gamma=(\gamma_i)$ with
$\gamma_1=\tau$ and $\gamma_{i+1}\in\Irr N_{i+1}$ occurring
in $\gamma_i|_{N_{i+1}}$. The last class is trivial. If $r=0$
there is just one group and one class. Extending the list by
deeper groups with trivial classes has no effect. One can also
construct the path from its deepest term \cite[Theorem~2.5.1]{YYsc}.

Put
\[
 I=\Stab_S(\tau),\qquad \Delta=I/N,\qquad
 J=\Stab_S(\gamma),\qquad H=J\cap N .
\]
Use a model $T$ of $\tau$. Its path spaces give a direct sum
decomposition by successively taking isotypic components along
the chain. Each group in the chain is normal in $S$, so $N$
permutes these spaces transitively by irreducibility. Thus
the paths over $\tau$ form one $N$-orbit, giving $I=NJ$ and
$\Delta\simeq J/H$. Let $\widehat\Delta$ be the group of
pairs $(i,B)$, $i\in I$, with $B$ an invertible operator on $T$
implementing conjugation by $i$, modulo the graph
$\{(n,\tau(n)):n\in N\}$. This is a central extension of $\Delta$
by $\C^\times$.

For $b\in X$ let $A_b$ be the image of $I\cap U_b$ in $\Delta$.
Its canonical section has image $\widehat A_b$ in $\widehat\Delta$. For
$u\in I\cap U_b$ use the implementing operator acting identically on
$T^{N\cap U_b}$, as in \cite[Proposition~5.2.1]{YYsc}. The radical groups are the same as for the full
reduced fixer by \cite[Lemma~5.9.1]{YYsc}.
Indeed the radical intersections of the reduced point fixer lie in $K_x$,
and the group generated by the admitted radicals fixes the round
factor pointwise \cite[\S5.5]{YYsc}. Thus every element of the larger
inertia group in $U_b$ already lies in $S$. In particular
\begin{equation}\label{eq:regular}
 |A_b|=\#\{\text{opposites of }b\text{ in }X\},\qquad
 A_b=1\ \Longleftrightarrow\ b\in V .
\end{equation}
The sections are independent of the extensions of the germs and
agree on incident fine faces in the sense of \cite[Proposition~5.2.1]{YYsc}.

There is no change of central normalization in this application.
The lattice $\Gamma_G$ used in the full reduced fixer meets
$K_x$ trivially. Thus $I/N$ embeds into the quotient used in
\cite[\S5.2]{YYsc}, and pulling back that extension gives precisely
the graph quotient here. Two representatives over $I$ differ
in the graph only by elements over $N$.

For the finite version of the choice of $\sigma$, take an irreducible module $\cW$ of $\widehat\Delta$ on which a scalar $z$
acts by $z^{-1}$, subject to the single rule
\begin{equation}\label{eq:test}
 \boxed{\qquad \cW^{\widehat A_b}=0 \quad\text{for each }b\in X
                          \text{ with } A_b\ne1 .\qquad}
\end{equation}
This is a finite projective representation problem on $\Delta$.
The trivial groups are omitted in every case. Existence follows
from the simultaneous splitting over the group generated by
the radicals and the cuspidal representation of that group
\cite[Theorem~5.5.3, Proposition~5.6.1 and Theorem~5.9.2]{YYsc}.

On $T\otimes\cW$ let $i\in I$ act by
$B\otimes\cW([i,B])$. The scalars cancel. Put
\begin{equation}\label{eq:out}
 \sigma=\Ind_I^S(T\otimes\cW),\qquad
 L=\bigcap_i \sigma[\gamma_i],\qquad
             \lambda(j)=\sigma(j)|_L\quad(j\in J),
\end{equation}
where brackets denote full isotypic spaces. By Clifford theory
$\sigma$ is irreducible. The translates of $L$ are the distinct
path summands of $\sigma$, so $\lambda$ is irreducible and
$\Ind_J^S\lambda\simeq\sigma$. Equivalently, let $T_\gamma$ be
the simultaneous path space in $T$. Then $L=T_\gamma\otimes\cW$
in the identity fiber, and the formula above for $i\in J$ uses
$B|_{T_\gamma}$ on the first factor. Thus $(J,\lambda)$ can be
formed directly from the Heisenberg representation of the path.

To verify the equivalence of the rules, first omit
\eqref{eq:test}. Clifford theory gives all $\sigma$ above $\tau$
by \eqref{eq:out}. For $b\in X$, the invariants under $I\cap U_b$
in the identity fiber are
\[
                 T^{N\cap U_b}\otimes\cW^{\widehat A_b}
\]
by the normalization of the section. For $b\notin X$ they vanish.
By Mackey decomposition $\sigma^{S\cap U_b}$ is nonzero exactly
when this fiber test is nonzero for some $S$-translate of $b$.
Now $S$ fixes $V$ pointwise. On the unit sphere of $V$ the test
always succeeds, since $A_b=1$. Off $V$ it fails for all translates
and all such $b$ exactly under \eqref{eq:test}. This proves the equivalence with
\eqref{intro:rule}.

After taking the path we have $J\cap N=H$, possibly smaller
than $N$. We must therefore account for the different rays
extending the same germ. Let $X_J$ be the set of unit germs $b$ such
that $\lambda^{J\cap U_b}\ne0$ for \emph{some} extension of $b$.
Since $\Ind_J^S\lambda\simeq\sigma$, Mackey decomposition gives
\[
          \{b:\sigma^{S\cap U_b}\ne0\}=\bigcup_{s\in S}sX_J.
\]
The left side is independent of the extension since $N\subset S$.
As $S$ fixes $V$ pointwise, the rule \eqref{intro:rule} is also
equivalent to $X_J$ being the unit sphere of $V$. For $J$ it
is essential to allow all extensions, as we shall see in
Example~\ref{ex:two-lines}.

\begin{ex}\label{ex:trivial}
Take $\tau=1$. Then $X$ is the entire reduced link. On an open
alcove $V$ is the whole tangent apartment. At a hyperspecial
vertex of $\GL_2$ the link instead consists of $q+1$ points,
each with $q$ opposites. Here $V=0$, $S=K_x$, and the rule
selects precisely the inflations of cuspidal representations of
$\GL_2(\bk)$. In both cases the path has a single term.
\end{ex}

\section{Flats and factorizations}\label{sec:flat}

For a moment fix any $F$-Levi subgroup $M$ with $x$ in the
image of its enlarged building.
We will use $S_M$ for the group attached to this choice. The
subscript will be omitted once the Levi has been specified.
Fix a compatible
embedding
\[
        \iota:\BB(M)\longrightarrow\BB(G).
\]
We recall the properties used here. The image is the union of the
apartments of the maximal $F$-split tori in $\bM$. It is independent
of the embedding. On each such apartment the linear map in the
apartment coordinates is the identity on the real cocharacter space.
The ambiguity is translation by $\avec_M$. This is the usual Levi
embedding of buildings, cf.\ \cite[\S3.1]{KY} and \cite[\S1.2]{YYsc}.
Here $M$ is an actual Levi over $F$, so one can work with the
same maximal $F$-split torus in both groups, without any tame
splitting hypothesis on $G$.
One can see the ambiguity by identifying the apartments for one
maximal split torus. The affine root levels for $M$ must coincide
with those in $G$ for its roots, and their gradients have common
kernel $\avec_M$. The $M$-translates of this identification agree
on overlaps by the apartment description in terms of the root
groups and the normalizer. In this description a root group of
$M$ has the same valuation in both apartments. In particular, for
a fixed reduced point $\bar x_M\in\cB_M$, the flat
\begin{equation}\label{eq:fiber}
       \Pi=\iota(x_M+\avec_M),\qquad x_M\text{ over }\bar x_M,
\end{equation}
is independent of both choices. We usually suppress $\iota$.
When writing $K_x^M$ for $x$ in the image of $\iota$ we use its
preimage in $\BB(M)$. For $x\in\Pi$ put
\[
 F_0=M_{[\bar x_M]},\quad D=K^M_{x_M},\quad
 N_M=M_{x_M,0+},\quad N=N_x,\quad S_M=ND .
\]
The notation $F_0,D,N_M$ will be used only with the Levi point
understood. The setwise stabilizer of $\Pi$ in $M$ is $F_0$ and its
pointwise fixer in $M$ is $D$.

\subsection{Signed factors}\label{sec:signs}
Fix a parabolic subgroup $P=MU$ with opposite $\bar P=M\bar U$.
For a subgroup $Q$ put $Q^+=Q\cap U$, $Q^-=Q\cap\bar U$ and
$Q_M=Q\cap M$. For two or more parabolics we write $Q_P^\pm$
to indicate the choice. Each $P$ is given by a vector $v\in\avec_M$
on which no root outside $M$ vanishes. The roots in $U$ are those
positive on $v$.

We use the following filtration facts of \cite[\S1.2]{YYsc}.
For $T=G_{x,t}$, $t>0$, or $G_{x,t+}$, $t\ge0$, we have
\begin{equation}\label{eq:products}
 T=T^- T_M T^+=T^+ T_M T^-,\qquad
 S_M=N^- D N^+=N^+ D N^- .
\end{equation}
Products are unique, and the middle group normalizes both signed
groups in its product. Here $T_M$ is the corresponding filtration
group at $x_M$. Indeed, over the maximal unramified extension
choose a maximal split torus containing the one defining our
$F$-apartment. It centralizes $\bA_M$, so it and its torus
centralizer belong to $\bM$. In the two groups the torus
filtration is the same, and the stationary affine root groups
are exactly the affine root groups of $M$ with their original
valuations. Ordering the others by sign and using uniqueness
of the product gives the assertions on intersection with rational
points. This includes
both gradients when a relative root is multipliable. The second
formula follows from the first, since $D$ normalizes $N$ and
$N_M\subset D$. In particular $S_M$ is compact open, $S_M\cap M=D$,
$S_M^\pm=N^\pm$, and all the $T$ are normal in $S_M$.

We record two consequences concerning points close to a given
point $y$ in a common apartment. Now the central flat is taken
through $y$ and $v$ is as above. For sufficiently small $\epsilon>0$,
\begin{equation}\label{eq:first}
 N_{y+\epsilon v}
     =(G_{y,0}\cap U)(N_y\cap M)(N_y\cap\bar U).
\end{equation}
The reversed product holds as well. This is \cite[(1.2.3)]{YYsc}.
In this formula $G_{y,0}\cap U=K_y\cap U$. In fact any element
of $U$ lies in $N_{y+tv}$ for large $t$. If it fixes $y$, the
inclusion $G_{z,0}\cap G_{[\bar y]}\subseteq G_{y,0}$ of
\cite[\S1.2]{YYsc} applies with $z=y+tv$. This argument also works
for the reduced point fixer.

Suppose that at $y$ no affine root level nonconstant on
$y+\avec_M$ is zero. Then
\begin{equation}\label{eq:parahoric}
      G_{y,0}=N_y(G_{y,0}\cap M)\ \subseteq\ N_y K_y^M .
\end{equation}
Here $K_y^M$ denotes the compact fixer in $M$ using the embedding.
Indeed, for small $\epsilon$ the segment to $y+\epsilon v$ stays in
the original facet and $N_{y+\epsilon v}=N_y$. By \eqref{eq:first}
we have $G_{y,0}\cap U=N_y\cap U$. The factorization of
$G_{y+\epsilon v,0}=G_{y,0}$ in \cite[(1.2.4)]{YYsc} now gives
\eqref{eq:parahoric}. It gives no such equality for the full fixer
$K_y$.

\begin{lem}\label{lem:germs}
Let $M\ne G$ and let $v$ be a regular direction of
$\avec_M/\avec_G$, that is, one defining a parabolic with Levi
factor $M$. In the tangent apartment at $\bar x$ take its
negative $-v$. Then
\[
 \Stab_{G_{x,0}}(v,-v)=N(G_{x,0}\cap M),\qquad
 \Stab_{K_x}(v,-v)=ND.
\]
The stabilizers are those of the ordered pair. In particular $ND$
is the pointwise fixer in $K_x$ of the germs of the central flat.
\end{lem}
\begin{proof}
The group $D$ fixes the central flat and $N$ fixes all germs.
Modulo $N$ the stabilizer of $v$ in $G_{x,0}$ is the product
of the images of $U\cap G_{x,0}$ and $M\cap G_{x,0}$ by
\cite[(1.2.4)]{YYsc}. The latter fixes $-v$, and the former acts
simply transitively on the ambient opposites of $v$
\cite[\S1.2.2 and the proof of Lemma~5.3.2]{YYsc}. This proves
the first equality.

Let $h\in K_x$ fix the two germs. Carry the image under $h$ of
the reference apartment back to that apartment by $k\in G_{x,0}$
fixing their intersection pointwise, as in \cite[\S1.2]{YYsc}.
The intersection contains short segments in the two directions,
so $k\in N(G_{x,0}\cap M)$. The linear action of $kh$ belongs
to the stabilizer of $v$ in the relative Weyl group, generated
by reflections in the roots vanishing on $v$. Each of these
has a representative in $M$, and the centralizer of the maximal
split torus also lies in $M$. Hence $kh\in K_x\cap M=D$, the last equality following
from equivariance and injectivity of the Levi embedding.
Since $k\in ND$, we get $h\in ND$ as required.
\end{proof}

\section{Recovering the Levi subgroup}\label{sec:levi}

Return to the plane $V$ of \eqref{eq:plane}. If $V=0$ put
$M=G$. Otherwise choose an apartment through $x$ realizing $V$.
Call a vector $v\in V$ regular if no relative root nonzero on
$V$ vanishes on $v$. Take a regular unit vector, let $P$ and
$\bar P$ be the parabolics of $v$ and $-v$ in the apartment,
and let $M=P\cap\bar P$. The signs are rational conditions, so
a cocharacter in the same open face, after lifting modulo
$\avec_G$, defines the same parabolics. The roots of $M$ are
exactly those vanishing on $V$.

\begin{prop}\label{lem:levi}
With the notation of \S\ref{sec:flat} we have
\begin{equation}\label{eq:groups}
 V=\avec_M/\avec_G,\qquad S=S_M=ND .
\end{equation}
The ambiguity in $M$ is conjugation by $N$.
\end{prop}
\begin{proof}
If $V=0$ the assertions are immediate. Otherwise, by
\eqref{eq:regular}, $V$ is a union of fine faces together with
the origin. Indeed both admission and $A_b$ are constant on an
open fine face. The span of the face of $v$ is contained in $V$.
It is the common kernel of the roots vanishing on $v$, hence
contains $V$ by regularity. This proves the first assertion.
Lemma~\ref{lem:germs} gives the second.

Within one realizing apartment the roots vanishing on $V$
determine $M$ independently of the regular vector. For two such
apartments a parahoric transporter fixing the intersection
pointwise fixes the germs $v,-v$, hence is $nd$
with $n\in N$, $d\in D$. It transports the Levi defined by the vanishing roots, and
$d$ normalizes $M$. Hence the new Levi is $nMn^{-1}$.
Conversely $N$ fixes all germs, so every such conjugate occurs.
\end{proof}

The plane and its pointwise fixer are intrinsic to $(x,\tau)$.
Passing from germs to an actual flat introduces the ambiguity
in the proposition. This distinction will recur for the choice
of a radical in Lemma~\ref{lem:align}.

\begin{ex}\label{ex:vertices}
Consider again $\GL_2(F)$, this time at the vertex $x$ of the
standard lattice. Let $N=1+\varpi_F\Mat_2(\cO_F)$. For a
nontrivial additive character $\psi$ of $\bk$ and
$B\in\Mat_2(\bk)$ take the character
\[
        \tau_B(1+\varpi_F X)=\psi(\tr(B\bar X)).
\]
For $0<t\le1$ the admitted directions are the lines of
$\bk^2$ preserved by $B$. Indeed in a basis adapted to the
line, the image of the radical intersection in the first
grade is the strictly upper triangular space. Its trace
annihilator is the upper triangular algebra. At $t>1$ all
directions are admitted. In the link of this vertex any two
distinct lines are opposite.

A nonscalar Jordan block thus fails opposition. A scalar matrix
and a matrix with irreducible characteristic polynomial both
give $V=0$, the first with the entire link admitted and the
second with none. A matrix with two distinct eigenvalues in
$\bk$ gives the line $V$ joining the two eigenline directions.
The recovered Levi is a split torus. In an adapted basis the group $S$ is the inverse image
of the diagonal torus under reduction. In Example~\ref{ex:zero} we will
follow its type as the point moves off the vertex.
\end{ex}

\chapter{The residual condition in the Levi subgroup}\label{ch:levi}

Fix the data of Chapter~\ref{ch:construction} up to the choice
of $\sigma$. Let $M$ be the Levi subgroup recovered there and let
$P=MU$ be defined by a regular vector $v$ in $V$ if $V\ne0$.
When $V=0$ take $P=M=G$. Both $\tau^{N^+}$ and $\tau^{N^-}$
are nonzero. The first step is to identify the representation
of $N_M$ on each of them. We shall prove that it satisfies
opposition and admits supercuspidal completion in $M$.
The second step is to identify all the choices of $\sigma$ with
the compact forms of these completions.

For the converse in Theorem~\ref{main:B} we need some of the
arguments for an arbitrary Levi subgroup. Until
\S\ref{sec:product} let $M$ be any Levi subgroup whose building
contains $x$ and write $S=S_M=ND$. There is no assumption that
this group is the fixer in \eqref{eq:plane}. In this generality
$P=MU$ denotes any parabolic with Levi factor $M$, and
$\bar P=M\bar U$ its opposite with respect to $M$.

\section{Pure lifts}\label{sec:lifts}

To see that the lift is independent of the parabolic we compare
two pairs of opposite radicals. We record the group calculation
also for nested Levi factors, since the same proof applies.
\begin{lem}\label{lem:cross}
Let $P_0=LU_0$ and $P=MU$ be parabolic subgroups of $G$ with
$L\subseteq M$. Write $\bar U_0$ for the radical opposite to
$U_0$ with respect to $L$. Suppose $x$ lies in the apartment of
a maximal split torus of $L$. For every positive filtration
group $T$ at $x$ as in \eqref{eq:products} we have
\[
             T\cap U\ \subseteq\ (T\cap\bar U_0)(T\cap U_0).
\]
\end{lem}
\begin{proof}
Take $u\in T\cap U$ and factor it as $bma$ for $P_0$ by
\eqref{eq:products}, with $m\in T\cap L$. The maximal split
torus defining the apartment is maximal also in $M$ and hence
contains $\bA_M$. Choose an integral
cocharacter of $\bA_M$ strictly positive on the roots in $U$
and let $z$ be its value at $\varpi_F$. Then
$z^nu z^{-n}\to1$. Since $z\in A_M\subseteq L$ centralizes
$L$ and normalizes both $\bar U_0$ and $U_0$, the $L$-component
of every $z^nu z^{-n}$ in the big cell $\bar U_0 L U_0$ is $m$.
Projection to this component is continuous, whence $m=1$.
\end{proof}

We use the pure representation lemma of
\cite[Lemma~1.3.1]{YYsc}, going back to Weissman \cite[\S4]{Wei}.
It also explains the term \emph{neutral lift} in \cite[\S8]{N}.

\begin{lem}\label{lem:pure}
Let $Q$ be $S$ or one of the positive groups $T$ in
\eqref{eq:products}. Call $\delta\in\Irr Q$ \emph{pure} if both
$\delta^{Q^+}$ and $\delta^{Q^-}$ are nonzero. In this case they
are isomorphic irreducible $Q_M$-modules, and each signed average
maps the opposite fixed space isomorphically onto its own fixed
space. For every $\theta\in\Irr Q_M$ there is a unique pure class
$\delta$ with $\delta^{Q^+}\simeq\theta$. It is independent of $P$.
For any smooth $Q$-module $Y$ one has
\begin{equation}\label{eq:two}
      e_{Q^+} e_{Q^-}Y[\theta]=(Y[\delta])^{Q^+}.
\end{equation}
\end{lem}
\begin{proof}
The products in \eqref{eq:products} satisfy the hypotheses of
\cite[Lemma~1.3.1]{YYsc}, with the sufficiently deep filtration
subgroups as factorized normal neighborhoods. That lemma gives
the assertions about the fixed spaces and their averages, as
well as existence and uniqueness for a fixed parabolic.
For \eqref{eq:two} decompose $Y$ into irreducible $Q$-modules.
A nonzero product requires both fixed spaces to be nonzero, and
as the averages commute with $Q_M$, the label must be $\theta$.
On such a summand the negative fixed space is itself of class
$\theta$ and maps onto the positive one.

Let $C'$ be either signed factor for another parabolic with
Levi $M$. By Lemma~\ref{lem:cross} with $L=M$ we have
$C'\subseteq Q^- Q^+$. For $Q=S$ apply the lemma to $N$, since
$S$ and $N$ have the same signed factors. For $w\in\delta^{Q^+}$
and $c\in C'$ this gives
\[
         e_{Q^-}cw=e_{Q^-}w,\qquad e_{Q^-}e_{C'}w=e_{Q^-}w.
\]
Since $e_{Q^-}$ is injective on $\delta^{Q^+}$, so is $e_{C'}$.
Taking each sign for $C'$ proves purity for the new parabolic.
The injection is $Q_M$-equivariant, so the new irreducible label
is also $\theta$.
\end{proof}

We call $\delta$ the \emph{pure lift} of $\theta$. Its label is
$\theta$. For $\eta\in\Irr D$ on $E$ denote its pure
lift to $S$ by $\Lambda$, its space by $\cE$ and its
$N_P^+$-fixed space by $E_P$. For each $P$ we have
$E_P\simeq E$ over $D$.

\begin{lem}\label{lem:pureN}
The classes on $N$ occurring in $\Lambda$ are a single $D$-orbit
of pure classes. Their labels are exactly the classes occurring
in $\eta|_{N_M}$.
\end{lem}
\begin{proof}
The $N$-isotypes are permuted transitively by $S=ND$. The
product $e_{N^-}e_{N^+}$ is nonzero and preserves each of them.
At least one class is pure, hence all are pure as $D$ normalizes
both signs. Taking $N^+$-invariants gives the last assertion.
\end{proof}

\section{The transverse cone}\label{local:transverse}

Fix a compatible embedding $\iota:\BB(M)\hookrightarrow\BB(G)$
and suppose $x=\iota(x_M)$. Put
\[
 N=N_x,\qquad N_M=M_{x_M,0+}=N\cap M,\qquad
 N^+=N\cap U,\qquad N^-=N\cap\bar U,
\]
where $\bar U$ is the opposite radical with respect to $M$.
Write $\tau$ for the pure lift to $N$ of $\theta\in\Irr N_M$.
Thus $\tau^{N^+}$ and $\tau^{N^-}$ both afford $\theta$.
We assume $M\ne G$ in the geometric arguments.
Neither class is assumed selected in this section.

The image of $\iota\BB(M)$ in $\cB_G$ is a product of $\cB_M$
with a Euclidean space under
\[
         D_{\rm rel}=\avec_M/\avec_G,\qquad c=d_M-d_G.
\]
We use the orthogonal splitting for the apartment metric of
$G$, giving $\cB_M$ the induced metric and taking $\bar x$ as
origin in the second factor. Thus the tangent cone of this product is
$D_{\rm rel}\times\Tan_{\bar x_M}\cB_M$.
Write $e+w$ for a vector of the product and choose a unit vector
$v\in D_{\rm rel}$ defining $P$. We abbreviate the two admitted
cones to $\Cdir_t^G,\Cdir_t^M$, and write $d_t^G,d_t^M$ for their
dimensions. The whole space $D_{\rm rel}$ lies in $\Cdir_t^G$ for
each $t>0$. Indeed the lift is independent of the parabolic with
Levi $M$, and passing to a face of a chamber shrinks its radical.

\begin{lem}\label{local:product}
A neighborhood of $v$ in $\Tan_{\bar x}\cB_G$ lies in the indicated
product. In this neighborhood, for every $t>0$,
\begin{equation}\label{local:test}
               e+w\in\Cdir_t^G
                    \quad\Longleftrightarrow\quad w\in\Cdir_t^M .
\end{equation}
The same holds at $-v$. If $\Cdir_t^G$ is convex, then
$d_t^G=c+d_t^M$.
\end{lem}
\begin{proof}
We first check the test in the product. Put $M_t=M_{x_M,t}$,
$U_t=U\cap G_{x,t}$. We claim that the $M_t$-constituents of
$\tau^{U_t}$ are precisely those of $\theta|_{M_t}$, without
regard to multiplicity. One inclusion follows from
$\tau^{N^+}\subseteq\tau^{U_t}$. For the other, the translates of
$\tau^{N^-}$ by $N^+$ span $\tau$, by the factorization
$N=N^+N_MN^-$ and irreducibility. For each $a\in N^+$ the map
\[
            e_{U_t}\tau(a):\tau^{N^-}\longrightarrow\tau^{U_t}
\]
is $M_t$-equivariant since $[M_t,N^+]\subseteq U_t$. Its images
as $a$ varies span the target, proving the claim.

Take a tangent apartment for $M$ containing $w$ and lift it to the
apartment through the central flat. Near $v$, the roots nonzero
on $v$ keep their signs. Those vanishing on $v$ are the roots of
$M$, with signs determined by $w$. Thus
\[
 G_{x,t}\cap U_{e+w}=U_t\,(M_t\cap U^M_w),
\]
where $U^M_w$ is the radical in $M$ and $U^M_0=1$. This follows
by ordering the root groups in the radical, or by factoring relative
to $P$ and intersecting with $U_{e+w}$. The claim applied to the
fixed spaces under $M_t\cap U^M_w$ gives \eqref{local:test}.
The neighborhood may be chosen independently of $t$ since only
the root signs enter. Reversing $P$ gives the assertion at $-v$.

We verify that the product accounts for all nearby directions. By Lemma~\ref{lem:germs},
the simultaneous stabilizer of the germs $v,-v$ in $G_{x,0}$
is $N(M\cap G_{x,0})$.

Use the fine faces on the link cut out in each tangent apartment
by all relative root hyperplanes, as in \cite[\S2.8]{YYsc}. There are
only finitely many fine faces. Thus for $z$ close to $v$ the closure of
the open fine face containing $z/\|z\|$ contains $v$. Take a
tangent apartment containing $z$ and $-v$. It contains that
entire closed face, so it contains both $v$ and $-v$.

In fact every tangent apartment containing $v,-v$ is the product
of $D_{\rm rel}$ with a tangent apartment for $M$. Choose an
apartment realizing it and carry it to the reference apartment
for $M$ by an element of $G_{x,0}$ fixing the intersection
pointwise. The intersection contains short segments in both
directions, so the transporter fixes both germs. By the stabilizer
calculation its action on germs agrees with that of an element of
$M\cap G_{x,0}$. The inverse of this element carries the reference
tangent apartment to the given one and preserves the product
decomposition.

In particular the local dimension of $\Cdir_t^G$ at $v$ is
$c+d_t^M$. If the cone is convex, choose a bounded relatively open
patch in an admitted fine face of largest dimension. There is a
tangent apartment containing that face and $v$. Contraction of
the patch towards $v$ with any positive ratio less than one keeps
it in the cone and preserves its dimension. Taking a sufficiently
small ratio proves the dimension assertion.
\end{proof}

\section{Descent and ascent of opposition}\label{local:opposition}

We wish to show that a constituent and its pure lift
are selected simultaneously. One sees the Levi test in a
neighborhood of the direction defining $P$. A difficulty with the
converse passage from this neighborhood to the whole cone is that
convexity of the cone at a given cut is itself a consequence of
selection above that cut. In the ascent argument we shall apply the local criterion
\cite[Theorem~2.7.1]{YYsc} at two levels. At the last putative
failure of opposition it gives convexity by \eqref{local:convex}.
Just below that level the full plane criterion will rule out
the failure itself.

The equivalence in the following theorem is Nie's comparison
of balance in a Levi subgroup and in the ambient group
\cite[Proposition~8.3]{N}. We deduce it from local recognition
and at the same time compare the dimensions of the cones.

\begin{thm}\label{local:transfer}
Let $\tau$ be the pure lift of $\theta$ from $N_M$ to $N_x$.
The two classes have the same local depth. Moreover, $\tau$
is selected if and only if $\theta$ is selected. In that case
$d_t^G=d_M-d_G+d_t^M$ for every $t>0$.
\end{thm}
\begin{proof}
For $M=G$ there is nothing to prove. Otherwise we use the notation
of Lemma~\ref{local:product}.

\smallskip
\noindent\emph{Depth.}
Let $a$ be the local depth of $\tau$, the least $s\ge0$ such
that $\tau$ is trivial on $G_{x,s+}$. If $a=0$ both classes are
trivial. Otherwise $G_{x,a}$ acts by a nontrivial scalar character,
since $[N_x,G_{x,a}]\subseteq G_{x,a+}$. Purity gives nonzero
fixed vectors for both radical factors of $G_{x,a}$, so the
character is trivial on each. By \eqref{eq:products} it is
nontrivial on $M_{x_M,a}$. This group acts by the same scalars
on the space of $N^+$-invariants, which affords $\theta$, and
$M_{x_M,a+}$ acts trivially there. This proves the depth assertion
without using selection.

\smallskip
\noindent\emph{Descent.}
Suppose $\tau$ is selected. Fix $t>0$ and take a nonzero
$w\in\Cdir_t^M$. For sufficiently small $\epsilon>0$ the vector
$y=v+\epsilon w$ is admitted at $t$. Apply
\cite[Corollary~2.9.4]{YYsc} to the fine faces containing the
direction of $y$ and the \emph{specified} opposite $-v$ of $v$.
They lie on a round sphere in the admitted link, contained in
an ambient tangent apartment. The sphere contains $v$ as well,
since $v$ is in the closure of the first face for small $\epsilon$.

By the proof of Lemma~\ref{local:product} this apartment is
the product of $D_{\rm rel}$ and a tangent apartment for $M$.
The opposite of $y$ in the sphere, scaled to length $\|y\|$,
is therefore $-v+\epsilon w'$ with $w'$ opposite to $w$ in
the Levi apartment. Applying \eqref{local:test} at $-v$ shows
that $w'\in\Cdir_t^M$.

\smallskip
\noindent\emph{Ascent.}
Suppose $\theta$ is selected. If opposition fails for $\tau$, let
$t$ be the largest cut at which it fails. Indeed $\tau$ is trivial
on $G_{x,u}$ for $u$ sufficiently large, and in a bounded range of
positive depths the filtration takes only finitely many values.
Each interval of constancy ending at a jump includes that endpoint.

By \eqref{local:convex}, $\Cdir_t^G$ is convex. Hence its dimension
is $c+d_t^M$. Take a plane $Q$ of dimension $d_t^M$ in $\Cdir_t^M$,
using local recognition for $\theta$. Lift the Levi apartment
realizing $Q$ to one containing the central flat of $M$ through $x$.
In this one tangent apartment the cone $\Cdir_t^G$ contains
$D_{\rm rel}$ and, for each $w\in Q$, the vector $v+\epsilon w$
for $\epsilon>0$ sufficiently small. Being a convex cone there it
also contains $(v+\epsilon w)-v$ and hence $w$. It follows that
$D_{\rm rel}\oplus Q$ is an admitted plane of the full dimension.

Choose $0\le s<t$ so close to $t$ that
$G_{x,u}=G_{x,t}$ for $s<u\le t$. At all $u>t$ the full plane
condition holds by local recognition at $t$. For $s<u\le t$ it
holds by the plane just constructed. Local recognition at $s$
now gives opposition at $t$, a contradiction.

Finally, for a selected $\tau$ the cone at every positive cut
is convex by \eqref{local:convex}. The dimension formula follows
from Lemma~\ref{local:product}.
\end{proof}

\section{A product at the residual cut}\label{sec:product}

We now return to the construction of Chapter~\ref{ch:construction}.
Use Proposition~\ref{lem:levi} to realize $V=\avec_M/\avec_G$.
Opposition at $0+$ and the choice of $M$ give both signed fixed
spaces in $\tau$, so $\tau$ is the pure lift of
$\theta=\tau^{N^+}$ by Lemma~\ref{lem:pure}. In the case $V=0$
this says simply $\theta=\tau$. Theorem~\ref{local:transfer}
shows that $\theta$ is selected. The missing condition for a
supercuspidal completion of $\theta$ concerns its residual link.

We first give a version of the product calculation which we
can use in both directions. As in \S\ref{local:transverse} we
give the Levi building the induced metric.

\begin{prop}\label{prop:product}
Let $\tau$ be the selected pure lift of $\theta$ from a Levi
subgroup $M$ and put $D_{\rm rel}=\avec_M/\avec_G$. Suppose
$M=G$ or some regular unit vector $v$ of $D_{\rm rel}$ has a
unique opposite in $X$. Then in the tangent cone of the
embedded Levi building modulo $\avec_G$ one has
\begin{equation}\label{eq:product}
          \Cdir_{0+}^G(x,\tau)=D_{\rm rel}\times
                                 \Cdir_{0+}^M(x_M,\theta).
\end{equation}
If $V_M$ denotes the plane of \eqref{eq:plane} for $\theta$ in
$M$, then $V=D_{\rm rel}\times V_M$. In particular, for the
Levi subgroup recovered in Proposition~\ref{lem:levi}, $V_M=0$.
\end{prop}
\begin{proof}
The assertion for $M=G$ is immediate. Otherwise write $\Cdir$,
$\Cdir_M$ for the two cones. The whole plane $D_{\rm rel}$ is
admitted by purity. Lemma~\ref{local:product} gives the asserted
product near $v$ by taking the cut small enough in both groups.

For any $b\in X$ there is a Levi sphere of $X$ containing
$b,v$ \cite[Corollary~2.9.4]{YYsc}. The sphere lies in an
ambient tangent apartment and contains $-v$ by uniqueness of
the admitted opposite of $v$. Thus every $b$ belongs to
an apartment through $v,-v$, which by Lemma~\ref{local:product}
is a product of $D_{\rm rel}$ and a tangent apartment for $M$.

In each such apartment the intersection with $\Cdir$ is a
convex cone by \eqref{local:convex}. Since it contains the
vector space $D_{\rm rel}$ it is invariant under addition of
that space. For $e\in D_{\rm rel}$ and $w$ transverse, we have
\[
 e+w\in\Cdir \quad\Longleftrightarrow\quad
        v+\epsilon w\in\Cdir
 \quad\Longleftrightarrow\quad w\in\Cdir_M
                   \qquad(0<\epsilon\ll1).
\]
Every tangent apartment for $M$ lifts to one of these product
apartments. This proves \eqref{eq:product} in both directions.

The metric is the product metric. The opposites of $e+w$ are
exactly the vectors $-e+w'$ with $w'$ opposite to $w$ in the
Levi cone, with zero opposite to itself. Indeed two Levi vectors
lie in a common Levi tangent apartment, whose product with
$D_{\rm rel}$ is an ambient tangent apartment. Two vectors of
the same length $a$ are opposite precisely when their distance
is $2a$. This is equivalent to negation in
any apartment containing them, and negation in this product
apartment acts on each factor separately. This proves the formula
for $V$.
\end{proof}

\section{Comparison of the residual choices}\label{sec:res}

In this section take $M$ to be the recovered Levi,
so $V=D_{\rm rel}$. Write $\Cdir,\Cdir_M$ as in the proof
above and let $T$ be the space of $\tau$. Realize $\theta$
on $T^{N^+}$. By Proposition~\ref{prop:product} the plane $V_M$ is zero, so the
compact group used for $\theta$ in \eqref{eq:plane} is $D$.
Put $A_1=\Stab_D(\theta)$ and form the extension
$\widehat\Delta_M$ from $A_1,N_M,\theta$ as in
\S\ref{sec:choice}. Use $A_w^M$ for its radical groups, with
$A_0^M=\widehat A_0^M=1$. A nonzero vector as a subscript stands
for its direction.

\begin{prop}\label{prop:res}
Using representatives over $A_1$, restriction of implementing
operators to $T^{N^+}$ identifies the two central extensions.
For $e\in V$ and $w\in\Cdir_M$ with $e+w\ne0$ it also
identifies the canonical sections over the radical groups.
\begin{equation}\label{eq:extensions}
 \Delta\simeq A_1/N_M,\qquad \widehat\Delta\simeq\widehat\Delta_M,\qquad
                   \widehat A_{e+w}=\widehat A_w^M .
\end{equation}
For any irreducible $\widehat\Delta$-module $\cW$ on which
$z\in\C^\times$ acts by $z^{-1}$, the
representation $\sigma$ of \eqref{eq:out} is the pure lift of
$\eta=\sigma^{N^+}\in\Irr D$. Condition \eqref{eq:test} is equivalent to
\begin{equation}\label{eq:vanish}
                 \eta^{D\cap U'}=0
         \quad\text{for every proper parabolic radical }U'\text{ of }M .
\end{equation}
\end{prop}
\begin{proof}
The action of $D$ preserves both signed factors and transports
labels. Uniqueness of the pure lift gives $I=NA_1$. Each class in
$\widehat\Delta$ has a representative over $A_1$. Its operator
preserves $T^{N^+}$ since $A_1$ normalizes $N^+$. Two such
representatives of one class differ by the graph over
$A_1\cap N=N_M$, which restricts to the graph of $\theta$.
Restriction therefore gives a homomorphism which is the identity
on scalars and an isomorphism on the quotient.
This proves the first two identifications.

For $w\ne0$ choose a Levi apartment through $x_M$ representing
$w$. Its image contains the central flat defining $P$.
Use this apartment for all the rays below. The roots of $M$
vanish on $e$, so $U_w^M\subseteq U_{e+w}$. Thus $A_1\cap U_w^M\subseteq
I\cap U_{e+w}$ and $A_w^M\subseteq A_{e+w}$ inside the
identified quotient. By \eqref{eq:product} the two directions have
the same number of admitted opposites, so the groups coincide by
\eqref{eq:regular}. For $w=0$ both groups are trivial. If $V=0$
there is nothing more to check about sections. Otherwise, near $v$
we have
\[
        T^{N\cap U_{v+\epsilon w}}
              =(T^{N^+})^{N_M\cap U_w^M}\qquad(0<\epsilon\ll1).
\]
Hence the two normalizations of the implementing operators agree
there, using representatives in $A_1\cap U_w^M$. For fixed
$w\ne0$, join $e+w$ to $\epsilon^{-1}v+w$ by the straight
segment in $V+w$. Its endpoint has the direction just tested.
The segment lies in the admitted cone by \eqref{eq:product}
and misses the origin since $w\ne0$. The radical image is
$A_w^M$ throughout. The segment meets finitely many fine faces.
At each passage to an incident face the two sections agree on
the smaller group by \cite[Proposition~5.2.1]{YYsc}, hence here
on all of $A_w^M$. This proves the assertion at $e+w$.

The $N$-classes in $\sigma$ are $D$-conjugates of $\tau$,
so both signed fixed spaces are nonzero. Thus $\sigma$ is pure
for $S=N^-DN^+$ and $\eta=\sigma^{N^+}$ is irreducible by
Lemma~\ref{lem:pure}.
More explicitly, taking $N^+$-invariants on the fibers indexed by
$D/A_1=S/I$ gives
\[
                  \eta\simeq \Ind_{A_1}^D(T^{N^+}\otimes\cW)
\]
with the action given by \eqref{eq:extensions}. Restrict this
induction to $D\cap U'$ and apply Mackey decomposition. Since we
test all $U'$, we may conjugate a contributing fiber to the identity
and conjugate $U'$ with it. For $U'=U_w^M$ the fixed space in
the identity fiber under $A_1\cap U'$ is zero when $w$ is not
admitted. Otherwise it is
\[
        (T^{N^+})^{N_M\cap U'}\otimes\cW^{\widehat A_w^M}
\]
by the normalization on that fixed space. Every proper parabolic can be
realized by rays from the point, by taking an apartment through
it and a chamber at infinity in the given parabolic
\cite[proof of Corollary~4.1.4]{YYsc}.
By Proposition~\ref{prop:product}, every nonzero admitted $w$
has at least two opposites. This proves the equivalence.
\end{proof}

\begin{rem}
It would not suffice to identify the subgroups of the finite
quotient. Their sections in the central extension could differ
by characters. The comparison near $v$ and the passage across
incident faces give equality of the sections themselves.
\end{rem}

\subsection{Completion in the recovered Levi}

We recall explicitly how to pass from a compact fixer to the
full reduced fixer. We will also use this argument in
Chapter~\ref{ch:reconstruction}.

\begin{lem}\label{lem:complete}
Let $\delta\in\Irr K_y^H$ be selected and suppose that
$\delta^{K_y^H\cap U'}=0$ for every proper parabolic radical
of $H$. There is an irreducible supercuspidal representation $\sigma$ of $H$
with $\bar y\in\Omega(\sigma)$ such that $W_\sigma(\bar y)$
contains $\delta$. The compact pair determines the inertial class
of $\sigma$.
\end{lem}
\begin{proof}
Since $K_y^H\cap\Gamma_H=1$, extend $\delta$ trivially across
$\Gamma_H$ and take an irreducible constituent $\tau$ of its
induction to $F_y^H$. The index is finite and the induction
factors through the compact quotient by $\Gamma_H$. By reciprocity
$\tau|_{K_y^H}$ contains $\delta$, and all its constituents are
$F_y^H$-conjugates of $\delta$. Hence they are selected and
satisfy the vanishing for all proper parabolic radicals, since
conjugation permutes those radicals. As the two fixers have
the same intersections with the radicals, $\tau$ satisfies the
hypotheses of \cite[Theorem~4.1.3]{YYsc}. That theorem gives
$\sigma=\cind_{F_y^H}^H\tau$ with the
asserted canonical space. The compact type property of
\cite[\S1.7.4]{YYsc} gives uniqueness of the inertial class.
\end{proof}

\begin{thm}\label{thm:residual}
For every selected $\tau$ there is a $\sigma$ satisfying
\eqref{intro:rule}. For fixed $M$ as above, taking $N^+$-fixed
vectors gives a bijection between the classes of such $\sigma$
over $\tau$ and the classes $\eta\in\Irr D$ over $\theta$
satisfying \eqref{eq:vanish}. Its inverse is pure lift. Each
$\eta$ gives a unique inertial class $[M,\rho]_M$ with
$\bar x_M$ a canonical point of $\rho$ and $\eta$ in its
canonical space. We have $\depth\rho=r$.
\end{thm}
\begin{proof}
By Proposition~\ref{prop:product} the selected class $\theta$
has no direction with a unique opposite in its residual link.
It therefore admits a supercuspidal completion in $M$ by
\cite[Theorem~5.3.1]{YYsc}. Choose an irreducible $D$-constituent of
the canonical space over $\theta$. This constituent satisfies
\eqref{eq:vanish} by \cite[Proposition~1.1.3]{YYsc} since $D$
and the full reduced fixer have the same intersections with
parabolic radicals.

Now start with any $\eta$ as in the statement.
Since $\eta|_{N_M}$ contains $\theta$, Lemmas~\ref{lem:pureN}
and~\ref{lem:pure} show that its pure lift contains $\tau$. Proposition~\ref{prop:res}
and \eqref{eq:test} give precisely \eqref{intro:rule}. Conversely
the same proposition shows that any such $\sigma$ is the pure
lift of its label, which satisfies \eqref{eq:vanish}.
Its label contains $\theta$ by Lemma~\ref{lem:pureN}, hence
is selected. Lemma~\ref{lem:complete} proves the assertion about
$[M,\rho]_M$.

By \cite[Corollary~2.9.3]{YYsc} the depth of $\rho$ is the local
depth of $\theta$. By Theorem~\ref{local:transfer} this equals
the local depth $r$ of $\tau$.
\end{proof}

Changing the realizing apartment conjugates the construction
by $N$ as in Proposition~\ref{lem:levi}. The representation of
$S$ changes by inner conjugation, and the Levi label is transported
by the same element. In particular the $G$-inertial class is
unchanged. We have proved existence in Theorem~\ref{main:A}.
We still have to prove that our pairs are types for this class.

\section{Three inducing spaces}\label{sec:three}

We need to know which compact type in $M$ is determined by a
path in $\eta$ and, conversely, whether a compact constituent
prescribed on a smaller group can be obtained in this way.
We recall the three inducing spaces attached to an arbitrary
irreducible supercuspidal representation $\rho$ of $M$
\cite[\S\S2.1--2.3]{YYsc}. Put $r=\depth\rho$.
The last cosheaf of $\rho$ on $\cB_M$ has support a single
discrete $M$-orbit $\Omega(\rho)$ by \cite[Theorem~1.1.2]{YYsc}.
Choose $\bar x_M\in\Omega(\rho)$ and write
\[
     W=W_\rho(\bar x_M)=\Endsp_{\bar x_M}(\rho).
\]
The action of $F_0$ on $W$ is irreducible and $W$ is finite
dimensional. Inclusion induces $\cind_{F_0}^M W\simeq\rho$, and
$M_{x_M,r+}$ acts trivially on $W$.
The positive filtration groups of $M$ at $x_M$ are normalized by $F_0$.

List the distinct positive filtration groups from $N_M$ down to
$M_{x_M,r+}$, including the two endpoints. By a \emph{path}
$\mu$ we mean a choice of one irreducible class on each of these
groups for which the intersection $W[\mu]$ of the corresponding
isotypic spaces is nonzero. We write $\mu_1$ for the first class.
The last class is trivial. When $r=0$ the two endpoints agree
and there is just one path.
The central isotypic projectors of a chain of nested compact groups
commute, since for a pair of groups the projector for the larger
one commutes with the action of the smaller one. Thus their products
give the projections onto the path spaces, and the sum of all the
path spaces is direct. By \cite[Theorems~2.1.1 and 2.3.1]{YYsc}
these are exactly the summands defining the refined inducing pairs.
The three groups and their spaces are
\[
\begin{array}{c|ccc}
  &\Kref=\Stab_{F_0}(\mu)& I_M=\Stab_{F_0}(\mu_1)& F_0\\ \hline
  &W[\mu]&W[\mu_1]&W .
\end{array}
\]
The representation on $W[\mu]$ is denoted by $\kappa$.
Each space induces the next and all three induce $\rho$ in $M$.
Indeed the $F_0$-translates of a path space exhaust the path
summands by irreducibility. Grouping together those with a given
first class proves the assertion at the intermediate group.
Stabilizing a space and stabilizing the corresponding path or
class are equivalent by directness.

There is also a description on the enlarged building.
The inverse image of $\Omega(\rho)$ in $\BB(M)$ is a disjoint
union of central flats. Over each put one copy of the flat for
each path. On the copy indexed by $\mu$ take the constant cosheaf
with value $W[\mu]$, using the identity on incidences. Transport by
$M$ gives an equivariant cosheaf. Direct sum over the finite fibers
is the pullback of the last cosheaf of $\rho$, by summing the
inclusions. Forgetting first all but the initial class factors
this direct image into the two inductions just described.
An enlarged point has stabilizer $D$ on the base and
$D\cap\Kref$ on the chosen copy. This is where the compact
subgroups in the construction enter.

\section{Prescribing a compact constituent}\label{sec:compact}

Set $A=\Kref^{\mathrm b}$, $A_1=I_M^{\mathrm b}$. We have
$N_M\subseteq A_1$, since $N_M$ acts on its representations by
inner conjugacy. In fact
\begin{equation}\label{eq:A1}
               A_1=A N_M .
\end{equation}
In one irreducible $N_M$-module of class $\mu_1$ the path spaces
for the rest of the chain form one $N_M$-orbit by the same direct
sum argument. The same paths occur in every copy of $\mu_1$.
Thus $N_M$ is transitive on the paths above $\mu_1$, which
proves \eqref{eq:A1}.

Let $\xi\in\Irr A$ be any constituent of $\kappa|_A$.
\begin{lem}\label{lem:input}
Realize $\xi$ on any irreducible $A$-subspace $B\subset W[\mu]$. Then
$E=\Span DB$ is irreducible under $D$. Writing $\eta$ for this action,
one has
\[
  A=\Stab_D(\mu),\qquad E[\mu]=B,\qquad
  \Ind_A^D\xi\simeq\eta,\qquad
  \eta^{D\cap U'}=0
\]
for every radical $U'$ of a proper parabolic of $M$. Both $(D,\eta)$ and
$(A,\xi)$ are types for $[M,\rho]_M$.
\end{lem}
\begin{proof}
The path projectors are products of central isotypic projectors for
nested groups in $N_M$. They commute and preserve every $D$-submodule.
The translates $dB$ indexed by $D/A$ lie in distinct path summands. Thus
they sum directly to $E$, and the projector to each path isolates the
corresponding translate. Any nonzero $D$-submodule contains a nonzero
such projection, hence the entire translate by irreducibility under its
stabilizer, and then all of $E$. This gives the induction formula and the
specified path space.

By \cite[Proposition~1.1.3]{YYsc} applied to the compact induction
from $F_0$, $W^{F_0\cap U'}=0$ for radicals of maximal proper
parabolics, hence also for the larger radicals of arbitrary proper
parabolics. Since $\nu_M$ kills $U'$, we have $F_0\cap U'=D\cap U'$.
This gives the vanishing on $E\subseteq W$. The type
assertions are \cite[\S1.7.4 and Corollary~2.1.2]{YYsc}. Equivalently,
either one follows from the other by the induction formula.
\end{proof}

Grouping the translates according to the first class gives
\[
     E[\mu_1]\simeq\Ind_A^{A_1}\xi,\qquad
     \eta\simeq\Ind_{A_1}^D E[\mu_1].
\]
Both inductions are irreducible by Lemma~\ref{lem:input} and
transitivity. The entire path singles out $B$ inside this first isotype,
even when $\kappa|_A$ is reducible.

\begin{cor}\label{cor:compactback}
Given a choice in Theorem~\ref{thm:residual}, realize $\eta$ on
$E\subseteq W$. Choose any path $\mu$ above $\theta$ in $E$.
Then $A=\Stab_D(\mu)$ acts irreducibly on $B=E[\mu]$. This
action $\xi$ is a constituent of $\kappa|_A$, and
$\eta\simeq\Ind_A^D\xi$.
\end{cor}
\begin{proof}
The space $B$ lies in $W[\mu]$. Its translates under $D$ belong
to distinct path spaces for distinct cosets of $A$ and span
$E$ by irreducibility. Thus they give the induction formula,
which implies irreducibility on $B$. As $B$ is an $A$-subspace
of $W[\mu]$, its class occurs in $\kappa|_A$.
\end{proof}

In particular, fix $W$ and $\mu$. On actual subspaces the two
operations are inverse. They give a bijection
\[
  \left\{ \begin{array}{c}
    \text{irreducible $A$-subspaces}\\
    B\subseteq W[\mu]
  \end{array} \right\}
  \longleftrightarrow
  \left\{ \begin{array}{c}
    \text{irreducible $D$-subspaces $E\subseteq W$}\\
    \text{such that $E[\mu]\ne0$}
  \end{array} \right\}.
\]
Indeed, $B$ gives $\Span DB$ by Lemma~\ref{lem:input}, and
$E$ gives $E[\mu]$ by the argument of Corollary~\ref{cor:compactback}.
The two identities are $(\Span DB)[\mu]=B$ and
$\Span D(E[\mu])=E$. This keeps track of the prescribed copy
even in the presence of multiplicities.

\begin{rem}\label{rem:three}
The stabilizer $A_1$ of the initial class can be strictly
larger than the group $A$ of the type to be covered.
In \cite[\S11.2]{N} Nie starts the construction in $G$ with a
compact constituent at $D$. His Lemma~13.1 gives a pair whose
Levi part induces that constituent. We keep the full path in
order to prescribe which pair in $D$ will be obtained. For
example, in \S\ref{sec:toral} with an unramified torus of degree
$n$ and depth $r\ge3$ the index $[A_1:A]$ is
$q^{(n^2-n)(\lceil r/2\rceil-1)}$.
\end{rem}

\begin{rem}\label{rem:sc}
For $V=0$ we have $M=G$, $S=K_x=D$, $\theta=\tau$ and
$\sigma=\eta$. Taking $\mu=\gamma$ gives $J=A$, $L=B$ and
$\lambda=\xi$. Thus we recover exactly the compact form of
the refined pair in \cite[\S5.9]{YYsc}. When the center is compact,
$K_x=G_{[\bar x]}$ and compact induction of $(J,\lambda)$ gives
$\rho$ itself. In general the compact type specifies an inertial
class. To obtain its representations one can complete $\sigma$
to the reduced fixer as in Lemma~\ref{lem:complete}, compactly
induce, and allow unramified twists. No extension of the individual
compact constituent to the whole reduced fixer is assumed.
\end{rem}

\chapter{The two paths}\label{ch:paths}

We now have a pair $(S,\sigma)$ in $G$ and a pair $(D,\eta)$
in $M$, with $\sigma$ the pure lift of $\eta$. A path refines
each pair as in \cite[\S\S2.3 and 5.9]{YYsc}. Do the two
refinements agree? We will compare the two spaces by projection and then
compute the discrepancy in terms of their Heisenberg groups.

We use the notation of \S\ref{sec:compact}, with $r=\depth\rho$.
We can start either
with the data of Theorem~\ref{main:A}, using
Corollary~\ref{cor:compactback}, or with a prescribed
$(A,\xi)$ as in Theorem~\ref{main:B}, using Lemma~\ref{lem:input}.
In the second case we may take any $x$ on the flat $\Pi$. Write
$S=ND$ and let $\Lambda$ on $\cE$ be the pure lift of $\eta$.
In the first case these are the group $S$ of \eqref{eq:plane}
and the representation $\sigma$ of \eqref{eq:out}. In the second
case we will verify this identification at the points used to
obtain covers.

\section{The space of a lifted path}\label{sec:pathspace}
List the successive distinct groups
\[
  N=N_1\supsetneq\cdots\supsetneq N_{l+1}=G_{x,r+},
  \qquad D_i=N_i\cap M .
\]
For each $1\le i\le l$ there is a jump $t_i\in(0,r]$ with
$(N_i,N_{i+1})=(G_{x,t_i},G_{x,t_i+})$. When the endpoints
coincide we take $l=0$. Intersection with $M$
gives the chain used to define $\mu$, with possible repetitions,
since a change of the intersection forces a change of the group.
Repeat the terms of $\mu$ when $D_i$ repeats. For each $i$ let $\gamma_i$
be the pure lift of $\mu_i$ to $N_i$. Define
\begin{equation}\label{eq:path}
 \gamma=(\gamma_i)_i,\quad
 p_\gamma=\prod_i p_{\gamma_i},\quad
 L=p_\gamma \cE,\quad
 J=\Stab_S(\gamma),\qquad H_i=J\cap N_i ,
\end{equation}
where $p_{\gamma_i}$ projects to the full $\gamma_i$-isotype. The factors
commute by nesting. Each class projector is defined on any smooth module.
The product depends on the path and does not involve a choice of copies.

\begin{lem}\label{lem:path}
The tuple $\gamma$ occurs in $\cE$, that is, $L\ne0$.
We have $J=\Stab_S(L)$ and $J\cap D=A$. The
$J$-action on $L$ is irreducible with induction to $S$ equal to
$\Lambda$. Put $E_P=\cE^{N_P^+}\simeq\eta$. For every $P$ the map
\begin{equation}\label{eq:project}
         p_\gamma:E_P[\mu]\xto L^{(H_1)_P^+}
\end{equation}
is an $A$-isomorphism. Also $N_{l+1}$ acts trivially on $\cE$.
\end{lem}
\begin{proof}
Equip $\cE$ with an invariant Hermitian product. Take
$0\ne v\in E_P[\mu]$, which exists by $E_P\simeq E$ and
Lemma~\ref{lem:input}. Put $w=e_{N_P^-}v$. Then $w\ne0$ by
Lemma~\ref{lem:pure}, and $w\in E_{\bar P}[\mu]$ since the
average commutes with $D$. For a tuple $\alpha$ of classes
$\alpha_i\in\Irr N_i$ put $p_\alpha=\prod_i p_{\alpha_i}$.
The simultaneous orthogonal decomposition gives
\[
             0<\|w\|^2=\langle v,w\rangle
                 =\sum_\alpha\langle p_\alpha v,p_\alpha w\rangle .
\]
In any nonzero term, both $p_{\alpha_i}v$ and $p_{\alpha_i}w$
are nonzero for each $i$. The individual projector $p_{\alpha_i}$
commutes with $N_i$, though $p_\alpha$ need not. Thus these two
vectors are fixed by $(N_i)_P^+$ and $(N_i)_P^-$ respectively,
and both lie in the $\mu_i$-isotype under $D_i$. It follows that
$\alpha_i$ is pure with label $\mu_i$, hence $\alpha_i=\gamma_i$.
Consequently $p_\gamma v\ne0$ for every such $v$. This proves
occurrence of $\gamma$ and injectivity on $E_P[\mu]$. Its last
class $\gamma_{l+1}$ is the pure lift of the trivial class, hence
trivial. Since $N_{l+1}$ is normal in $S$, its nonzero fixed
space is all of $\cE$.

The path projectors are permuted by $S$. Distinct translates of $L$ are
orthogonal and span $\cE$, so $J$ is the stabilizer of $L$ and the natural
map $\Ind_J^S L\to \cE$ is an isomorphism. A proper nonzero $J$-submodule
would induce a proper nonzero submodule. Conjugation by $D$ transports
the lifts and their labels, so $J\cap D=A$.

The projector $p_\gamma$ commutes with $J$. Thus its restriction
to $E_P[\mu]$ is $A$-equivariant and takes values in
$L^{(H_1)_P^+}$. For any other Levi path in $E_P$, choose an
index $i$ at which it differs from $\mu$. The projector
$p_{\gamma_i}$ kills this summand, since the $(N_i)_P^+$-fixed
space in the $\gamma_i$-isotype is $\mu_i$-isotypic. Thus $L$
is orthogonal to every other Levi path space in $E_P$, or
equivalently $e_{N_P^+}L\subseteq E_P[\mu]$.

For $z\in L^{(H_1)_P^+}$ compute $e_{N_P^+}z$ by summing over
the cosets of $(H_1)_P^+=N_P^+\cap J$. Each coset other than
the identity sends $z$ into a different path summand. Hence
\[
      p_\gamma e_{N_P^+} z=[N_P^+:(H_1)_P^+]^{-1}z .
\]
This proves surjectivity and gives the inverse of
\eqref{eq:project} explicitly. On $L^{(H_1)_P^+}$ it is
$[N_P^+:(H_1)_P^+]\,e_{N_P^+}$.
\end{proof}

\subsection{Stabilizers of the path}

The following is true for all $x\in\Pi$. It gives the reason
for working with every group in the chain.
\begin{lem}\label{lem:factor}
For every $P$ the groups in \eqref{eq:path} have factorizations
\[
 J=(H_1)_P^- A(H_1)_P^+,\qquad
 H_i=(H_i)_P^-(A\cap D_i)(H_i)_P^+ ,
\]
also in reverse order. For every $i$, $L|_{H_i}$ is isotypic.
\end{lem}
\begin{proof}
Factor $g\in J$ as $bma$ in $N_P^- D N_P^+$. For every $i$,
\[
          {}^{a}{\gamma_i}\simeq{}^{m^{-1}b^{-1}}{\gamma_i}.
\]
On the left the positive fixed space has label $\mu_i$ since $a$
normalizes $(N_i)_P^+$ and $[a,D_i]\subseteq(N_i)_P^+$. The right side
has negative fixed space with label ${}^{m^{-1}}{\mu_i}$. As these are
isomorphic representations of $N_i$, both fixed spaces are nonzero.
Lemma~\ref{lem:pure} identifies their labels and identifies the common
class with $\gamma_i$. Varying $i$ gives $m\in A$ and shows that both
signed factors stabilize every $\gamma_i$. Intersect with $N_i$ using
\eqref{eq:products} and uniqueness. Use $\bar P$ for the other order.

For isotypy, let $X_i$ be a model of $\gamma_i$. The preceding
projectors commute with $N_i$, so for a multiplicity space $Z_i$
with trivial $N_i$-action we may write
\[
    \bigcap_{j\le i}\cE[\gamma_j]\simeq X_i\otimes Z_i,\qquad
    L\simeq X_i'\otimes Z_i,\qquad
    X_i'=\bigcap_{j\ge i}X_i[\gamma_j] .
\]
Indeed the remaining projectors act on the first factor alone.
Since $L\ne0$, we have $X_i'\ne0$. Every element of $N_i$
fixes the preceding classes by inner conjugacy. Thus $H_i$ is
the stabilizer in $N_i$ of the suffix $(\gamma_i,\ldots,\gamma_{l+1})$.
The distinct $N_i$-translates of $X_i'$ lie in distinct suffix
summands and their direct sum is all of $X_i$ by irreducibility.
The same argument as in Lemma~\ref{lem:path} shows that $X_i'$
is irreducible under $H_i$. The second isomorphism now gives
the isotypy. This is the argument of \cite[(2.4.4)]{YYsc}.
\end{proof}

\section{Matching the paths}\label{sec:matching}

Return to a given $x,\tau,\sigma,\gamma$ in
Theorem~\ref{main:A}. Choose $M$ by Proposition~\ref{lem:levi}
and $\mu$ by Corollary~\ref{cor:compactback}. Denote the lifted
path of \eqref{eq:path} for the moment by $\gamma^*$. Its
first term is $\tau$. For $M=G$ take $\mu=\gamma$.
In the following lemma assume $M\ne G$.

\begin{lem}\label{lem:align}
Given the path $\gamma$ over $\tau$, we may conjugate the apartment
and Levi data by an element of $N$ so that $\gamma=\gamma^*$ for
the transported data. For any regular $v\in V$ the resulting radical
$U$ then has $L^{J\cap U}\ne0$. If an extension of $v$ with this
nonvanishing has already been specified, the matching can be made
without changing $U$.
\end{lem}
\begin{proof}
Transitivity of $N$ on the paths over $\tau$ proves the first
assertion. Conjugation by this element of $N$ transports
$\eta$ and its path, leaves $\tau$ unchanged and changes
$\sigma$ by an inner conjugation in $S$. After matching, put
$H=H_1=J\cap N$. Lemmas~\ref{lem:path} and \ref{lem:factor} give,
for every $P=MU$ and its opposite,
\begin{equation}\label{eq:matched}
 \begin{gathered}
    J=H^- A H^+,\qquad H=H^- H_M H^+,\qquad J\cap M=A,\\
    H^+=H\cap U=J\cap U,\qquad
    H^-=H\cap\bar U=J\cap\bar U,\qquad H_M=H\cap M,\\
            L^{H^+}\simeq B\simeq L^{H^-}\quad\text{as }A\text{-modules}.
 \end{gathered}
\end{equation}
In particular the required extension exists.

For the last assertion begin with an apartment realizing the
specified $U$ and the plane $V$. This is possible since any two
extensions of the germ have $N$-conjugate radicals, and $N$ fixes
all germs. Transport the Levi data and $\gamma^*$ by the same
element of $N$, keeping the given $\gamma$ fixed. Since $S\cap U=N^+$ by \eqref{eq:products},
we have $J\cap U\subseteq N^+$. Write $\gamma={}^{amb}\gamma^*$ using
$a\in N^+$, $m\in N_M$, $b\in N^-$. For $0\ne z\in L^{J\cap U}$
the average $e_{N^+}z$ is nonzero. Indeed its projection back to
$L$ is $[N^+:J\cap U]^{-1}z$, since the other cosets translate
$L$ to distinct path summands. The $\gamma_i$-projector commutes
with $N_i$ and has nonzero value on $e_{N^+}z$ because
$\langle e_{N^+}z,z\rangle=\|e_{N^+}z\|^2>0$ in an invariant
Hermitian metric. Hence $\gamma_i$ has $(N_i\cap U)$-invariants.

It follows that $\,{}^b\gamma_i^*$ also has these invariants,
since $am$ normalizes $N_i\cap U$. Its negative fixed space
has the original label, because $b$ normalizes $N_i\cap\bar U$
and $[b,N_i\cap M]\subseteq N_i\cap\bar U$. Uniqueness of the
pure lift gives $\,{}^b\gamma_i^*=\gamma_i^*$ at every $i$. Thus
$am$ suffices for matching and it preserves $U$.
\end{proof}

\section{The two Heisenberg spaces}\label{sec:heis}

We again allow any $x$ on a prescribed flat. Use the path
$\gamma$ lifted from $\mu$, as we may in particular do after
Lemma~\ref{lem:align}. For a fixed $P=MU$ write $H=H_1$,
$H_M=H\cap M$, $H^+=J\cap U$, $H^-=J\cap\bar U$.
Then \eqref{eq:matched} holds by Lemmas~\ref{lem:path}
and~\ref{lem:factor}, including for $M=G$ with both signed
groups trivial. Put
\[
 L_0=L^{H^+},\quad J_0=\Stab_J(L_0),\quad
 \lambda(j)=\Lambda(j)|_L,\quad
 \lambda_0(j_0)=\Lambda(j_0)|_{L_0}
 \quad(j\in J,\ j_0\in J_0).
\]
The projection \eqref{eq:project} identifies $L_0$ with $B$
over $A$. In particular $A\subseteq J_0$ and
$\lambda_0|_A\simeq\xi$, so $\lambda_0$ is irreducible.
How much larger can $L$ be?

Let $H_+$ be the subgroup of $H$ acting by
scalars on $L$, and $H_{M,+}$ the subgroup of $H_M$ acting by
scalars on $B$. Write $\phi$ for the character on $H_+$. The subscript $+$ here refers to scalar action.
The superscripts in $H^\pm$ refer to the two radicals.
Define
\[
           \sympV_\gamma=H/H_+,\qquad \sympV_\mu=H_M/H_{M,+}.
\]
These are the symplectic spaces of \cite[Theorem~2.4.1]{YYsc},
with the commutator pairings taking values in the group $\mu_p$
of complex $p$th roots of unity.
That theorem applies to any path for the positive filtration by
its finite group proof. Write $\sympV^\pm$ for the images of $H^\pm$
in $\sympV_\gamma$.

Here the $H$-action on $L$ is isotypic for the Heisenberg
representation of $\gamma$, and likewise for $H_M$ on $B$.
Indeed Lemma~\ref{lem:factor} identifies the irreducible factor
by taking the suffix starting at the first group. In the Levi
repetitions leave the path space and its stabilizer unchanged.

\begin{prop}\label{prop:heis}
Inclusion identifies $\sympV_\mu$ with a symplectic subspace of
$\sympV_\gamma$, and
\begin{equation}\label{eq:split}
         \sympV_\gamma=\sympV_\mu\ \perp\ (\sympV^-\oplus\sympV^+),
\end{equation}
where $\sympV^-$ and $\sympV^+$ are totally isotropic and pair perfectly.
The inclusion of $L_0$ induces an isomorphism
$\Ind_{J_0}^J\lambda_0\simeq\lambda$, and one has
\begin{equation}\label{eq:ratio}
 J_0=(H_+\cap\bar U)\,A\,(H\cap U),\qquad
 [J:J_0]=\frac{\dim L}{\dim\xi}
       =|\sympV^+|=\left(\frac{|\sympV_\gamma|}{|\sympV_\mu|}\right)^{1/2}.
\end{equation}
Thus the size of the extra summand is independent of the parabolic.
\end{prop}
\begin{proof}
Every commutator in $H$ acts by a scalar. The commutators of
$H^\pm$ with itself and with $H_M$ lie in $H^\pm$. By
\eqref{eq:matched} they fix a nonzero vector, so act trivially.
Thus $\sympV^\pm$ are isotropic and orthogonal to the image of $H_M$.
The three images span by factorization. An element of the middle
image in its own radical is now orthogonal to the whole space,
hence zero. The commutator pairing on $H_M$ can be evaluated on
$L^{H^+}\simeq B$. Its radical is exactly $H_{M,+}$ by
\cite[Theorem~2.4.1]{YYsc} in the Levi. Consequently
$H_M\cap H_+=H_{M,+}$ and the middle image is $\sympV_\mu$.
In the orthogonal complement the two isotropic spaces span.
Their intersection is in the radical, and each pairs faithfully
with the other, proving \eqref{eq:split}.

The factors $A$ and $H^+$ preserve $L^{H^+}$. An element $h$ of
$H^-$ preserves that space exactly when $\phi([h,H^+])=1$,
since the commutators act by scalars and $L^{H^+}\ne0$.
Perfect duality makes this equivalent to $h\in H_+$. This proves
the group formula using \eqref{eq:matched}. Counting cosets gives
$[J:J_0]=|\sympV^-|=|\sympV^+|$. To see that the translates give
a direct sum, represent the cosets by $h\in H^-$. The group
$H^+$ acts on $\lambda(h)L_0$ by the character
$u\mapsto\phi(h^{-1}uh u^{-1})$. Distinct cosets give distinct
characters by perfect duality. The translates span $L$ by
irreducibility, which proves the induction formula and the
dimension ratio.
\end{proof}

In particular $L=L_0$ for one $P$ if and only if this holds
for every $P$, and the condition is exactly that the natural
map $\sympV_\mu\to\sympV_\gamma$ be onto. Compare the identification
of the two Heisenberg spaces in the proof of
\cite[Theorem~7.5]{KY}. Here we have used no genericity.
The criterion involves only the positive paths. The residual
multiplicities have canceled.

\section{Separating opposite jumps}\label{sec:generic}

There are two kinds of exceptional points on $\Pi$. Crossing a
zero of an affine root level can change $N$. There is another
change even where $N$ is fixed. Two positive jumps can exchange
their order, giving different chains of subgroups of the same
compact group. We specify the subdivisions used for these two
purposes.

Use an apartment for $M$ containing $\Pi$. By a \emph{candidate
level} $\ell$ on this apartment we mean the restriction of an
affine root in the unramified description of
\cite[\S\S1.2.1 and 1.6.3]{YYsc}, or a constant function given by
a torus jump there. We keep constant restrictions and both
gradients of multipliable roots. At $x$ a jump of the positive
filtration must be a value $\ell(x)$, although a candidate value
need not be a jump over $F$.

First cut $\Pi$ at the zeros of all nonconstant restrictions
to $\Pi$. For a second subdivision add the corresponding cuts
at $r$ and the hyperplanes $\ell=\ell'$ for pairs satisfying
\begin{equation}\label{eq:ties}
 \ell(x)=\ell'(x)\in[0,r]\quad\text{for some }x\in\Pi,
       \qquad d\ell|_{\avec_M}\ne d\ell'|_{\avec_M}.
\end{equation}
We can refine this subdivision further. For incidence arguments
we use the following version, in which all cells are bounded.
By a chamber on $\Pi$ we mean a relatively open cell of dimension
$d_M$, including a point when $d_M=0$.

\begin{lem}\label{lem:subdivision}
There is a locally finite $G$-equivariant subdivision of
$\BB(G)$ by apartment hyperplanes with the following properties.
\begin{enumerate}[label=\textup{(\roman*)}]
\item It refines the pullback of the subdivision of
\cite[Proposition~1.6.2]{YYsc}. Its closed cells are bounded convex
polytopes. All translates of $\Pi$ are subcomplexes.
\item The groups from $N_y$ through $G_{y,r+}$ in order, with
repetitions removed, are constant on each open cell. On $\Pi$
the subdivision refines both arrangements above.
\item Let $\Ch(\Pi)$ be the set of its chambers on $\Pi$.
For $x\in C\in\Ch(\Pi)$, all the data in \eqref{eq:path} are
constant up to the identification of the pure lifts on the same
groups. The group $S_C=N_xD$ fixes $\ol C$ pointwise.
\end{enumerate}
One may then subdivide barycentrically to remove inversions.
\end{lem}
\begin{proof}
In the reduced model apartment start with the uniform subdivision
of \cite[Proposition~1.6.2]{YYsc}. Add the hyperplanes of the
roots of $M$ translated
through the image of $x_M$, so their common intersection lifts
to $\Pi$. Include the cuts at $0$ and $r$. For any two candidate
levels $f,g$ with distinct gradients, include the entire
hyperplane $f=g$ if $f(y)=g(y)\in[0,r]$ for some point $y$
of the apartment.
Take all translates under the apartment normalizer.

For local finiteness consider the lattice of split cocharacter
translations in the reduced apartment. Only finitely many
candidate levels meet $[0,r]$ on a compact fundamental
parallelepiped. Every coincidence in the specified interval can
be brought there by a lattice translation, which transports
the family of levels to itself. Thus only finitely many pairs
are needed modulo translations. The gradients, including their
differences, take values in a fixed discrete subgroup of $\R$ on
this lattice by the rationality argument of \cite[\S1.6.3]{YYsc}.
This proves local finiteness even for the entire hyperplanes.
The same argument applies to the additional hyperplanes through
the Levi point. The full normalizer adds only finitely many
families since its linear part is finite and the cocharacter
translations have finite index in its group of translations.

Transport the subdivision to all apartments by $G$. The result
is independent of the transporter by invariance under the
normalizer. Two apartments can be carried to one another fixing
their intersection pointwise, as recalled in \cite[\S1.2]{YYsc}.
Thus the cuts agree on the intersection, which is already a
union of original facets. Local finiteness follows by working on the
finitely many original closed facets meeting a small bounded
neighborhood. Take the product with a periodic subdivision
into boxes for a basis of the translation lattice $\nu_G(G)$
in the central factor. All cells now have compact closures.

As a point moves in an open cell, a change of the ordered list
of relevant levels would require an equality or a crossing of
an endpoint. Thus the successive lists of root and torus factors
are fixed. The actual values of the depths may vary. Intersecting
with $G$ and deleting repetitions gives (ii), including cases in
which a candidate level yields no jump over $F$.
On a cell in $\Pi$ the signed factors and the intersections
with $M$ are now fixed, so the repeated list of Levi classes
and its pure lifts are fixed as well. For $y\in C$ we have
$N_x=N_y\subseteq K_y$, and $D$ fixes $\Pi$. Thus $S_C$ fixes
$C$ and, by continuity, $\ol C$ pointwise. Finally a stabilizer
of a simplex in the barycentric subdivision fixes its vertices
by their distinct original dimensions.
\end{proof}

\begin{lem}\label{lem:separate}
If $x\in C\in\Ch(\Pi)$, for each $i\le l$ and every parabolic
with Levi factor $M$ one has
\begin{equation}\label{eq:one}
       N_i^+=N_{i+1}^+\qquad\text{or}\qquad
       N_i^-=N_{i+1}^- .
\end{equation}
\end{lem}
\begin{proof}
A change of a radical factor requires a contributing root
level on that side. Indeed if none of the corresponding
inequalities changes, the ordered root product on that side
over the unramified field is unchanged, as is its intersection
with the rational radical. At the jump all contributing levels
have the same linear part on $\avec_M$, by \eqref{eq:ties}.
For a vector defining the parabolic, the two radical factors
would require strictly opposite signs of this linear part.
\end{proof}

\section{The pair in a chamber}\label{sec:decomp}

For $x\in C\in\Ch(\Pi)$ write $S_C,\Lambda_C,J_C,\lambda_C$
for $S,\Lambda,J,\lambda$ at $x$. We explain first why the
common construction applies to these points.

\begin{prop}\label{prop:recover}
Let $\theta$ be the initial class of the prescribed path $\mu$
and let $\tau$ be its pure lift to $N$. Suppose no affine root
level nonconstant on $\Pi$ vanishes at $x$. Then $\tau$ is
selected, its plane $V$ is $\avec_M/\avec_G$, and the pointwise
fixer of $V$ in $K_x$ is $ND$. The pure lift $\Lambda$ satisfies
\eqref{intro:rule}. These assertions apply in particular on
every chamber.
\end{prop}
\begin{proof}
The class $\theta$ occurs in the canonical space of $\rho$,
so it is selected and its plane $V_M$ is zero by
\cite[Theorem~5.3.1]{YYsc}. Its lift is selected by
Theorem~\ref{local:transfer}. For $M\ne G$ choose a regular
direction $v$ of $\avec_M/\avec_G$. It and its opposite are
admitted by purity. The absence of the specified zero walls
implies $G_{x,0}\cap U=N^+$ as in \eqref{eq:parahoric}.
Thus $v$ has a unique opposite even in the ambient link by the
simple transitivity in the proof of Lemma~\ref{lem:germs}. Now
Proposition~\ref{prop:product} gives $V=\avec_M/\avec_G$.
For $M=G$ this follows directly from $V_M=0$.
The group assertion follows from Proposition~\ref{lem:levi}
and the assertion on $\Lambda$ from Lemma~\ref{lem:input}
and Theorem~\ref{thm:residual}.
\end{proof}

\begin{prop}\label{prop:descent}
For $x\in C$ the same pair $(J,\lambda)$ has, for every $P$ with
Levi $M$, the following properties.
\begin{equation}\label{eq:main}
\begin{gathered}
 J=J_P^- A J_P^+=J_P^+ A J_P^-,\qquad
 \lambda(J_P^\pm)=1,\qquad J\cap M=A,\\
 \Ind_J^S\lambda\simeq\Lambda,\qquad
 \lambda|_A\simeq\xi,\qquad \Ind_A^D\xi\simeq\eta .
\end{gathered}
\end{equation}
Both induction isomorphisms are given by the inclusions of the indicated summands.
\end{prop}
\begin{proof}
We show that the extra summand in \eqref{eq:split} vanishes.
Fix $P$. Let $\sympV_i$ be the image of $H_i$ in $\sympV_\gamma$,
and let $\sympV_i^\pm$ be the images of its two signed factors.
By \cite[Theorem~2.4.1]{YYsc} the restricted form on $\sympV_i$
is nondegenerate. By Lemma~\ref{lem:factor} the images of
the three factors span it. The two signed images are isotropic
and orthogonal to the middle image. As in the proof of
Proposition~\ref{prop:heis} they pair perfectly with one
another. In particular
$\dim_{\F_p}\sympV_i^+=\dim_{\F_p}\sympV_i^-$.

By Lemma~\ref{lem:separate} at least one of the two signed
factors of $H_i=J\cap N_i$ stays unchanged on passing to
$H_{i+1}$. Since $\sympV_{i+1}^\pm\subseteq\sympV_i^\pm$ and the signed
dimensions are equal at each step, both images stay unchanged. They are zero at $l+1$ by
Lemma~\ref{lem:path}. Consequently $\sympV^+=\sympV^-=0$.
Equation~\eqref{eq:ratio} gives $L=L^{H^+}$ and the same
argument applies to the opposite parabolic. The projection
\eqref{eq:project} now identifies $L$ with $E_P[\mu]\simeq B$
over $A$. The induction assertions are Lemmas~\ref{lem:path}
and~\ref{lem:input}.
\end{proof}

\begin{cor}\label{cor:cosheaf}
For every smooth $G$-module $Y$ we have $Y[\lambda]=p_\gamma Y[\Lambda]$.
Let $\mathcal V(H,\theta)$ be the equivariant cosheaf on the discrete set
$G/H$ with fiber $\theta$ at $H$. For the finite map $q:G/J\to G/S$ one
has
\[
          q_*\mathcal V(J,\lambda)\simeq\mathcal V(S,\Lambda).
\]
\end{cor}
\begin{proof}
By reciprocity and \eqref{eq:main}, the only irreducible $S$-module
containing $\lambda$ is $\Lambda$, in which it occurs once, on $L$. This
proves the equality. As in \cite[\S2.1]{YYsc} the fiber of the direct image
at $S$ is the direct sum over $S/J$, with action $\Ind_J^S\lambda$.
\end{proof}

\section{Passage through a wall}\label{sec:ties}

We identify $L_0$ of \S\ref{sec:heis} with the path space at
a nearby chamber point. At zero the compact group can grow.
At positive depth a group can be inserted between two old ones.

Let $M\ne G$. Suppose that for the initial lifted class $\tau$
at $x$ one has
\begin{equation}\label{eq:matchplane}
                        V=\avec_M/\avec_G.
\end{equation}
This holds in the common construction after Lemma~\ref{lem:align}.
It holds off the nonconstant zero walls by Proposition~\ref{prop:recover}.
For a prescribed Levi subgroup at an arbitrary point of its flat
it is an actual hypothesis. Use the lifted path of $\mu$ and
write $\sigma=\Lambda$.

Fix $P=MU$ defining the polarization. Take a velocity $v$ in
$\avec_M$ defining $P$ and put $y=x+\epsilon v$ for
$0<\epsilon\ll1$.

We may perturb the velocity in the open cone defining $P$ to
avoid the finitely many hyperplanes through $x$ of the chamber
subdivision on $\Pi$ in Lemma~\ref{lem:subdivision}. This changes
neither $U$ nor $L_0$. The new reduced direction still belongs to
$V$ and has a unique admitted opposite. We use $v$ for it.
Write $N_y=G_{y,0+}$, $S_y=N_yD$ and let $\Lambda_y$ be the pure
lift of $\eta$ to $S_y$.

\begin{lem}\label{lem:zero}
There is an isomorphism $\Ind_S^{S_y}\sigma\simeq\Lambda_y$.
Under this realization the $\tau$-isotype for $N$ in $\Lambda_y$
lies entirely in the identity fiber.
\end{lem}
\begin{proof}
Put $B^+=G_{x,0}\cap U$. The first-step formula \eqref{eq:first} gives
\[
 N_y=N^-N_MB^+,\qquad
 S_y=N^-D B^+= S B^+=B^+ S\ \subseteq K_x .
\]
Thus $N$ is normal in $S_y$. Also $S_y$ fixes $v$, since $D$
fixes the flat and $B^+$ fixes the forward ray. Any $g\in S_y$
stabilizing $\tau$ preserves $X$. It must therefore fix $-v$.
Lemma~\ref{lem:germs} gives $\Stab_{S_y}(\tau)\subseteq S$.
Consequently distinct fibers over $S_y/S$ contain disjoint sets
of $N$-classes. In fact the sets are the translates of the single
$S$-orbit of $\tau$, and
$\,{}^{g_1s_1}\tau={}^{g_2s_2}\tau$ with $s_i\in S$ forces
$g_2^{-1}g_1\in S$. This proves the isotype assertion and
irreducibility of the induction, by projecting a nonzero submodule
to a fiber and using irreducibility there.

It remains to identify the irreducible induction. Its identity
fiber contains nonzero $N^-$-invariants.
Averaging its $N^+$-fixed space over $B^+$ gives a copy of $\eta$
in the $B^+$-fixed space, since $D$ normalizes $B^+$ and projection
back to the identity fiber multiplies by $[B^+:N^+]^{-1}$.
Indeed $B^+\cap S=N^+$, and every other coset sends that
fiber to a different one.
The pure lift lemma now identifies the induced module.
\end{proof}

\begin{prop}\label{prop:move}
Lift the same Levi path $\mu$ at $y$. In the induced model of
Lemma~\ref{lem:zero}, its path space $L_y$ and path stabilizer
$J_y$ satisfy
\begin{equation}\label{eq:polar}
 L_y=L^{H^+}\subseteq L,\qquad
 J_y=\Stab_J(L^{H^+})=\Stab_S(L^{H^+}).
\end{equation}
Writing $\lambda_y$ for the action on $L_y$, inclusion induces
$\Ind_{J_y}^{J}\lambda_y\simeq\lambda$.
\end{prop}
\begin{proof}
Extend both chains through $r'>r$ so close to $r$ that no
candidate level at $x$ lies in $(r,r']$.
The added Levi classes and their pure lifts beyond $r$ are
trivial. By Lemma~\ref{lem:path} these extra groups at $y$
already act trivially on $\Lambda_y$.

Choose $0<t_0<r'$ below all positive candidate values at $x$.
For small $\epsilon$ we have $G_{y,t_0}=N$. Bracket each positive
candidate value at $x$ up to $r'$ in a separate interval inside
$(t_0,r')$. At the endpoints of these intervals the filtration
groups are unchanged for small $\epsilon$, by local finiteness and
the strict inequalities there. Thus the old chain occurs in order
in the new one. On a common group the intersections with $M$
and the two radicals are the same. The two paths use the same
Levi class there, hence the same pure lift. In particular both
use $\tau$ at $N$. By
Lemma~\ref{lem:zero}, $L_y$ therefore lies in the identity fiber
and the other common projectors give $L_y\subseteq L$.

We show $H^+\subseteq J_y$. Every inserted group before $N$
contains $H^+$, so its class is fixed by inner conjugation.
Consider an inserted group $Q$ strictly between $N_i$ and
$N_{i+1}$ at an old jump $t_i>0$. Let $\beta$ be its lifted class
and write $Q^\pm$ and $N_i^\pm$ for intersections with the two
radicals. Negative slopes cross first as the depth increases at
$y$, and positive slopes last. Thus
\[
 Q\supseteq (N_i\cap M)N_i^+
              \qquad\text{or}\qquad Q^-=N_{i+1}^- .
\]
Indeed write $Q=G_{y,u}$ in the interval about $t_i$. For
$u\le t_i$ the Levi and positive factors of $N_i$ are still
present. For $u>t_i$ all the negative factors that jump at $t_i$
at $x$ have already jumped at $y$. These assertions hold on
ordered root factors before descent and then by intersection.

Take $h\in H^+\subseteq N=G_{y,t_0}$. In particular $h$ normalizes
$Q$, a filtration group at $y$ of depth greater than $t_0$.
Since $h\in J$, it has an implementing operator on $\gamma_i$.
The nonzero space $L_y$ lies in the three isotypes of
$\gamma_i,\beta,\gamma_{i+1}$ on $N_i,Q,N_{i+1}$, respectively.
Thus $\beta$ occurs in $\gamma_i|_Q$ and $\gamma_{i+1}$ occurs
in $\beta|_{N_{i+1}}$.
We check that $h$ preserves $\beta$ in each of the two cases.
In the first we use the fixed space in $\gamma_i$, in the
second the occurrence of $\gamma_{i+1}$.
In the first alternative the $\beta$-isotype in $\gamma_i$
meets the $N_i^+=Q^+$-fixed space and is stable under $N_i\cap M$.
Indeed a copy of $\beta$ has nonzero $Q^+$-fixed vectors by
purity. The isotype therefore contains that whole fixed space by
irreducibility of the label. Since $h$ normalizes both $N_i$
and $U$, its operator preserves this fixed space. Hence the
$\beta$- and $\,{}^h\beta$-isotypes meet.

In the second alternative
$\,{}^h\beta$ still contains $\gamma_{i+1}$, hence has $Q^-$-invariants.
Its positive fixed space has the original label since $h$ normalizes
$Q^+$ and $[h,Q\cap M]\subseteq Q^+$. Purity proves
$\,{}^h\beta=\beta$ in this case too.

Now $J_y\cap U$ acts trivially on $L_y$ by
Proposition~\ref{prop:descent}. Hence $L_y\subseteq L^{H^+}$.
Both spaces have dimension $\dim\xi$ by that proposition and
\eqref{eq:matched}. This proves equality. A stabilizer in $S_y$
of this nonzero space must preserve the identity fiber, hence
belongs to $S$. In $S$ it must preserve $L$, since distinct old
path summands have zero intersection. This proves the group
identities. The induction formula follows from Proposition~\ref{prop:heis}.
\end{proof}

The uniqueness of the admitted opposite implied by \eqref{eq:matchplane}
is essential to the proof of Lemma~\ref{lem:zero}. The computation of $L^{H^+}$ in Lemma~\ref{lem:path} and the
dimension formula \eqref{eq:ratio} used no hypothesis on $V$.

\subsection{Two walls for the general linear group of degree two}

\begin{ex}\label{ex:two-lines}
Take $G=\GL_2(F)$, $M$ the diagonal torus and $\rho=(\chi,1)$,
where $\chi$ is trivial on $1+\fp_F^2$ and nontrivial on
$1+\fp_F$. Let $a$ be the depth at $x$ of an upper root element
whose off-diagonal entry has valuation zero. For $0<a<1$ the upper root, lower root and torus contribute
the levels $a,1-a,1$, respectively, through depth one.
The first two coincide when $a=1/2$. We have $S=I$, the
upper Iwahori. Put
\[
   J_0=\{g\in I:g_{21}\in\fp_F^2\},\qquad \lambda_0(g)=\chi(g_{11}).
\]
This is a character since the correction to the product of the
two diagonal entries in position $(1,1)$ has valuation at least two.
Let $u_\pm$ be the two elementary root homomorphisms. In
$\Ind_{J_0}^I\lambda_0$ choose a nonzero vector $f_0$ in the
inducing copy and set $f_s=u_-(\varpi_F\tilde s)f_0$ for
$s\in\bk$, where $\tilde s$ lifts $s$. These vectors are
independent of the lifts and form a basis, since the translating
elements represent $I/J_0$. Lower translations permute the
basis transitively. For $b\in\cO_F$ and $t=\varpi_F\tilde s$,
\[
 u_-(-t)u_+(b)u_-(t)
 =\begin{pmatrix}1+bt&b\\-bt^2&1-bt\end{pmatrix}\in J_0,
 \qquad u_+(b) f_s=\chi(1+bt)f_s .
\]
The characters of $\cO_F$ so obtained are distinct since
$\chi$ induces a nontrivial additive character on
$(1+\fp_F)/(1+\fp_F^2)\simeq\bk$. Together with transitivity
this proves irreducibility even on $N$. The two fixed lines
are $\C f_0$ and $\C\sum_s f_s$. For diagonal units $d,e$ we
have $\diag(d,e)f_s=\chi(d) f_{\overline{e/d}\,s}$, so both
lines have label $\rho|_D$ and the induced representation is
$\Lambda$.

At $a=1/2$ the two roots jump together. At the next group the
upper and lower entries lie in $\fp_F$ and $\fp_F^2$, and the
root groups at these valuations act trivially by the formulas
above. The diagonal principal units act by scalars, and the
groups at depth greater than one act trivially. Consequently
there is only one path space in $\cE$ and $H=N$. For $a>1/2$ the upper
group persists after the first jump. Proposition~\ref{prop:move}
selects $\C f_0$ on this side and $\C\sum_s f_s$ for $a<1/2$,
since the order of the jumps is constant on either interval.
Their stabilizers are $J_0$ and
$\{g\in I:g_{12}\in\fp_F\}$ respectively, as follows from the
action just computed. Their images modulo $\fp_F$ have different
orders, so the two subgroups are not conjugate in $I$.

We can now check the quantifier in the direct test of
\S\ref{sec:choice}. Fix $1/2<a<1$, so the refined pair is
$(J_0,\lambda_0)$. For the upper radical $U$ the whole line
is fixed by $J_0\cap U$. Put $t=\varpi_F$. The radical
$U'=u_-(-t)Uu_-(t)$ represents the same germ since
$u_-(-t)\in N$. But the displayed matrix belongs to
$J_0\cap U'$ for every $b\in\cO_F$, and its character is
$\chi(1+bt)$, nontrivial for some $b$. Thus
$\lambda_0^{J_0\cap U'}=0$.
\end{ex}

\begin{ex}\label{ex:zero}
With the same $\chi$ take $a=0$ at the hyperspecial vertex
of the standard lattice, with $N=1+\varpi_F\Mat_2(\cO_F)$.
Set
\[
         \tau(1+\varpi_F X)=\chi(1+\varpi_F X_{11}).
\]
This is the distinct-eigenvalue case of Example~\ref{ex:vertices},
with $B=\diag(1,0)$ and residue character defined by $\chi$.
Thus $V$ is the diagonal apartment direction and $S$ is the
inverse image of the diagonal torus under reduction. On $S$ take $\sigma(g)=\chi(g_{11})$. This is a
character since each off-diagonal entry lies in the maximal ideal.
The two coordinate radicals have fixed vectors and all other germs
are excluded already by $\tau$. Hence \eqref{intro:rule} holds.

Here $J=S$ and $L$ is a line. Moving a little in the upper
direction enlarges $S$ to the upper Iwahori. Its index over $S$
is $q$. Lemma~\ref{lem:zero} gives an irreducible representation
of dimension $q$ there. By Proposition~\ref{prop:move} the
path at $y$ selects the original line. Here the zeroth step
changes the compact group and leaves the refined pair unchanged.
\end{ex}

\chapter{Terminal costalks and Jacquet modules}\label{ch:local}

Let $P=MU$ be a parabolic subgroup of $G$. We shall determine the
image of the terminal costalk at $x$ in an admissible quotient
of a Jacquet module. Over the building of $M$ the answer is the
terminal costalk of the quotient.
At the other points one first retracts along $U$. In particular,
the answer is constant on the central flats of $M$.

We shall use Theorem~\ref{local:transfer} in both directions.
The inclusion of the image in the costalk will be needed for
detecting the component, and the reverse inclusion for computing
multiplicities. For an arbitrary smooth quotient the reverse inclusion
will follow in Proposition~\ref{rec:all}, after the construction
of covers.

\section{The terminal cosheaf}\label{local:terminal}

Recall the selected classes of \S\ref{sec:opposition}. For a smooth $G$-module $Y$ put
\begin{equation}\label{local:def}
             \T_x^G(Y)=\bigoplus_{\tau\ \mathrm{selected}}Y[\tau].
\end{equation}
The sum is over isomorphism classes and includes the full isotypic
space of each class. We allow infinite-dimensional costalks.
For an irreducible $Y$,
$\T_x^G(Y)=\Endsp_{\bar x}(Y)$ by \cite[Theorem~2.7.1]{YYsc}.

\begin{prop}\label{local:extension}
On the pullback of the subdivision of \cite[Proposition~1.6.2]{YYsc},
with any further equivariant subdivision, \eqref{local:def} defines
an exact functor $Y\mapsto\T^G(Y)$ to $G$-equivariant cellular
cosheaves. The maps from a cell to its faces are inclusions. The
functor commutes with arbitrary direct sums.
\end{prop}
\begin{proof}
Suppose $x$ belongs to a face of the closure of the cell of $y$,
allowing the cell itself. Then $N_x,N_y\subseteq G_{x,0}$, by
incidence of the original facets. Decompose $Y$ under the compact
group $G_{x,0}$. For each irreducible summand $B_0$ embed $B_0$
in an irreducible $G$-module $V$ as in \S\ref{sec:opposition}. For $z=x,y$ the
intersection $B_0\cap\T_z^G(Y)$ is the image on $B_0$ of the
sum of the selected $N_z$-projectors. Thus it identifies with
$B_0\cap\T_z^G(V)$. For $V$ the inclusion from $y$ to $x$,
with equality in the same cell, follows from the cosheaf
property \cite[Theorem~1.1.1 and Proposition~1.6.2]{YYsc}.
Summing over $B_0$ proves the assertion for $Y$.
Conjugation transports the test, and the incidence maps compose
since all spaces lie in $Y$. Exactness at each cell and compatibility
with direct sums follow from compact semisimplicity.
\end{proof}

\section{Images of costalks}\label{local:images}

Write $r_P^G Y=\delta_P^{-1/2}\otimes Y_U$ and let
\[
               j:Y\xrightarrow{j_P}r_P^G Y\twoheadrightarrow W'
\]
be the composite of Jacquet projection with an $M$-quotient. Thus
$j(um y)=\delta_P(m)^{1/2}m j(y)$ for $u\in U$, $m\in M$.
For the next two lemmas take $x=\iota(x_M)$ and put
$N=N_x$, $N_M=N\cap M$. For $M\ne G$ let $v$ be a regular
direction of $\avec_M/\avec_G$ defining $P$ as in
\S\ref{local:transverse}, with opposite $-v$ defining $\bar P$.

\begin{lem}\label{local:align}
Let $R\subseteq\T_x^G(Y)$ be an irreducible $N$-submodule with
$j(R)\ne0$. An element $u\in U\cap G_{x,0}$ can be chosen so that
$uR$ is pure for the given opposite pair $P,\bar P$.
Then $j(R)=j(uR)$ is an irreducible $N_M$-module of the selected
class labeling $uR$.
\end{lem}
\begin{proof}
Since $j e_{N^+}=j$, we have $R^{N^+}\ne0$. If $M\ne G$, the
direction $v$ is therefore admitted at $0+$ and has an admitted
opposite at that cut. The group $U\cap G_{x,0}$ is transitive on
the ambient opposites of $v$. Move the admitted opposite to $-v$
by $u$ in this group. The module $uR$ is still selected at $x$
and has both fixed spaces nonzero. For $M=G$ take $u=1$.
The equality $j e_{N^+}=j$ shows that the image of $uR$
equals that of $(uR)^{N^+}$. The latter space
affords the irreducible label, selected by
Theorem~\ref{local:transfer}, and $j$ is $N_M$-equivariant.
\end{proof}

For the other inclusion we record a lifting observation which
will also be used with the compact fixer in the Levi. Put
$D=\Stab_M(x_M)$.

\begin{lem}\label{local:lift}
Let $Q$ be $S=ND$ or any positive filtration group at $x$,
and set $B=Q\cap M$. For $\beta\in\Irr B$ let $\delta$ be
its pure lift to $Q$. If $W'[\beta]$ is finite
dimensional, then
\begin{equation}\label{local:isotype}
          j(Y[\delta])=j\big((Y[\delta])^{Q^+}\big)=W'[\beta].
\end{equation}
\end{lem}
\begin{proof}
The first equality follows from $j e_{Q^+}=j$, and the label gives
the inclusion in $W'[\beta]$. Lift the whole space $W'[\beta]$ by
a $B$-equivariant section of $j$, using compact semisimplicity.
Take $a\in A_M$ such that $a^{-n}Q^-a^n$ contracts to $1$
as $n\to\infty$. The lifted space is fixed pointwise by some open
subgroup of $G$, so for large $n$ its translate by $a^n$ is
$Q^-$-fixed. It still lies in $Y[\beta]$ and maps onto $W'[\beta]$
because $a$ is central in $M$ and the modulus contributes only
a nonzero scalar. This last assertion uses the full isotypic space,
which is stable under $a$. Now average over $Q^+$. The image under
$j$ is unchanged, and Lemma~\ref{lem:pure} gives
\[
              e_{Q^+}e_{Q^-}Y[\beta]=(Y[\delta])^{Q^+}.
\]
This proves \eqref{local:isotype}.
\end{proof}

Proposition~\ref{rec:all} will remove the finiteness assumption
in this lemma. The case just proved suffices to construct the
covers used in that argument.

\begin{lem}\label{local:retract}
Each $U$-orbit in $\BB(G)$ meets $\iota\BB(M)$ in one point.
Write $\iota q_P(x)$ for this point in the orbit of $x$.
The map $q_P:\BB(G)\to\BB(M)$ is $P$-equivariant for the
action on $\BB(M)$ through $M$. On each closed original facet
the map $\iota q_P$ agrees with the action of one element of $U$.
\end{lem}
\begin{proof}
For $M\ne G$ take a ray from $x$ to an interior direction of the
face at infinity for $P$, with zero $\avec_G$-component. There is an apartment through the ray.
Indeed, every bounded initial segment lies in an apartment through
$x$. Such apartments are translates of a fixed one by $G_{x,0}$.
For each segment the transporters giving an apartment containing
it form a nonempty closed subset of this compact group. The subsets
are nested. The same argument with increasing two-sided segments
gives an apartment through any complete geodesic line.

The maximal split torus of the apartment through the ray
determines a Levi factor of $P$. Conjugate it to $M$ by an element
of $U$. This carries the apartment, in particular $x$, into
$\iota\BB(M)$.

If $x$ and $ux$ both lie in $\iota\BB(M)$, choose a direction
$v\in\avec_M$ defining $P$. The rays $x+tv$ and $ux+tv$ in the
embedded building correspond under $u$ since $u$ fixes their
endpoint at infinity. But $u$ fixes $x+tv$ for large $t$ by
exhaustion of $U$ along the ray \cite[\S1.2.2]{YYsc}. Translation
in the central factor is injective, so $ux=x$. Equivariance
follows by uniqueness. Finally move a point of the relatively open facet
into the embedded building by $u$. That building is a union of
apartments of $G$, so the entire transported closed facet lies
there. Uniqueness gives the assertion on the facet. For $M=G$
all assertions are immediate.
\end{proof}

\begin{thm}\label{local:image}
For every smooth $Y$ and every quotient $W'$ as above,
\[
                j(\T_x^G(Y))\subseteq\T_{q_P(x)}^M(W')
                            \qquad(x\in\BB(G)).
\]
If $W'$ is admissible there is equality. In this case $j$ gives
a $P$-equivariant epimorphism of cellular cosheaves
\begin{equation}\label{local:quotient}
 \delta_P^{-1/2}\otimes\T^G(Y)|_P
       \ \twoheadrightarrow\ q_P^*\T^M(W')
\end{equation}
with kernel at $x$ equal, as a subspace of $Y$, to
$\T_x^G(Y)\cap\ker j$.
\end{thm}
\begin{proof}
First let $x=\iota(x_M)$. Lemma~\ref{local:align} gives the
inclusion. For each selected $\theta\in\Irr N_M$, its pure lift
$\tau$ is selected by Theorem~\ref{local:transfer}. If $W'$ is
admissible then $W'[\theta]$ is finite dimensional, and
Lemma~\ref{local:lift} gives $j(Y[\tau])=W'[\theta]$. Summing
proves equality.

At any other point use $U$-invariance of $j$ and
Lemma~\ref{local:retract}. On each closed original facet take the
common refinement of the subdivision for $G$ and the pullback
under $q_P$ of the one for $M$. The retraction is affine on each such facet, and its restrictions
agree on overlaps. Hence the subdivisions fit together and are
locally finite. The pullback has costalk $\T_{q_P(x)}^M(W')$ at $x$ with
the corresponding inclusions on faces. The same map $j$ at every
point respects these inclusions, and the modulus twist gives
equivariance. This also describes the kernel.
\end{proof}

\begin{ex}\label{local:kernel}
Let $G=\GL_2(F)$, let $P$ be upper triangular and take
$Y=i_P^G\one$. Evaluation at $1$ gives the quotient $W'=\one$
of the normalized Jacquet module. At a point $x$ above the
standard vertex the trivial $N_x$-class is selected. By Iwasawa
decomposition and reduction modulo $\fp_F$ the space $Y^{N_x}$ is
the space of functions on $\mathbf P^1(\bk)$. Evaluation already
has a kernel of dimension $|\bk|$ on this subspace of $\T_x^G(Y)$.
\end{ex}

\section{The support and its flats}\label{local:flats}

Return to $\s=[M,\rho]_G$ with $\rho$ irreducible supercuspidal.
Choose $x_M\in\BB(M)$ above a canonical point of $\rho$ and put
$\Pi=\iota(x_M+\avec_M)$. Recall that in speaking of a flat we make
no assumption that it lies in a single apartment.

\begin{thm}\label{local:support}
Let $\pi$ be an irreducible representation in the component $\s$.
Then
\begin{equation}\label{local:orbit}
        \Supp\T^G(\pi)=G\Pi,\qquad \dim\Supp\T^G(\pi)=d_M.
\end{equation}
The $d_M$-dimensional flats in this support are precisely the
$G$-translates of $\Pi$.
\end{thm}
\begin{proof}
By the subrepresentation theorem, uniqueness of supercuspidal
support and adjunction \cite[Proposition~2.3(b), Theorems~2.5
and~2.9(a)]{BZ}, we may choose a parabolic $P=MU$ and a quotient
$r_P^G\pi\twoheadrightarrow\rho\otimes\chi$ for some unramified
character $\chi$ of $M$. Only one such parabolic is needed.
The twist is trivial on all the compact groups used in
\eqref{local:def}. Thus by \cite[Theorem~1.1.2]{YYsc} the support
of the target cosheaf in $\BB(M)$ is $M(x_M+\avec_M)$.
Theorem~\ref{local:image} gives $\Pi\subseteq\Supp\T^G(\pi)$.

Conversely, if $\T_y^G(\pi)\ne0$ its translates span $\pi$. Some
translate therefore has nonzero image in the chosen quotient.
A further translation by $U$ moves its point into $\iota\BB(M)$
without changing its image. By Theorem~\ref{local:image} that
point lies in $M\Pi$. This proves the equality of sets.

The translations induced by $A_M$ on $\Pi$ form a full lattice.
Let $B_0\subseteq\Pi$ be a compact closed fundamental parallelepiped,
allowing a point. We have a locally finite cover of $G\Pi$ by the
\emph{distinct sets} $gB_0$. To see this fix $b\in B_0$. If $gB_0$
meets a given compact set, $gb$ lies in a bounded set. There are
only finitely many possibilities for $gb$. Indeed in the reduced
building a bounded set meets finitely many facets, and there are
only finitely many induced isometries of a fixed facet onto
any one of them, since the isometry is determined by the images
of the vertices of its closure.
In the central factor the translations of $G$ form a lattice.
For each image of $b$ the possible $g$ form a coset of the compact
group $K_b$. The pointwise fixer of $B_0$ is open. Indeed the fixer of
its finitely many vertices is open and fixes their convex hull
by uniqueness of segments. Thus each
image of $b$ accounts for only finitely many sets $gB_0$.

A patch of an open cell of dimension greater than $d_M$ cannot be
covered by finitely many such closed sets. Each intersection has
empty relative interior, as one sees by identifying apartments on
their intersection. Conversely $\Pi$ contains a $d_M$-cell of the
subdivision in Lemma~\ref{lem:subdivision}. We may pass to this
refinement without changing the dimension. Thus the dimension
is $d_M$.

Let $E$ be a $d_M$-flat in the support. On a compact ball of
$E$ the same finite cover argument gives a nonempty open patch
of $E$ in some $gB_0$. After translation we may assume the
patch lies in $\Pi$. The assertion is immediate for $d_M=0$.
Otherwise take a small open ball about $x$ in the patch.
It is also an open ball in $\Pi$. Indeed an isometry between
subsets of Euclidean spaces of the same dimension extends to an
affine isometry if its domain contains a ball, since distances
to an affine basis determine a point.

Suppose $M\ne G$. In $E$ take a line through $x$ whose direction
on the patch is orthogonal to $\avec_G$ and regular modulo
$\avec_G$. By the compactness
argument in Lemma~\ref{local:retract} the line lies in an
apartment. Carry this apartment onto a fixed apartment through
$\Pi$ by $k\in G_{x,0}$ fixing their intersection pointwise.
In particular $k$ fixes the two germs of the line. Hence it
fixes every germ of $\Pi$ at $x$ by Lemma~\ref{lem:germs}.
The transported line lies entirely in $\Pi$, since a line in
the reference apartment is determined by a segment.

Its two ends define opposite parabolics with intersection $M$.
Every point of $kE$ lies on a parallel line in $kE$ with the
same ends. An apartment containing this parallel line has its
maximal split torus in both parabolics, hence in $M$. Thus
$kE\subseteq\iota\BB(M)$. For $M=G$ this inclusion holds with
$k=1$.

For any segment of $E$ starting at $x$ an initial piece lies
in the common patch. Its germ is fixed by $k$, so the transported
segment in $kE$ still has an initial piece in $\Pi$. In the
product of $\cB_M$ and the central factor its
projection to $\cB_M$ is a constant-speed geodesic, constant
on that piece and hence on the whole segment. Thus $kE$ lies
in the fiber $\Pi$. Equality follows since both are complete
Euclidean flats of dimension $d_M$.
\end{proof}

This proves the support assertion of Theorem~\ref{main:D}. The
remaining case of the costalk assertion will be proved in
\S\ref{rec:stages}. Local finiteness
above concerns the compact pieces. For instance, for $\GL_2$ and
the diagonal Levi, infinitely many apartments pass through a given
vertex of the reduced building.

For $M\ne G$, the ends of a line in $\Pi$ with direction generic
modulo $\avec_G$ determine opposite parabolics whose intersection
is $M$. Indeed the roots vanishing on a generic direction are
exactly the roots of $M$. Projection to $\cB_M$ then recovers
$\bar x_M$. If $M=G$ the flat is just the fiber above the canonical
point. Thus the support recovers the $G$-orbit of the pair
$(M,\bar x_M)$. Even the entire support need not distinguish the
inertial classes, as one sees already for distinct ramified
characters of $F^\times$ with different restrictions to $\cO_F^\times$.

\begin{cor}\label{cor:depth}
Let $P=MU$ be a parabolic subgroup of $G$. Let $Y$ be
irreducible and let $\sigma$ be any irreducible quotient of
$r_P^G Y$. Then
\[
       \depth Y=\depth\sigma,\qquad
       D_Y(t)=d_M-d_G+D_\sigma(t)\quad(t\ge0),
\]
where $D_V(t)=\dim\Supp\cE_V(t)$ is computed on the
\emph{reduced} building of the group acting on $V$.
\end{cor}
\begin{proof}
The translates of one nonzero terminal costalk span $Y$. Some
translate has nonzero image in $\sigma$. Move its point by $U$
into the common building and use Lemma~\ref{local:align} to
obtain at a point $x=\iota(x_M)$ a selected pure class $\tau$ with
selected label $\theta$
in $\sigma$. By \cite[Corollary~2.9.3]{YYsc} their local depths
are the depths of $Y,\sigma$ respectively, and their cone
dimensions are the two functions in the statement at positive
levels. Thus Theorem~\ref{local:transfer} gives the depth equality
and the formula for $t>0$.

At zero choose a parabolic $R=LV$ of $M$ and a supercuspidal
quotient of $r_R^M\sigma$. This is also a quotient of
$r_{RU}^G Y$ by exactness and transitivity of normalized Jacquet
restriction \cite[Proposition~2.3(a),(c)]{BZ}. By
Theorem~\ref{local:support} both terminal supports have
dimension $d_L$ in the enlarged buildings. Passing to the
reduced buildings subtracts $d_G$ and $d_M$, respectively,
since these cosheaves are pulled back along the central factors.
\end{proof}

\smallskip
\noindent\emph{The retained levels.}
In particular, for irreducible $Y$ in $[M,\rho]_G$ we can read
off its entire list of pairs (retained level, support dimension)
from that of $\rho$. Add $c=d_M-d_G$ to every dimension. If
$c>0$ and the last level for $\rho$ is positive, append $(0,c)$.
Indeed, take $\sigma$ to be an unramified twist of $\rho$ for a
suitable $P$. Unramified twisting does not change the filtration
spaces. The depth and all positive drops below it agree by the
corollary. The final reduced dimension for $\rho$ is zero, so
the rule for adjoining zero in \cite[\S1.6.2, after (1.6.3)]{YYsc}
gives precisely the stated exception. In particular, a list
starting at depth zero has just one pair for either group.

\section{A selected class and the Bernstein decomposition}

We can also start with $x\in\BB(G)$ and one selected class
$\tau\in\Irr N_x$. To describe the irreducible representations
containing $\tau$, take every pair of opposite nonzero directions
in $\Cdir_{0+}^G(x,\tau)$ and every apartment through $x$ realizing
the pair. The two rays in this apartment give opposite parabolics
with common Levi $L$. Both radical fixed spaces for $\tau$ are
nonzero. Write $\theta$ for the common label on $N_x\cap L$.
Also take $L=G$, $\theta=\tau$, corresponding to the zero direction.

\begin{cor}\label{local:finite}
Let $\cS(x,\tau)$ be the set of all $[L,\sigma]_G$ obtained from
these choices by taking the irreducible supercuspidal representations
$\sigma$ of $L$ containing $\theta$. The set is finite, and for
every irreducible $\pi$ of $G$,
\[
  \Hom_{N_x}(\tau,\pi)\ne0
       \quad\Longleftrightarrow\quad
  \text{the inertial support of $\pi$ belongs to $\cS(x,\tau)$.}
\]
\end{cor}
\begin{proof}
Let a copy of $\tau$ occur in $\pi$. Choose a supercuspidal
Jacquet quotient as in the proof of Theorem~\ref{local:support}.
Some translate of this copy has nonzero image. Move its point
into the building of the Levi by the radical and apply
Lemma~\ref{local:align}. The resulting pure copy has its label
in the quotient. Carry the opposite rays, their apartment and
the quotient data back by the inverse of the total translation in
$G$. This gives one of the choices at $x$. For a supercuspidal
$\pi$ use the zero direction.

Conversely suppose the inertial support is $[L,\sigma]_G$ as
above. We can choose a parabolic with Levi $L$ for which the
Jacquet module of $\pi$ surjects onto an unramified twist of
$\sigma$, after conjugating the inducing data together. This
parabolic need not be the one giving the label. The pure lift
of $\theta$ is the same for every parabolic with Levi $L$, and
the twist is trivial on $N_x\cap L$. Lemma~\ref{local:lift}
therefore gives $\tau$ in $\pi$.

Finally $\cind_{N_x}^G\tau$ is finitely generated and hence has
only finitely many nonzero summands in the Bernstein decomposition
\cite{BD}. Its irreducible quotients are exactly the irreducibles
containing $\tau$, by reciprocity. Each inertial class in the
description occurs, for instance by taking an irreducible
subrepresentation of the corresponding parabolic induction,
which has finite length by \cite[Theorem~2.8]{BZ}.
This proves finiteness.
\end{proof}

\begin{ex}
At the point of Example~\ref{local:kernel} the residual link for
$\tau=\one$ consists of the $|\bk|+1$ lines of $\bk^2$, any two
distinct lines being opposite. Thus every direction has at least
two opposites. By \cite[Theorem~5.3.1]{YYsc} this class has a
supercuspidal completion. It also occurs in the trivial
representation of $G$. In particular, even at depth zero the
set in Corollary~\ref{local:finite} can contain components with
different Levi subgroups.
\end{ex}
\section{One positive character and twelve components}\label{sec:twelve}

Let $\bk=\F_2$ and let $E/F$ be the unramified quadratic
extension, with residue field $\ell=\F_4$. Realize $G=\GL_4(F)$
on $E^2$. Take the point $x$ given by $\cO_E^2$, choose an
$\cO_F$-basis of this lattice and write $\varpi=\varpi_F$.
Choose $b\in\ell\setminus\bk$. With $B$ the
matrix of multiplication by $b$ on $\ell^2$ and $\psi$ the
nontrivial character of $\bk$, put
\[
           \tau(1+\varpi X)=\psi\bigl(\tr(B\bar X)\bigr),
              \qquad X\in\Mat_4(\cO_F).
\]
We compute the set in Corollary~\ref{local:finite}.

At the hyperspecial point the directions in a given open face
of the link correspond to a flag in $\ell^2$ regarded as a
$\bk$-space. The image of the intersection of its radical with
$N_x$ in the first graded quotient is the strictly upper block
space for that flag. Indeed a flag over $F$ admits an adapted
integral basis by taking successive saturated sublattices. The
trace annihilator of the strictly upper block space consists of
the matrices preserving the flag. Thus precisely the flags of
$\ell$-subspaces are admitted for $0<t\le1$. For $t>1$ all
directions are admitted. The link at $0+$ consists of the five
points of $\mathbf P^1(\ell)$, any two distinct points being
opposite. In particular $\tau$ is selected.

An opposite pair in this link gives two distinct $\ell$-lines.
Choosing an apartment through $x$ realizing the pair lifts their
direct sum to a decomposition into two $F$-planes with an adapted
integral basis. Indeed the apartment gives four coordinate lines
splitting the lattice. Conversely any such decomposition with
the given reduction gives a realizing apartment on choosing
adapted bases. There is just one orbit of these decompositions
under the stabilizer of $\tau$ in $K_x$. Indeed $\GL_2(\ell)$
is transitive on ordered pairs of distinct lines, and the
congruence kernel is transitive on lifts of a given decomposition
by matching bases with the same reductions. The two labels on
the resulting $\GL_2(F)$ factors are the same character formula
with $\ell$ in place of $\ell^2$.

\subsection{The completions}
We give the calculation for $H=\GL_{2e}(F)$ on $E^e$ for
$e=1,2$. Use $x,\tau$ for the corresponding point and character,
$K=\GL_{2e}(\cO_F)$ and $N=1+\varpi\Mat_{2e}(\cO_F)$. For $e=1$
there is no nonzero admitted direction at $0+$, so this character
too is selected. The reduced point stabilizer is
$\langle\varpi\id\rangle K$. We normalize its inducing
representations by requiring $\varpi\id$ to act trivially. This
is possible by unramified twisting, since any nonzero complex
number has a $2e$-th root. Two normalized representations related
by such a twist agree up to isomorphism on the full fixer, since
the twist is trivial on $K$.

The inertia group of $\tau$ in $K$ is
\[
           I=\GL_e(\cO_E)N,\qquad I/N=\GL_e(\ell)
\]
by the centralizer calculation modulo $\varpi$. Choose a character
$\chi$ of $\cO_E^\times$ with
\[
       \chi(1+\varpi z)=\psi(\Tr_{\ell/\bk}(b\bar z)).
\]
It exists by extension in the finite quotient modulo $1+\fp_E^2$.
On $\GL_e(\cO_E)\cap N$ we have $\chi\circ\det_E=\tau$, by the
linear term of the determinant and the trace identity for restriction
of scalars. Invariance of $\tau$ therefore gives an extension
$\tilde\tau$ to $I$ by these two characters. The irreducible
representations of $K$ over $\tau$ are, without repetition,
\[
          \Ind_I^K(\tilde\tau\otimes\alpha),
                  \qquad \alpha\in\Irr\GL_e(\ell).
\]
This follows by taking the $\tau$-isotype and its translates.

The radical test of \cite[Theorem~4.1.3]{YYsc} is precisely cuspidality
of $\alpha$ in the finite group. For a parabolic radical $U$ we
have $(\langle\varpi\id\rangle K)\cap U=K\cap U$ by the valuation
of the determinant. For each proper parabolic restrict the last
induction to $K\cap U$. By Mackey
decomposition, allowing conjugation of $U$ by $K$, we must test
for fixed vectors of $I\cap U$ in $\tilde\tau\otimes\alpha$.
The subgroup $N\cap U$ already excludes every flag except the
admitted ones. For $e=1$ this finishes the test. For $e=2$ the
remaining flag is a plane reducing to an $\ell$-line. An element
of $I$ carries the plane to the standard $E$-line by the same
basis argument as above. The image of $I\cap U$ is the full
upper unipotent subgroup of $\GL_2(\ell)$, since each entry
lifts inside $\GL_2(\cO_E)\cap U$. The extension is trivial on
these lifts by the determinant and on the kernel by admission.
This proves the assertion.

Every supercuspidal containing the character has this canonical
point by \eqref{local:def}. Its normalized inducing representation
must occur on the list, and conversely the radical test gives
all the supercuspidals in question. Distinct surviving entries
give distinct inertial classes by uniqueness of the canonical
costalk at the fixed point and the central normalization above.

\subsection{The count}
For $e=1$ there are three characters of $\ell^\times$. For
$e=2$ the group $\GL_2(\ell)$ has fifteen conjugacy classes.
There are three scalar classes, three nonscalar Jordan classes,
three split classes with distinct eigenvalues and six irreducible
quadratics. Of the fifteen irreducible representations, nine
occur in inductions from the Borel subgroup. Indeed by the two
Bruhat cells the inner product of two such inductions counts
the permutations matching the ordered pairs of characters.
Thus each of the three unordered distinct pairs gives one
irreducible, and each repeated pair gives two distinct irreducible
constituents. The six remaining representations are cuspidal.

For the Levi $\GL_2(F)\times\GL_2(F)$ the common label is
selected by Theorem~\ref{local:transfer}. Normalize the two
central uniformizers separately. The resulting quotient of the
reduced point fixer is the product of the two compact fixers,
so its irreducible representations over the label are the
external tensor products of the entries for $e=1$. All pass
the radical test since a proper parabolic has a proper factor.
Thus \cite[Theorem~4.1.3]{YYsc} gives the ordered pairs of the
three classes for $e=1$. In $G$ the normalizer of this Levi
permutes the two weight spaces of its split center, and the
kernel of the permutation action is the Levi itself.
Interchanging the planes is possible, so the pairs become
unordered, with repetition allowed.

We obtain six supercuspidal components for $G$ and six with
Levi $\GL_2(F)\times\GL_2(F)$. These exhaust the possibilities
by Corollary~\ref{local:finite}.

\subsection{Which of the twelve components does the construction give?}

At the given $x$ each of the five points in the residual link
has four opposites, so $V=0$. Equation~\eqref{intro:rule}
gives precisely the six supercuspidal components. To obtain
the other six choose two opposite points and take the two
labels for $\GL_2(F)\times\GL_2(F)$ as above. Move to a chamber
on the corresponding flat and take the pure lift there.
Proposition~\ref{prop:recover} now gives a line for $V$.
Theorem~\ref{main:B}, proved in Chapter~\ref{ch:covers}, gives
the covers for the six unordered pairs. This illustrates why
Theorem~\ref{main:A} varies both the point and the positive
class. A given $(x,\tau)$ need not give types for all the
components containing $\tau$.

\subsection{Why the refinement is needed}\label{sec:nocover}

There is a further consequence of this example. In
Theorem~\ref{main:B} one cannot in general replace the refined
inducing pair by the canonical inducing pair of the Levi subgroup.
The obstruction comes from a supercuspidal representation of
the ambient group. We first find the proposed Levi type in it.
We then show that the conditions on a cover would force this
representation to contain the cover as well.

\begin{prop}\label{prop:nocover}
Suppose $\bk=\F_2$. Let $M=\GL_2(F)\times\GL_2(F)$ in
$G=\GL_4(F)$ and $D=\GL_2(\cO_F)\times\GL_2(\cO_F)$.
Take any two supercuspidal representations of $\GL_2(F)$ in
the three inertial classes just constructed, allowing repetition.
Let $x$ be the point defined by $\cO_E^2$ at the beginning of
\S\ref{sec:twelve}. The canonical inducing space of the product
at the corresponding reduced Levi point affords an irreducible
representation $\eta$ of $D$.
The type $(D,\eta)$ admits no $G$-cover.
\end{prop}
\begin{proof}
Unramified twists are trivial on $D$, so we may use the
normalized representatives. Use the same $\chi$ for $e=1,2$,
and choose the integral basis
of the four-dimensional space as the union of bases for the two
$E$-coordinates. Prescribe any two characters $\alpha_1,\alpha_2$
of $\ell^\times$. We claim that $\alpha_1\boxtimes\alpha_2$
occurs on the diagonal torus $T$ of some cuspidal representation
$\alpha$ of $\GL_2(\ell)$.

Start with any of the six cuspidals. By twisting by a character
of the determinant we can arrange that its central character is
$\alpha_1\alpha_2$, since squaring is bijective on the character
group of $\ell^\times$ of order three. Take a nonzero eigenvector
for the upper unitriangular group. Its character is nontrivial
by cuspidality. The translates of this vector by representatives
of $T/Z$, where $Z$ is the center, have distinct characters
since $T/Z$ acts freely on the nontrivial additive characters
of $\ell$. They are linearly independent. In the projection
onto $\alpha_1\boxtimes\alpha_2$ the terms over each coset of
$Z$ agree by our choice of central character. The projection
is therefore nonzero.

Let $\eta_i$ be the representation of $\GL_2(\cO_F)$ constructed
above for $e=1$ from $\alpha_i$. Then
$\eta=\eta_1\boxtimes\eta_2$ is the restriction to $D$ of the
canonical inducing representation for the corresponding product
in $M$. It is a type for its supercuspidal component in $M$
by \cite[\S1.7.4]{YYsc}.

In the supercuspidal representation $\pi$ of $G$ constructed from
$\alpha$, take a nonzero vector of the chosen torus character
in the inducing copy of $\tilde\tau\otimes\alpha$ for $e=2$.
The two blocks correspond to the two $E$-coordinates. The group
$I\cap D$ is the product of the two inertia groups for $e=1$.
On the chosen line its character is the product of the two
inducing characters for $\eta_i$, since the determinant and
trace formulas restrict to the two blocks. Induction to $D$
is irreducible, so the $D$-span of this vector affords $\eta$.
Write $u_+(X),u_-(Y)$ for the upper and lower unipotent block
matrices with entries $X,Y\in\Mat_2(F)$. For $X,Y$ with entries
in $\fp_F$ both matrices act trivially on the line by the
formula for $\tau$. They fix its entire $D$-span since $D$
normalizes both groups.

\needspace{9\baselineskip}
Suppose $(H,\lambda)$ were a cover. Then $H\cap M=D$.
Write $H^\pm$ for the intersections of $H$ with the upper
and lower block radicals. Both are normalized by $D$ and
therefore have the form
\[
 H^+=u_+(\varpi^a\Mat_2(\cO_F)),\qquad
 H^-=u_-(\varpi^b\Mat_2(\cO_F))
\]
for integers $a,b$. Indeed a compact open additive subgroup
stable under left and right multiplication by $\GL_2(\cO_F)$
contains every matrix unit times an entry of least valuation.
To isolate the entry, subtract a matrix from its translate by a
row transvection and then do the same with a column transvection.
Permutations give every position. Taking differences of
unit multiples also gives all multiples by nonunits, since
$t=(1+t)-1$ for $t\in\fp_F$.

\needspace{17\baselineskip}
Write $E_{ij}$ for the two by two matrix units. We have
$a+b>0$. Otherwise take $X=\varpi^a E_{11}$ and
$Y=-\varpi^{-a}E_{11}$. The upper left block of
$u_+(X)u_-(Y)$ is singular, impossible in $H^-D H^+$.
If $a+b=1$, take instead $X=\varpi^a E_{11}$ and
$Y=\varpi^b E_{12}$. Since $YX=0$,
\[
 u_+(X)u_-(Y)=u_-(Y)\,\diag(1+\varpi E_{12},1)\,u_+(X).
\]
Triviality on $H^\pm$ would force $\eta_1(1+\varpi E_{12})=1$.
But the matrix of multiplication by the chosen element of
$\ell\setminus\bk$ has nonzero lower left entry in every
$\bk$-basis, since there is no invariant $\bk$-line.
As $\bk=\F_2$, the character on the inducing line takes the
value $-1$ on $1+\varpi E_{12}$.

Thus $a+b\ge2$. Conjugation by
$\diag(\varpi^{1-a}\id_2,\id_2)\in Z(M)$ replaces $(a,b)$
by $(1,a+b-1)$ without changing $(D,\eta)$ or the cover
property. The copy of
$\eta$ in $\pi$ above is now fixed by $H^\pm$. Since $H=H^-D H^+$
and $\lambda|_D\simeq\eta$, it affords $\lambda$ on $H$.
By the cover theorem \cite[Theorem~8.3]{BK}, $(H,\lambda)$ is
a type for the component of the inducing data in $M$. This is
impossible since $\pi$ is supercuspidal and $M$ is proper.
\end{proof}

\chapter{Detection and multiplicity}\label{ch:detect}

Let $\s=[M,\rho]_G$. Fix the data of Chapter~\ref{ch:levi},
including the compact representation $\eta$ of $D$ on $E$.
Take $x\in\Pi$ away from the zero sets of the affine root
levels nonconstant on $\Pi$ (\S\ref{sec:generic}). No separation
of positive jumps is needed in this chapter. Write $N=N_x$,
$S=ND$ and let $\Lambda$ on $\cE$ be the pure lift of $\eta$ to
$S$ (Lemma~\ref{lem:pure}). For each parabolic $P=MU_P$ put
$N_P^+=N\cap U_P$ and $E_P=\cE^{N_P^+}$. Recall that $E_P$
affords $\eta$.

We shall use just the inclusion of costalks in
Theorem~\ref{local:image} to determine which cuspidal data can
contribute to $\Hom_S(\Lambda,Y)$. The key is that a single
copy of $\Lambda$ is contained in the costalks over an open
subset of the flat. Surjectivity of the Jacquet map on
the corresponding multiplicity spaces will follow separately
from Lemma~\ref{local:lift}. To prove injectivity we count the
orbits that contribute when $Y$ is parabolically induced.

\section{A common subspace of the costalks}\label{sec:common}

Choose a connected relatively open neighborhood $O$ of $x$
in $\Pi$, small enough that $N_y=N_x=N$ for all $y\in O$.
The group $S$, its two signed factors for every $P$ with Levi
$M$, and the pure lift $\Lambda$ are then constant on $O$.
We claim that, for every smooth $Y$,
\begin{equation}\label{eq:common}
                  Y[\Lambda]\subseteq\bigcap_{y\in O}\T_y^G(Y).
\end{equation}
Indeed all the classes on $N_M$ in $\eta$ occur in $W_\rho(\bar x_M)$
and are selected. By Lemma~\ref{lem:pureN}, the $N$-classes in
$\Lambda$ are lifts of these classes. Theorem~\ref{local:transfer}
makes each of them selected at every point of $O$.

Take a parabolic $Q=L U_Q$ and an irreducible supercuspidal
representation $\sigma$ of $L$. Here and throughout this chapter
$L$ denotes a Levi subgroup. We return to the space $L$ of
\eqref{eq:path} in Chapter~\ref{ch:covers}. For an $L$-map from $r_Q^G Y$ to $\sigma$
write $j:Y\to\sigma$ for its composite with Jacquet projection.
The normalization amounts to
\[
             j(uy)=j(y),\qquad j(my)=\delta_Q(m)^{1/2}\sigma(m)j(y)
              \quad(u\in U_Q,\ m\in L).
\]
We allow $Q=G$. Transporting $\sigma$ by an element of $U_Q$
permits us to change $L$ inside $Q$ without changing the linear
map $j$. Indeed $j(umu^{-1}y)=j(my)$ for $u\in U_Q$, $m\in L$.
Conjugating all the data by $k\in G$, on the other hand,
replaces $j$ by $j\circ Y(k^{-1})$.

\begin{lem}\label{lem:detect}
If $j$ is nonzero on a copy of $\Lambda$ in $Y$, there exist
$u\in U_Q$ and $k\in S$ such that
\[
             {}^{ku}L=M,\qquad
             \Hom_D(\eta,{}^{ku}\sigma)\ne0.
\]
\end{lem}
\begin{proof}
Fix a reference apartment for $M$ containing $\Pi$. Take an
apartment through $x$ containing the chamber at infinity of a
minimal parabolic in $Q$, as in Lemma~\ref{local:retract}.
Its maximal split torus determines a Levi factor of $Q$, of
the form $\,{}^uL$ for some $u\in U_Q$. Use this Levi factor
and transport $\sigma$ accordingly. Carry this apartment
to the reference apartment by an element $k$ of $G_{x,0}$ fixing
$x$. By \eqref{eq:parahoric} we have $k\in S$. Thus the conjugated
map $j\circ Y(k^{-1})$ is still nonzero on the very same copy of
$\Lambda$. We use the conjugated data and retain the notation.
In particular $L$ and $M$ contain the split torus of the
reference apartment.

\smallskip
\noindent\emph{The inclusion $L\subseteq M$.}
The $L$-map from $r_Q^G Y$ is onto by irreducibility. Choose
one vector in the given copy with nonzero image under $j$.
For every $y\in O$ that vector lies in $\T_y^G(Y)$ by
\eqref{eq:common}. Hence by Theorem~\ref{local:image}
\[
               \T^L_{q_Q(y)}(\sigma)\ne0\qquad (y\in O).
\]
In particular the map $y\mapsto\overline{q_Q(y)}$ takes $O$
into the discrete orbit $\Omega(\sigma)$ in $\cB_L$. On the common apartment this map is the
affine projection with kernel of its linear part equal to
$\avec_L$. This projection is constant on the connected set $O$, since
its image is discrete. The differences of points in $O$ span
$\avec_M$, so
\[
            \avec_M\subseteq\avec_L,\qquad
            L=Z_G(A_L)\subseteq Z_G(A_M)=M .
\]
We take centralizers here in the sense of algebraic groups and
then take rational points.

\smallskip
\noindent\emph{The reverse inclusion.}
By Proposition~\ref{prop:recover}, $\Lambda$ satisfies
\eqref{intro:rule} with $V=\avec_M/\avec_G$. Since $j$ is
nonzero on the given copy and is unchanged by averaging over
$S\cap U_Q$, we have $\Lambda^{S\cap U_Q}\ne0$.
If $Q\ne G$, every vector of $\avec_L$ defining $Q$ therefore
has its reduced direction in $V$. Here we use the common
apartment, so the radical of each of these rays is precisely
$U_Q$. Those vectors form a nonempty open cone in $\avec_L$.
They lie in $\avec_M$ and span $\avec_L$. Thus
$\avec_L\subseteq\avec_M$, which is automatic for $Q=G$ as well.

We have proved $L=M$. Averaging over $N_Q^+$ now shows that
$j$ is nonzero on $E_Q$. It is $D$-equivariant there, giving
the last assertion.
\end{proof}

\section{Detection of the component}\label{sec:detect}

Fix $P=MU$ and choose a $D$-isomorphism $c_P:E\to E_P$.
Evaluation of a multiplicity map on the positive fixed space
followed by projection gives
\begin{equation}\label{eq:neutral}
 b_P(Y):\Hom_S(\Lambda,Y)\longrightarrow
                 \Hom_D(\eta,r_P^G Y),\qquad f\longmapsto j_P f c_P .
\end{equation}
The map is natural in $Y$. Replacing $c_P$ by another
$D$-isomorphism multiplies it by a nonzero scalar.

\begin{lem}\label{lem:surj}
If $Y$ is admissible, $b_P(Y)$ is surjective. The composite with
the map to $\Hom_D(\eta,W')$ is surjective for any smooth $Y$
and any admissible quotient $W'$ of $r_P^G Y$.
\end{lem}
\begin{proof}
The evaluation isomorphism
\[
          E_P\otimes_\C\Hom_S(\Lambda,Y)
                    \xto (Y[\Lambda])^{N_P^+}
\]
is obtained by taking invariants in the evaluation on the full
isotype. By Lemma~\ref{local:lift} with $B=D$ the latter space
maps onto $W'[\eta]$. Apply the exact functor
$\Hom_D(\eta,-)$. On the left, $\Hom_D(E,E_P)=\C c_P$ by
Schur's lemma. Under the resulting identification the map sends
$f$ to $j f c_P$, where $j$ includes projection onto $W'$.
This is the second assertion. For the first take $W'=r_P^G Y$,
which is admissible by \cite[Proposition~2.3(e)]{BZ}.
\end{proof}

\begin{prop}\label{prop:detect}
The pair $(S,\Lambda)$ is an $\s$-type.
\end{prop}
\begin{proof}
Suppose first that $\pi$ is irreducible and contains $\Lambda$.
Choose a quotient $r_Q^G\pi\twoheadrightarrow\sigma$ with
$\sigma$ supercuspidal. Since translates of a copy of $\Lambda$
span $\pi$, the composite with Jacquet projection is nonzero
on some translate. Conjugate the Jacquet data to bring this
translate back to the given copy. By Lemma~\ref{lem:detect}
we can take $L=M$ and $\sigma$ containing $\eta$. The compact
type property in Lemma~\ref{lem:input} gives
$\sigma\simeq\rho\otimes\chi$ for some $\chi\in X_{\nr}(M)$.

Conversely, for $\pi$ of inertial support $\s$ we can choose $P$
with Levi $M$ such that $r_P^G\pi$ has a quotient of this form.
It contains $\eta$. Apply Lemma~\ref{lem:surj} with this quotient.
Both uses of supercuspidal support follow from
\cite[Theorems~2.5 and 2.9]{BZ} and adjunction.
\end{proof}

\section{Counting the contributing orbits}\label{sec:count}

The preceding proof would be sufficient if we wanted only a type.
For a cover we need injectivity. We compare the same two spaces
in \eqref{eq:neutral} first on an induced representation. It is
important to allow the parabolic used for induction to be
different from $P$.

\begin{prop}\label{prop:count}
Let $R=MU_R$ and $\sigma$ be an irreducible supercuspidal
representation of $M$. For $Y=i_R^G\sigma$ the map $b_P(Y)$ is
an isomorphism for every $P$ with Levi $M$.
\end{prop}
\begin{proof}
Use functions on $G$ satisfying
\[
        f(gmu)=\delta_R(m)^{-1/2}\sigma(m)^{-1}f(g),
        \qquad m\in M,\ u\in U_R ,
\]
with the left translation action. The $S$-orbits on $G/R$ are
open and closed, and there are finitely many by compactness.
The subspace supported on the orbit of $gR$ contributes to
$\Hom_S(\Lambda,Y)$ precisely when
\begin{equation}\label{eq:mackeyterm}
       \Hom_{S\cap{}^g R}(\Lambda,{}^g\sigma)\ne0 ,
\end{equation}
where $\,{}^g\sigma$ is inflated to $\,{}^gR$.
Indeed a map to the summand supported on $SgR$ is determined
by evaluation at $g$. Conversely, given an intertwiner $l$ in
\eqref{eq:mackeyterm}, the image of $v\in \cE$ has value
$l(\Lambda(s^{-1})v)$ at $sg$. Extend to $SgR$ by the displayed
transformation rule and by zero elsewhere. The intertwining
condition gives independence of the choice of $s$, since the
modulus is trivial on the compact intersection. Smoothness
follows from the open stabilizer of $v$ in $S$. This proves
the asserted identification, including multiplicities.

Evaluation at $g$ on the whole induced representation is invariant
under $\,{}^g U_R$ and transforms under $\,{}^g M$ by
$\,{}^g\sigma$ with the requisite modulus. Thus it is a map through
the normalized Jacquet module for $\,{}^g R$. For a contributing
orbit it is nonzero on a copy of $\Lambda$. By
Lemma~\ref{lem:detect} the double coset $SgR$ contains an element
of the normalizer $\norm{G}(M)$. Indeed changing the conjugate Levi by
$\,{}^g U_R$ replaces $g$ by $gu$ with $u\in U_R$, and the final
apartment transport multiplies it on the left by an element of $S$.
The conjugate of $M$ under the new representative is $M$.

Take such a representative $n$. The parabolic $\,{}^nR$ now
has Levi $M$. By \eqref{eq:products}
\[
 S\cap{}^n R=D(N\cap{}^n U_R).
\]
Averaging over $N\cap{}^n U_R$ identifies the coinvariants of
$\Lambda$ under that group with its invariant space, of class
$\eta$. The contribution is therefore $\dim\Hom_D(\eta,{}^n\sigma)$.
Choose one such representative for each contributing orbit.
Their images in $\norm{G}(M)/M$ are distinct since $M\subset R$.
Replacing $n$ by $nm$, $m\in M$, preserves the class of
$\,{}^n\sigma$ because $\sigma(m)^{-1}$ intertwines
$\sigma$ with $\,{}^m\sigma$.
Thus every contributing orbit accounts for one summand in the
middle expression below. This gives the inequality in
\begin{equation}\label{eq:count}
 \dim\Hom_S(\Lambda,Y)\ \le\
 \sum_{n\in \norm{G}(M)/M}\dim\Hom_D(\eta,{}^n\sigma)
       =\dim\Hom_D(\eta,r_P^G Y).
\end{equation}
For the equality apply the geometric lemma
\cite[\S2.12 and Corollary~2.13(c)]{BZ}. More explicitly, fix a
maximal split torus in $M$ with relative Weyl groups $W_G,W_M$.
Use Weyl elements $a,b$ to put $R,P$, respectively, in standard
position relative to the same minimal parabolic. A surviving
term must carry $\,{}^aM$ into $\,{}^bM$, since all proper
Jacquet modules of $\sigma$ vanish. The inclusion is equality
by dimension. On undoing the conjugations, a transporter $w$
becomes $w'=b^{-1}wa$. It normalizes $M$ and therefore also
$W_M$, so $W_Mw'W_M=w'W_M$. The surviving terms are indexed by
\[
   \{w'\in W_G:{}^{w'}M=M\}/W_M \simeq \norm{G}(M)/M ,
\]
where surjectivity follows by conjugacy in $M$ of its maximal
split tori. The successive quotients are $\,{}^n\sigma$, one
for each index even when some are isomorphic. Applying the
exact functor $\Hom_D(\eta,-)$ proves the equality.
Since $Y$ is admissible, Lemma~\ref{lem:surj} gives the reverse
inequality and proves the assertion.

In particular, the map $nM\mapsto SnR$ is a bijection from
the indices with $\Hom_D(\eta,{}^n\sigma)\ne0$ onto the
contributing orbits. Indeed every such index contributes by
\eqref{eq:mackeyterm}, and the choice of one index per orbit
could not omit a positive summand in \eqref{eq:count}.
\end{proof}

\begin{cor}\label{cor:simples}
For every irreducible $\pi$ the map $b_P(\pi)$ is an isomorphism.
\end{cor}
\begin{proof}
For $\pi$ in the component, embed $\pi$ in an induction as in
Proposition~\ref{prop:count}. Naturality gives injectivity on
$\pi$. Outside the component the source vanishes by
Proposition~\ref{prop:detect}. In both cases we have surjectivity
by Lemma~\ref{lem:surj}.
\end{proof}

The comparison in \eqref{eq:neutral} was proved for all smooth
modules by Nie \cite[(11.2)]{N} using a succession of wall
crossings. In the argument above the open set in \eqref{eq:common}
and the orbit count take the place of wall crossing. We will
pass from simple objects to all smooth modules after restriction
to the prescribed pair.\par
\chapter{Covers of the prescribed type}\label{ch:covers}

Fix the path $\mu$ and the constituent $\xi$ on $A$ of
\S\ref{sec:compact}. Choose a chamber $C$ of $\Pi$ as in
Lemma~\ref{lem:subdivision} and $x\in C$. We use the notation of
\eqref{eq:path} and \eqref{eq:main}, omitting $C$. We first prove
Theorem~\ref{main:B} for this choice and then deduce
Theorem~\ref{main:A} for all the data of the common construction.
The pair $(J,\lambda)$ will remain fixed as the parabolic subgroup
$P=MU$ varies. We then prove the comparison with Kim and Yu
in \S\ref{sec:ky} and calculate a family of examples in
\S\ref{sec:toral}.

\section{The two Jacquet maps}\label{sec:square}

The pair $(J,\lambda)$ is already an $\s$-type. Indeed by
Proposition~\ref{prop:descent}, a smooth representation contains
$\lambda$ if and only if it contains $\Lambda$, so we can apply
Proposition~\ref{prop:detect}. Moreover $J\cap M=A$ and
$\lambda|_A\simeq\xi$. We take $L$ as the space of this realization
of $\xi$. For a smooth representation $Y$ consider
\begin{equation}\label{eq:jacquet}
 a_P(Y):\Hom_J(\lambda,Y)\longrightarrow
       \Hom_A(\lambda|_A,r_P^G Y),\qquad h\longmapsto j_Ph .
\end{equation}
Here $j_P$ denotes the quotient map on vectors. The modulus is
trivial on $A$. This map involves no choice of isomorphisms.

\begin{lem}\label{lem:square}
The map $a_P(\pi)$ is an isomorphism for every irreducible $\pi$.
\end{lem}
\begin{proof}
Let $i:L\hookrightarrow \cE$ be the inclusion. With $c_P$ as in
\eqref{eq:neutral} define
\[
                   u_P=c_P^{-1}e_{N_P^+}i:L\longrightarrow E .
\]
By Proposition~\ref{prop:descent} we have $L=L^{(H_1)_P^+}$.
Thus $e_{N_P^+}i$ is a nonzero scalar multiple of the inverse
in Lemma~\ref{lem:path}. In particular $u_P$ is a nonzero
$A$-map. Under Frobenius reciprocity it gives an isomorphism
$\Ind_A^D(\lambda|_A)\to\eta$ by Lemma~\ref{lem:input}. Likewise
$i$ gives an isomorphism $\Ind_J^S\lambda\to\Lambda$ by
Lemma~\ref{lem:path}. Thus both vertical maps in
\begin{equation}\label{eq:square}
\begin{array}{ccc}
 \Hom_S(\Lambda,Y)&\xrightarrow{\quad b_P(Y)\quad}&
        \Hom_D(\eta,r_P^G Y)\\[2pt]
 \scriptstyle f\mapsto fi\ \big\downarrow&&
              \big\downarrow\ \scriptstyle k\mapsto ku_P\\[2pt]
 \Hom_J(\lambda,Y)&\xrightarrow{\quad a_P(Y)\quad}&
         \Hom_A(\lambda|_A,r_P^G Y)
\end{array}
\end{equation}
are isomorphisms. For commutativity use
\[
          j_P f c_P u_P=j_P f e_{N_P^+}i=j_P f i .
\]
Now take $Y=\pi$ and apply Corollary~\ref{cor:simples}.
\end{proof}

This use of compact reciprocity is also made in \cite[\S14]{N}.
The point here is that the averaging map on the \emph{given}
path summand realizes the adjunction on the right of
\eqref{eq:square}.

\section{A unit with prescribed support}\label{sec:unit}

The positive operator below occurs also in \cite[\S14]{N}. We
will use invertibility on simple modules to prove the Hecke
algebra assertion before passing to arbitrary smooth modules.

Write $J^+=J\cap U$ and $J^-=J\cap\bar U$. We use the
Hecke algebra $\End_G(\cind_J^G\lambda)$, specifying the
support convention below. In addition to the restriction and
factorization in \eqref{eq:main}, the cover condition requires,
for each $P$, a unit supported on $JzJ$ for some $z$ in the
center of $M$ strongly positive relative to $(P,J)$
\cite[\S\S7--8]{BK}.

Choose such a strongly positive $z$ in $A_M$. This means that
\[
              zJ^+z^{-1}\subseteq J^+,\qquad
              z^{-1}J^-z\subseteq J^- ,
\]
and $z^nJ^+z^{-n}$ and $z^{-n}J^-z^n$ eventually lie in any
given neighborhoods of $1$ in $U$ and $\bar U$, respectively.
We can take a sufficiently large power
of the value at $\varpi_F$ of a cocharacter strictly positive
on the roots of $U$. Conjugation contracts compact sets in $U$
uniformly, and its inverse does the same in $\bar U$, as is
seen in the root group coordinates. If $M=G$ take $z=1$.

For a smooth $Y$ put
\[
          T_z(Y)h=e_{J^+}Y(z)h,\qquad h\in\Hom_J(\lambda,Y).
\]
To see that this is an endomorphism, let $J$ act on
$\Hom_\C(L,Y)$ by $k\cdot f=Y(k)f\lambda(k)^{-1}$. The map
$Y(z)h$ is fixed by $A$ since $z$ is central in $M$. For
$u\in J^-$, the element $z^{-1}uz$ lies in $J^-$, which acts
trivially on $L$. Thus $Y(z)h$ is fixed by $J^-$ as well. Its average over $J$ is the
displayed expression, by $J=J^+AJ^-$ and triviality of
$\lambda$ on $J^+$. Here $J^+$ acts transitively on $J/(AJ^-)$,
so its probability measure gives the invariant probability
measure on this quotient. On projecting to the Jacquet module
we obtain
\begin{equation}\label{eq:translated}
      a_P(Y)T_z(Y)h=\delta_P(z)^{1/2}(r_P^G Y)(z)\,a_P(Y)h .
\end{equation}
The operator on the right is invertible on the multiplicity
space since $z$ centralizes $A$. Thus $T_z(\pi)$ is invertible
for all irreducible $\pi$.

\begin{prop}\label{prop:unit}
The Hecke algebra of $(J,\lambda)$ contains a unit supported on
$JzJ$. In particular $T_z(Y)$ is invertible for all smooth $Y$.
\end{prop}
\begin{proof}
Let $X=\cind_J^G\lambda$. Use the model of compactly supported
functions $f$ with $f(gj)=\lambda(j)^{-1}f(g)$ and left translation.
Write $i_1:L\to X$ for the copy supported on $J$ with evaluation
at $1$ equal to the identity. The endomorphism $\Phi_z$ of $X$
determined by
\[
             \Phi_z i_1=e_{J^+}X(z)i_1
\]
acts by precomposition as $T_z(Y)$ on $\Hom_G(X,Y)$, by compact
reciprocity. We first show that $\Phi_z$ is an automorphism.

The module $X$ is finitely generated by $i_1(L)$ and projective
by exactness of $\Hom_J(\lambda,-)$. We use twice the fact that
a nonzero finitely generated smooth module has a simple quotient.
Indeed a chain of proper submodules cannot have union containing
a finite generating set. A nonzero cokernel of $\Phi_z$
would have a simple quotient, by finite generation. Composition
with the quotient map would contradict injectivity of $T_z$ on
maps to this simple module. Thus $\Phi_z$ is surjective and
splits. Its kernel is now a finitely generated direct summand.
If nonzero, it has a simple quotient. Extend the quotient map
by zero on a complement. This map cannot factor through $\Phi_z$,
contrary to surjectivity of $T_z$ on maps to the same quotient.

For $\Phi\in\End_G(X)$ we define its support to be that of
the function $F_\Phi(g):v\mapsto(\Phi i_1(v))(g)$ with values
in $\End_\C(L)$. It satisfies
\[
      F_\Phi(j_1gj_2)=\lambda(j_2)^{-1}F_\Phi(g)\lambda(j_1)^{-1}.
\]
For $\Phi_z$ the average above gives support in $J^+zJ=JzJ$,
since $z^{-1}(AJ^-)z\subseteq J$. At $g=z$ the integrand
is zero except for $u\in J^+$ with $z^{-1}uz\in J$, that is,
$u\in zJ^+z^{-1}$. For these $u$ its value is the identity.
Thus the value at $z$ is $[J^+:zJ^+z^{-1}]^{-1}\id_L$. By
equivariance the support is the full double coset. This proves
the assertion in the endomorphism convention for the Hecke
algebra. In a convention using the inverse argument, use the
same computation for $\bar P$ and $z^{-1}$.
\end{proof}

\section{The cover and the generator}\label{sec:generator}

\begin{thm}\label{thm:all}
The pair $(J,\lambda)$ is a cover of $(A,\xi)$ for every $P$
with Levi $M$. For every smooth $Y$ the two horizontal maps
of \eqref{eq:square} are isomorphisms.
\end{thm}
\begin{proof}
The decompositions of Proposition~\ref{prop:descent} and the unit
of Proposition~\ref{prop:unit} give the cover conditions of
\cite[\S\S7--8]{BK}. We give also the proof on multiplicity
spaces.

Put $U_n=z^{-n}J^+z^n$ for $n\ge0$. These are increasing
compact open subgroups of $U$ with union $U$, by contraction.
We have
\[
   \ker j_P=\bigcup_{n\ge0}\ker e_{U_n},\qquad
   T_z(Y)^n h=e_{J^+}Y(z^n)h=Y(z^n)e_{U_n}h \quad(n\ge1).
\]
Indeed, a vector in the kernel is a finite sum of differences
$Y(u)y-y$ with $u\in U$. Take $n$ so large that every such
$u$ is in $U_n$. Conversely $j_Pe_{U_n}=j_P$. For the
second formula use $Y(z)e_{J^+}=e_{zJ^+z^{-1}}Y(z)$ and
$e_{J^+}e_{zJ^+z^{-1}}=e_{J^+}$.

If $j_Ph=0$, finite dimensionality of $L$ gives one $n$
with $e_{U_n}h=0$. Invertibility of $T_z(Y)$ then gives $h=0$.

For surjectivity take an $A$-map $k:L\to r_P^G Y$ and lift it
to an $A$-map $f:L\to Y$ by compactness. Smoothness and finite
dimension give $n\ge1$ such that $z^{-n}J^-z^n$ fixes $f(L)$.
Consequently $h=e_{J^+}Y(z^n)f$ is a $J$-map by the same averaging
as before. Its image is
\[
      a_P(Y)h=\delta_P(z)^{n/2}(r_P^G Y)(z^n)k.
\]
By \eqref{eq:translated}, $T_z(Y)^{-n}h$ maps to $k$.
The other isomorphism follows from \eqref{eq:square}.
\end{proof}

Tensoring $a_P(Y)$ with $L$ and evaluating yields the
$A$-isomorphism
\[
             j_P:Y[\lambda]\xto(r_P^G Y)[\lambda|_A].
\]
It is crucial here that the restriction of $\lambda$ to $A$
is irreducible. This verifies also the injectivity criterion
of Blondel used in \cite[\S4.2]{KY}.
By Proposition~\ref{prop:recover} these chamber pairs are
obtained by \eqref{intro:rule} and \eqref{eq:out}. Since we
started from the prescribed constituent, this proves
Theorem~\ref{main:B}.

\begin{cor}\label{cor:generator}
Every Bernstein component has a type. For the component of
$\s$ a projective generator is
\[
              \cind_J^G\lambda\simeq\cind_S^G\Lambda .
\]
\end{cor}
\begin{proof}
Every cuspidal pair supplies the data of Chapter~\ref{ch:levi}.
The isomorphism follows by induction in stages. The module $X$
is projective by compact reciprocity. In the Bernstein decomposition
\cite{BD}, its summand complementary to the component of $\s$
is finitely generated, being a quotient of $X$. If nonzero, it
would have a simple quotient outside that component, contrary
to Proposition~\ref{prop:detect}. Thus $X$ belongs to the
component. To see that $X$
generates, divide a module of the component by the sum of the
images of maps from $X$. If the quotient is nonzero, a nonzero
cyclic submodule has a simple quotient in the component. A
nonzero map from $X$ to the simple quotient lifts to the cyclic
submodule and then, by projectivity, to the original module.
This contradicts the definition of the sum.
\end{proof}

Induction in stages identifies the two endomorphism algebras.
We do not claim that this identification preserves supports.

\section{Proof of the common construction theorem}\label{sec:finish}

We can now dispense with the chamber hypothesis for the data of
Chapter~\ref{ch:construction}.
\begin{proof}[Proof of Theorem~\ref{main:A}]
Take a selected $\tau$. Proposition~\ref{lem:levi} recovers $M$
with the stated ambiguity, and Theorem~\ref{thm:residual} gives
existence of $\sigma$. For any such $\sigma$ it gives $\rho$
and $\eta$. Use Corollary~\ref{cor:compactback} to choose
$(A,\xi)$ in $M$. When $V=0$, Remark~\ref{rem:sc} proves
the assertions on the two types and on compact induction.
For a trivial positive class this case occurs at a reduced
vertex. At other points the trivial class gives $V\ne0$
by the description of the residual link in \cite[\S1.2]{YYsc}.

Suppose $V\ne0$. Fix the path $\gamma$ occurring in the given
data. By Lemma~\ref{lem:align} every regular direction in $V$
has a representing radical $U$ with $L^{J\cap U}\ne0$. For any
one of these choices the same lemma allows us to match the paths
without changing $U$. The conjugation needed here lies in $N$,
so the $G$-inertial class is unchanged. We have
$\sigma=\Lambda$ and \eqref{eq:matchplane} holds.
Proposition~\ref{prop:move} identifies the representation on
$L_0$ with the chamber pair of the same Levi data at a nearby
point $y$. Thus $(J_0,\lambda_0)$ is a simultaneous cover of
$(A,\xi)$ by Theorem~\ref{thm:all}. Although $U$ was chosen
to define $L_0$, the Jacquet isomorphism holds with this fixed
space for every parabolic with Levi $M$.

The successive inclusions give isomorphisms
\[
        \Ind_{J_0}^J\lambda_0\simeq\lambda,\qquad
        \Ind_J^S\lambda\simeq\sigma .
\]
By reciprocity all three pairs occur in exactly the same
irreducible representations. This proves the type assertions.
The component is supercuspidal exactly when $M=G$, equivalently
$V=0$. Finally Theorem~\ref{main:B} gives a choice for every
component, with the full path space already giving the cover.
\end{proof}

\begin{cor}\label{cor:exact}
With the paths matched, the common pair $(J,\lambda)$ is a
simultaneous cover of the resulting $(A,\xi)$ if and only if
the inclusion $\sympV_\mu\to\sympV_\gamma$ is surjective. Equivalently
$\dim L=\dim\xi$. For $V\ne0$ one may test this by requiring
that $J\cap U$ act trivially on $L$ for one regular direction
and one extension as in Theorem~\ref{main:A}\textup{(iii)}.
\end{cor}
\begin{proof}
A cover must restrict to $\xi$ on $A$. For the converse, equality
of dimensions gives $L=L_0$ by \eqref{eq:project}, so $J=J_0$.
The equivalences follow from Proposition~\ref{prop:heis}, with
both signed groups trivial when $M=G$.
\end{proof}

The type at an arbitrary point of the common construction
also has a direct Jacquet formula. The domain of the formula
is independent of the choice of parabolic.

\begin{cor}\label{cor:restriction}
Keep a single choice of matched paths. For every $P=MU$ put
$L_P=L^{J\cap U}$ and regard it as an $A$-module. For every
smooth $G$-module $Y$ there is a natural isomorphism
\begin{equation}\label{eq:unpolar}
  \Hom_J(L,Y)\xto\Hom_A(L_P,r_P^G Y),\qquad
                      f\longmapsto j_P\circ(f|_{L_P}).
\end{equation}
Here $L_P\simeq\xi$ by \eqref{eq:project}. The compact inductions
from $(J,\lambda)$ and $(S,\sigma)$ are isomorphic projective
generators of the component.
\end{cor}
\begin{proof}
For $M=G$ the map is the identity. Otherwise, for this $P$
take $L_0=L_P$. Restriction is the reciprocity isomorphism
$\Hom_J(L,Y)\simeq\Hom_{J_0}(L_0,Y)$ by
Proposition~\ref{prop:heis}. Apply the Jacquet isomorphism
of Theorem~\ref{thm:all} to the pair of
Proposition~\ref{prop:move}. This proves \eqref{eq:unpolar}.
The last assertion follows from induction in stages and
Corollary~\ref{cor:generator}, using a chamber of $x+\avec_G$
when $M=G$.
\end{proof}

For different $P$ the subspaces $L_P$ of $L$ can be different,
as in Example~\ref{ex:two-lines}. Once one $L_P$ has been chosen
and its stabilizer taken, Theorem~\ref{main:A}\textup{(iii)}
allows us to use that same subspace for \emph{all} parabolics
with Levi factor $M$.

\section{Comparison with Kim--Yu}\label{sec:ky}

We prove Theorem~\ref{main:C}. First we identify the two paths
in the tame construction, allowing arbitrary compatible embeddings.
There are then two calculations. At zero we count the admitted
opposites of a direction in the prescribed flat. At positive depth
we compute the orthogonal complement in \eqref{eq:split}. This
separates the two uses of genericity and leads to a weakening of
the hypotheses in \cite[\S7]{KY}.

\subsection{The datum and the embeddings}\label{ky:setup}

In this section we assume the hypotheses of \cite[\S\S2.3 and
7.2]{KY}, except that we vary the diagram of embeddings as in
\cite[\S3.6]{KY} without initially imposing genericity. In
particular $p$ is odd and is not a torsion prime for the dual
absolute root datum. We use the original Heisenberg--Weil
construction of \cite[\S4]{Yu}. For genericity we use invariant
covectors on the Lie algebra as in \cite[\S3.1]{YYsc}. We never
identify them by restriction with the dual of the Lie algebra
of the connected center. For instance, in characteristic $p$
the trace on $\mathfrak{gl}_p$ vanishes on scalar matrices.

Let $G^0\subsetneq\cdots\subsetneq G^d=G$ be a tamely ramified
twisted Levi sequence. Thus over a common tame splitting field
each $G^i$ is a Levi subgroup of $G^{i+1}$ for $i<d$.
Choose an $F$-Levi subgroup $M^0$ of $G^0$
and put
\[
 \bA=\bA_{M^0},\qquad M^i=Z_{G^i}(\bA),\qquad M=M^d .
\]
By \cite[\S2.4]{KY}, $\bA=\bA_{M^i}$ for all $i$. The sequence
of the $M^i$ in $M$ may have repetitions. Use the diagram
of \cite[\S3.5]{KY} taking $y\in\BB(M^0)$ to $x_M\in\BB(M)$
and $x\in\BB(G)$. We often write $x$ also at intermediate
stages. Fix the embeddings among the $M^i$. To vary the diagram,
precompose each map $\BB(M^i)\to\BB(G^i)$ with translation
by the same element of $\avec_M=\avec_{M^i}$. The squares still
commute since the embeddings among the $M^i$ respect translation
by this common vector space. In this
way $x$ runs over $\Pi=x+\avec_M$ and all the Levi filtrations
stay fixed.

Assume $P_0=M^0_{y,0}$ is a maximal parahoric. Until
\S\ref{ky:smaller} take as initial compact group the full fixer
$D_0=K^{M^0}_y$ and let $\zeta$ be an irreducible representation
of it containing on $P_0$ an inflated cuspidal representation
of the reductive quotient. Since $D_0$ normalizes $P_0$, all
constituents on $P_0$ are of this form and $M^0_{y,0+}$ acts
trivially.

For $i<d$ let $\chi_i$ be the prescribed character of $G^i$,
$G^{i+1}$-generic of depth $r_i$ at every point of $\BB(G^i)$
as in \cite[\S7.2, D5]{KY}. In particular the same characters
serve for all the translations above. We take
$0<r_0<\cdots<r_{d-1}$ if $d>0$. Set $s_i=r_i/2$.
We specify the convention for the last character, since the
genericity test in \cite[\S7.2, D5]{KY} involves $G^{i+1}$
and applies only for $i<d$. For $d>0$ we take $\chi_d=1$ if
$r_d=r_{d-1}$, and a character of $G$ of depth $r_d$ if
$r_d>r_{d-1}$, as in \cite[\S3, D5]{Yu}. For $d=0$ we allow
the depth-zero pair alone or its external twist by a character
of $G$ of depth $r_0>0$. A depth-zero twist may instead be
absorbed in $\zeta$. Indeed, a character is trivial on
parabolic radicals by contraction. Thus it admits all directions
at every positive cut and its local depth at $x$ equals its
depth by \cite[Lemma~2.9.1]{YYsc}.

When the initial embedding is $0$-generic, inflate $\zeta$
to $K^0=D_0G^0_{x,0+}$ as explained in \S\ref{ky:formula}.
We write $\rho'_0$ for this inflation, following the indexing
of \cite[\S4]{Yu}. It is the initial $\rho_0$ of
\cite[\S7.4]{KY}. Write $K^i$ for the groups of the recursion
in \S\ref{ky:formula}. We put $\rho_i=\rho'_i\otimes\chi_i|_{K^i}$
and use $\rho'_i$ and $\chi_i$ to construct $\rho'_{i+1}$ for
$i<d$. Thus each character occurs once. Below we suppress
$\chi_d$ on $G$ and its restriction on $M$. One can lengthen
both chains before twisting
\cite[Propositions~2.10.2 and 2.10.6]{YYsc}.
Tensoring each class by the restricted character preserves
the path spaces and their stabilizers. It also commutes with
pure lift at every cut, by triviality on both radicals and
uniqueness in Lemma~\ref{lem:pure}.

Write $\g^i=(\Lie\bG^i)(F)$ and $\mathfrak m^i=(\Lie\bM^i)(F)$.
For a filtered $\bA$-module $W$ occurring here, $W_{\ne0}$ is
the sum of its nonzero algebraic weight spaces over $F$. Filter
a subspace by intersection and a quotient by the image filtration.
Write $\gr_{x,t}W=W_{x,t}/W_{x,t+}$. In addition to $E_i(x)$
of \eqref{intro:kygrade} put
\[
       B_j(t)=\gr_{x,t}\bigl((\g^j)_{\ne0}\bigr)
                        \qquad(0\le j\le d,\ t>0).
\]
We single out two conditions on $x$.
\begin{align}
 &\BB(M^0)\longrightarrow\BB(G^0)
                 \text{ is $0$-generic at }y,      \tag{Z}\label{ky:Z}\\
 &E_i(x)=0\quad(0\le i<d).                         \tag{H}\label{ky:H}
\end{align}
For $M^j\subset G^j$ the definition of genericity at $t\ge0$
is that $U_{a,x,t}=U_{a,x,t+}$ for all relative root groups
outside $M^j$, using an apartment of $M^j$ at the point
\cite[Definition~3.2]{KY}. Here $U_{a,x,t}=U_a\cap G^j_{x,t}$, with $U_{2a}\subset U_a$
when $a$ is multipliable. By ordered root
products the test says that the intersections with both
opposite radicals do not change at the cut. Conversely,
intersecting those equalities with each $U_a$ gives the root
tests. For $t>0$ the Moy--Prasad isomorphism identifies
the direct sum of the grades of the two radicals with $B_j(t)$,
since the zero weight space is $\mathfrak m^j$. In particular
the grade of $U_{2a}$ is counted only once.

In the splitting of $\g^{i+1}$ into $\g^i$ and the complementary
root spaces, both projections respect the filtration and the
$\bA$-weights. Indeed, over a common tame splitting apartment
the lattices split according to the roots, and the projections
descend, as in \cite[\S3.2]{YYsc}. Consequently
\begin{equation}\label{ky:old}
                B_{i+1}(s_i)=B_i(s_i)\oplus E_i(x).
\end{equation}
The positive tests in \cite[\S\S3.5 and 7.2]{KY} are
$B_{i+1}(s_i)=0$. Thus Kim--Yu genericity is equivalent to
\eqref{ky:Z}, \eqref{ky:H} and the vanishing of all the
$B_i(s_i)$.

\subsection{The positive products and the Levi pair}\label{ky:levipair}

In this section $C$ will denote a compact group. In the notation
of \cite[\S2]{Yu}, put
\[
 \JJ^{i+1}=(G^i,G^{i+1})_{x,(r_i,s_i)},\qquad
 \JJ^{i+1}_+=(G^i,G^{i+1})_{x,(r_i,s_i+)} .
\]
Over a common tame splitting apartment these mixed groups use
depth $r_i$ on the torus and the roots of $G^i$, and $s_i$
or $s_i+$ on the remaining roots of $G^{i+1}$. We take the
$F$-points. For the positive groups put
\begin{equation}\label{ky:groups}
 C=G^0_{x,0+}\prod_{i<d}G^{i+1}_{x,s_i},\qquad
 C_+=G^0_{x,0+}\prod_{i<d}G^{i+1}_{x,s_i+}.
\end{equation}
Let $\phi$ be the product on $C_+$ of the extended characters
$\widehat\chi_i$ of \cite[\S4]{Yu}. For arbitrary embeddings
the positive character alone can be defined by the successive
projections of \cite[\S3.2]{YYsc}. Write
$C_M=C\cap M$, $C_{M,+}=C_+\cap M$, $\phi_M=\phi|_{C_{M,+}}$.
Superscripts $+,-$ will always mean intersections with the
radicals $U,\bar U$ of a pair of parabolics with Levi $M$.

The two Levi intersections are given by the same products
with $M^j$ in place of $G^j$. All four groups, and their
intersections with positive filtration groups, have the
corresponding ordered root descriptions. To see this, take
a common tame Galois splitting field and an apartment for a
maximal torus in $M^0$ through the point over that field.
In the product description the depth on a root is the cutoff
for the first group containing it. For intersection with
$G_{x,t}$ replace each cutoff by its maximum with $t$.
Use \cite[Lemma~2.10 and Remark~2.11]{Yu} to identify the
rational products with the rational points of these filtered
groups. Strict cutoffs can be replaced by sufficiently small
positive increases over the fixed splitting field. Equal
successive cutoffs can be combined. Retaining just the zero
weights gives the Levi products. The two orders of factorization
into signed and Levi factors descend by uniqueness in the big
cell, as in \cite[Proposition~4.3]{KY}.

The projections defining the extensions restrict to the Levi
projections, so $\phi_M$ is the corresponding character there.
Moreover
\begin{equation}\label{ky:kill}
                         \phi(C_+^\pm)=1 .
\end{equation}
Indeed the projection on the additive quotient at each step
preserves signed weights, and the character of the preceding
group is trivial on its parabolic radicals. This is the
calculation in the proof of \cite[Lemma~6.2]{KY}, which uses
no genericity of the embedding. See also \cite[\S3.2]{YYsc}.

\begin{lem}\label{ky:levi}
The Kim--Yu pair in $M$ with initial representation $\zeta$
is a compact constituent $(A,\xi)$ of a refined inducing pair
at $\bar x_M$. The corresponding path $\mu$ can be chosen with
\[
         A=D_0 C_M,\qquad A\cap N_M=C_M,\qquad
         \text{scalar pair }(C_{M,+},\phi_M).
\]
\end{lem}
\begin{proof}
First pass to the reduced fixer $F_y^{M^0}$. Extend $\zeta$
trivially across the central lattice $\Gamma_{M^0}$ of
\S\ref{sec:fixers} and take any irreducible constituent of the
finite-index induction to $F_y^{M^0}$. Its restriction contains
$\zeta$ by reciprocity. All its constituents on $P_0$ are
inflated cuspidal representations by conjugacy. At the reduced
vertex the intersections with proper parabolic radicals map
onto the radicals of proper parabolics in the reductive quotient.
Thus the inducing representation has the vanishing required in
the proof of Lemma~\ref{lem:complete}. Its positive class is
trivial, so all directions are admitted and opposition holds.
The central lattice acts trivially. Thus \cite[Theorem~4.1.3]{YYsc}
gives a depth-zero cuspidal input.

Apply \cite[Theorem~3.4.1]{YYsc} in $M$. Here $M^0$ is elliptic
modulo the center of $M$, and the restricted characters are
generic at the strict steps by the argument of
\cite[Lemma~5.3]{KY}. Indeed restriction of the realizing
covector to $\mathfrak m^i$ preserves invariance, and each
coroot of $M^{i+1}$ outside $M^i$ is a coroot of $G^{i+1}$
outside $G^i$ with the same value. At a strict step this
also gives the exact dual depth. For the Weyl group condition, work over a common splitting
field with a maximal torus $T$ of $M^0$. The leading toral
form is unchanged by restriction. Its stabilizer in
$W(M^{i+1},T)$ is therefore
\[
       W(M^{i+1},T)\cap W(G^i,T)=W(M^i,T).
\]
Indeed $M^{i+1}\cap G^i=M^i$ and all representatives of a
Weyl element differ by elements of $T$.
At every step, even a repetition, $\chi_i$ is nontrivial
on $M^i_{x,r_i}$ since it is nontrivial on $G^i_{x,r_i}$.
Indeed the latter group factors into the former and two
radical factors on which $\chi_i$ is trivial.

To justify the application with repetitions, combine consecutive characters
on the same group up to and including the character for the
next strict step. The earlier ones are trivial at its depth,
so they change neither the mixed character nor the Weil action
at that step. Indeed on the mixed plus group of the strict
step the additive projection onto the old Lie algebra has
depth at least that of the step. We can use the same realizing
covector, hence also the same special isomorphism over a tame
splitting field. At each repetition the symplectic space
is zero, so the only action added is the group character.
On the preceding compact group one obtains the product of the
characters, and the redundant half-depth factors already belong
to the preceding positive product. A final string of characters
on $M$ is a twist of $M$, also when all the groups coincide.
This is the convention following \cite[Theorem~15.7]{Yu}.
It preserves the scalar pair with its indicated twists.

The full inducing group is $F_y^{M^0}C_M$. Its compact part is
$D_0C_M$ since $\avec_{M^0}=\avec_M$, and $D_0\cap N_M=M^0_{y,0+}$
by the positive filtration intersection. The tensor product of
the positive factors is irreducible on $C_M$ by the Heisenberg
calculation in \cite[\S3.4]{YYsc}. Take one irreducible
$D_0$-subspace of class $\zeta$ in the initial representation
and tensor it with the positive factors. This gives precisely
$\xi$ of \cite[\S7.4]{KY}. An endomorphism of this tensor product
commuting with $C_M$ acts on the initial multiplicity space.
Imposing $D_0$-equivariance leaves only scalars on the chosen copy.
This proves irreducibility. The assertions on the path and
its scalar pair are those of the comparison in $M$.
\end{proof}

\subsection{Recognition of the lifted path}\label{ky:path}

Let $N=G_{x,0+}$, $D=K^M_{x_M}$ and $S_M=ND$ as in
\S\ref{sec:flat}. Lift $\eta=\Ind_A^D\xi$ to $\Lambda$ on $S_M$
and lift the path $\mu$ of Lemma~\ref{ky:levi} to $\gamma$ as in
\S\ref{sec:pathspace}. We identify the positive stabilizer
of $\gamma$ by comparing the two inductions at every cut. Here
$x$ need not project to a vertex of the reduced building of
$G^0$, and $G^0$ need not be elliptic modulo the center of $G$.

\begin{lem}\label{ky:positive}
The path $\gamma$ is the path of the scalar pair $(C_+,\phi)$
at every cut. More precisely, for $Q=G_{x,t}$, $t>0$, the
induction from $C_+\cap Q$ to $Q$ of the restriction of $\phi$
is isotypic of the class of $\gamma$ at $Q$, extending the
path by trivial classes if necessary. We have
\begin{equation}\label{ky:symp}
 H=J\cap N=C,\qquad H_+=C_+,\qquad
 \sympV_\gamma=C/C_+
       =\mathop{\bigoplus}\limits_{i<d}^{\perp}
                         \gr_{x,s_i}(\g^{i+1}/\g^i).
\end{equation}
Here $J=\Stab_{S_M}(\gamma)$. The residual cone for
$\tau=\gamma_1$ is the tangent cone at $\bar x$ to the image
of $\BB(G^0)$ in $\cB_G$.
\end{lem}
\begin{proof}
Apply \cite[Proposition~3.1.2]{YYsc} to the tower of the $G^i$
at $x$ and to the tower of the $M^i$ at $x_M$. The local
statement there requires neither ellipticity nor a vertex.
At the strict steps in $M$ use \cite[Lemma~5.3]{KY}. The
restricted products and characters were identified above.
In particular the two inductions
\[
 \Ind_R^Q(\phi|_R), \qquad
 \Ind_{R_M}^{Q_M}(\phi_M|_{R_M}),\qquad
 R=C_+\cap Q,\quad R_M=R\cap M,\quad Q_M=Q\cap M
\]
are isotypic. By Lemma~\ref{ky:levi} the class on the Levi side
is the term of $\mu$ on $Q_M$, which we denote by $\mu(Q_M)$.
This notation allows repetitions as in \S\ref{sec:pathspace}.
The local proposition gives \eqref{ky:symp} and the assertion
on the cone for the path on the ambient side. For the latter, take $t>0$ smaller
than every strict depth and small enough that $Q=N$. If there
are no strict steps the cone is the whole tangent cone.
At every $u>0$ the admitted cone is likewise the tangent cone
of the corresponding intermediate building by
\cite[Proposition~3.1.2(ii)]{YYsc}. In particular the ambient
initial class is selected, since each admitted germ has an
opposite in one of these apartments.

It remains to identify the ambient class at \emph{every} $Q$
with the pure lift of $\mu(Q_M)$. Take a unit vector $f$ supported on the
identity coset in $\Ind_R^Q(\phi|_R)$. By \eqref{ky:kill}
and disjointness of the cosets,
\[
       \langle e_{Q^\pm}f,f\rangle=[Q^\pm:R^\pm]^{-1}.
\]
By isotypy the common irreducible class $\delta$ has both
signed fixed spaces nonzero. Thus $\delta^{Q^+}$ is irreducible
over $Q_M$ by \cite[Lemma~1.3.1]{YYsc}. Since $R_M$ normalizes
$Q^+$, the nonzero vector $e_{Q^+}f$ still transforms under
$R_M$ by $\phi|_{R_M}$. Projecting onto a summand on which
this vector has nonzero projection gives
\[
 0\ne\Hom_{R_M}(\phi|_{R_M},\delta^{Q^+})
 \simeq\Hom_{Q_M}\bigl(\Ind_{R_M}^{Q_M}(\phi_M|_{R_M}),
                                      \delta^{Q^+}\bigr).
\]
By the Levi isotypy the label is $\mu(Q_M)$. Uniqueness
in Lemma~\ref{lem:pure} identifies $\delta$ with the required
lift at every cut, hence identifies the two paths.
\end{proof}

\subsection{The two tests at the given point}\label{ky:tests}

The description of the residual cone gives the following
count for any regular direction of the prescribed flat.

\begin{prop}\label{ky:opposites}
Suppose $M\ne G$. Use an actual ray in $\Pi$ of regular
direction $v$ in $\avec_M/\avec_G$ and let $U$ be its
radical. Then
\[
 \#\{\text{opposites of }v\text{ in }X(x,\tau)\}
       =[G^0_{x,0}\cap U:G^0_{x,0+}\cap U].
\]
In all cases $V=\avec_M/\avec_G$ in the specified apartment
if and only if \eqref{ky:Z} holds.
\end{prop}
\begin{proof}
By Lemma~\ref{ky:positive}, $X(x,\tau)$ is the unit link of
$\BB(G^0)$ modulo $\avec_G$, with the central directions of
$G^0$ modulo $\avec_G$ retained. Opposition there agrees with
ambient opposition. In fact any two such germs lie in an
apartment of $G^0$ whose embedding preserves negation, and the
criterion in either space is that their angle be $\pi$.

The ray was chosen in $\Pi\subseteq\BB(G^0)$. Hence its
radical in $G^0$ is $G^0\cap U$, with Levi $M^0$. If its
projection to the reduced building of $G^0$ is nonzero, the
opposite central component is prescribed, and the proof of
Lemma~\ref{lem:germs} in $G^0$ shows that
\[
                 (G^0_{x,0}\cap U)/(G^0_{x,0+}\cap U)
\]
acts simply transitively on the possible opposite germs.
For a central direction of $G^0$ this quotient is trivial
and the opposite is unique. This proves the count.

Apply the count also to $-v$. The two indices are one exactly
under \eqref{ky:Z}, since the two radicals together account
for all the relative roots of $G^0$ outside $M^0$. This proves necessity
since every unit vector of $V$ has a unique opposite in $X$.
Conversely, under \eqref{ky:Z} the count gives a unique
opposite for a regular $v$. Thus Proposition~\ref{prop:product}
identifies $V$ with the product of $\avec_M/\avec_G$ and the
plane in $M$ for the initial class of $\mu$. The latter plane
is zero by supercuspidal completion and
\cite[Theorem~5.3.1]{YYsc}. When $M=G$ this last vanishing suffices
and \eqref{ky:Z} is vacuous.
\end{proof}

\begin{prop}\label{ky:complement}
For the prescribed lift on $S_M$ at any point of $\Pi$ one has
\begin{align}
 J&=(C\cap\bar U)A(C\cap U)=D_0 C,\qquad
             L^{J\cap U}\simeq\xi\quad\text{over }A,\label{ky:pair}\\
 \sympV_\gamma&=\sympV_\mu\ \perp\
          \mathop{\bigoplus}\limits_{i<d}^{\perp} E_i(x) .
 \label{ky:sum}
\end{align}
In particular $[J:J_0]=q^{\frac12\sum_i\dim_{\bk} E_i(x)}$,
with $J_0$ as in \S\ref{sec:heis}.
\end{prop}
\begin{proof}
Equation \eqref{ky:pair} follows from Lemmas~\ref{lem:path}
and~\ref{lem:factor} since $H=C$ and $A=D_0 C_M$. Under
\eqref{ky:symp} the inclusion in Proposition~\ref{prop:heis}
identifies $\sympV_\mu$ with the sum of the zero-weight
grades $\gr_{x,s_i}(\mathfrak m^{i+1}/\mathfrak m^i)$, by
the Levi intersections and restriction of $\phi$. Each is
orthogonal to the other weights at that step, since the leading
covector vanishes on nonzero weights. The two signs in
$E_i(x)$ pair perfectly, by the nondegeneracy of the mixed
quotient and the weight decomposition of its bracket pairing.
This proves \eqref{ky:sum}. Apply \eqref{eq:ratio}.
\end{proof}

Under \eqref{ky:Z} we have $S_M=S$ by Proposition~\ref{lem:levi},
and $\Lambda$ satisfies \eqref{intro:rule} by
Theorem~\ref{thm:residual} and Lemma~\ref{lem:input}.
Corollary~\ref{cor:exact} now gives
Theorem~\ref{main:C}\textup{(ii)}. Without \eqref{ky:Z} the
index calculation still holds on $S_M$. It does not identify
$M$ with the Levi recovered from the link.

\subsection{The representation and the cover}\label{ky:formula}

We can now give a sharp form of the comparison at the specified
point, using Kim and Yu's own construction.

\begin{thm}\label{thm:kyweaken}
Assume \eqref{ky:Z}. Use the formulas of \cite[\S7.4]{KY} at $x$,
allowing arbitrary positive half-depth jumps. The resulting pair
$(K^d,\rho_d)$ is a cover of the prescribed $(A,\xi)$ if and only if
\eqref{ky:H} holds. In this case it is the pair $(J,\lambda)$ of
Theorem~\ref{main:A} at $x$.
\end{thm}
\begin{proof}
First we verify that the formulas define a representation. By
\eqref{ky:Z} the parahoric root products give
$G^0_{x,0}=P_0G^0_{x,0+}$. Hence $K^0=D_0 G^0_{x,0+}$ has
quotient $D_0/M^0_{y,0+}$ by $G^0_{x,0+}$, on which to take
$\zeta$. Put
\[
     K^{i+1}=K^i\JJ^{i+1}=K^i G^{i+1}_{x,s_i}.
\]
For the second equality use
$G^{i+1}_{x,s_i}=G^i_{x,s_i}\JJ^{i+1}$ as in the proof of
\cite[Proposition~3.1.2]{YYsc}, and $G^i_{x,s_i}\subseteq K^i$.
Here $\JJ^{i+1}$ is the mixed group of \S\ref{ky:levipair}.
Every $K^i$ fixes the point in $G^{i+1}$. Thus
\cite[Proposition~11.4 and Theorem~11.5]{Yu} give the
Heisenberg--Weil action on $K^i\ltimes\JJ^{i+1}$, with trivial
action of $K^i\cap G^i_{x,0+}$ in the first factor. The intersection
$K^i\cap\JJ^{i+1}=G^i_{x,r_i}$ acts trivially in
$\rho'_i$. Indeed it lies in the preceding positive plus
group, on which the earlier characters act by scalars, and
$r_i$ exceeds each preceding depth. For $i=0$ use inflation. On this
intersection the twist by $\chi_i$ in the first factor agrees
with the scalar action in the second. Hence the graph
$(h,h^{-1})$ acts trivially in the tensor product and the
representation descends to $K^{i+1}$. This is the recursion
of \cite[\S4]{Yu}. No further condition on the embeddings occurs
here. We have $K^d=D_0 C=J$.

The dimensions of the successive Heisenberg factors are the
square roots of the orders of their symplectic spaces.
The two constructions start with the same $\zeta$. Thus
\eqref{ky:sum} gives
\[
 \frac{\dim\rho_d}{\dim\xi}
 =\prod_{i<d}|E_i(x)|^{1/2}=[J:J_0].
\]
If any $E_i(x)$ is nonzero, $\rho_d$ therefore cannot restrict
to $\xi$ on $A$, as a cover must.

Now suppose \eqref{ky:H} holds. We explain the two uses of
genericity in the proof of \cite[Theorem~7.5, condition~(ii)]{KY}.
At step $i+1$ the images of the two radical factors of
$\JJ^{i+1}$ in the mixed quotient are the two signed parts of
$E_i(x)$. Indeed, each factor maps into its indicated sum of weight
spaces by the root description. The three factors together
surject onto the quotient, and the Levi factor maps into weight
zero. The direct sum of the three subspaces therefore gives
surjectivity on each. Since $E_i(x)=0$ we obtain
\[
             (\JJ^{i+1})^\pm=(\JJ^{i+1}_+)^\pm .
\]
The Levi inclusion therefore identifies the two symplectic
spaces. At a strict Levi step it also identifies the Heisenberg
groups obtained by dividing by the kernels of the two mixed
characters. Indeed the characters agree on the Levi mixed plus
group. Their image there is $\mu_p$ since $\chi_i$ is nontrivial
on $M^i_{x,r_i}/M^i_{x,r_i+}$, as in Lemma~\ref{ky:levi}.
The induced map is therefore an isomorphism on the centers as
well as on the quotients by the centers.

We need compatibility of the special isomorphisms to compare
the actions of the preceding Levi group. Over a common tame
splitting field use one extension of the residue additive
character as in \cite[Remark~9.2]{Yu}. Choose opposite parabolics
of $G^{i+1}$ over this field with Levi $G^i$. Intersecting with
$M^{i+1}$ gives opposite parabolics with Levi $M^i$. Indeed
one can define the first pair by a cocharacter in the common
maximal torus of $M^0$ and use its root signs also in $M^{i+1}$.
In the construction of
\cite[Proposition~11.4, pp.~603--604]{Yu}, a depth-$s_i$ root
element $u$ for a root of $M^{i+1}$ outside $M^i$ has the
same image $(\bar u,0)$ under the two maps, using inclusion
on the first coordinate. The maps agree on the center via the
common character. These elements and the center generate the
Levi Heisenberg group over the splitting field. The special
isomorphisms over $F$ are the restrictions of
these maps to the rational Heisenberg groups by
\cite[Lemma~10.3 and the proof of Proposition~11.4]{Yu}.
The compatibility therefore descends even if extra root
grades appear over the splitting field. Only over $F$ do we
need surjectivity on the symplectic spaces. Conjugation by the preceding
Levi group now gives the same symplectic action, so we pull back
the same Weil representation, with the normalization of
\cite[\S10]{Yu}. When $M^i=M^{i+1}$ the two
rational symplectic spaces are zero. The new Heisenberg factor on
the mixed group is then scalar and its restriction to
$M^i_{x,r_i}$ is $\chi_i|_{M^i_{x,r_i}}$. On the preceding
Levi group the Weil action is trivial and the twist is by
$\chi_i$. Thus one obtains precisely the repeated step in $M$.
Induction gives $\rho_d|_A\simeq\xi$.

For the second use of genericity, \eqref{ky:symp} gives
$C^\pm=C_+^\pm$ since their images are the sums of the signed
parts of the $E_i(x)$. The representation on $C_+$ is scalar
of character $\phi$ by the calculation of
\cite[Proposition~4.4]{Yu}. By \eqref{ky:kill}, $\rho_d$ is
trivial on both signed factors. For $\lambda$ the same conclusion follows by applying
\eqref{ky:pair} to each sign, since
$\dim L=\dim\xi$ by \eqref{eq:ratio}.
Thus an intertwiner over $A$ intertwines over $J$ by the
factorization in \eqref{ky:pair}. The assertion on covers follows
from Theorem~\ref{main:A} and Corollary~\ref{cor:exact}.
Restoring $\chi_d$ tensors the two actions on $J$ by the
same character and the prescribed Levi action by its
restriction to $A$. The signed fixed spaces and all indices
are unchanged.
\end{proof}

By \eqref{ky:old} this proves Theorem~\ref{main:C}\textup{(i)}
at the given Kim--Yu embedding. In particular no displacement of
$x$ is needed to identify the representations.

\subsection{Equality of the families}\label{ky:families}

\begin{proof}[Proof of Theorem~\ref{main:C}\textup{(iii)}]
Fix one Kim--Yu datum for the component, with full initial
compact fixer. Part~\textup{(i)} gives one inclusion. Conversely,
take any cover produced by Theorem~\ref{main:A}, using
$(J_0,\lambda_0)=(J,\lambda)$ when the polarization is trivial.
For a proper Levi use Lemma~\ref{lem:align} to match its paths
while preserving the chosen radical. For $M=G$ the Levi path
is the ambient path by definition. Equality of the inertial
classes permits us to conjugate the Levi data and remove an
unramified twist so that
both constructions refer to the same supercuspidal
representation of $M$.

We may match the Levi point, path and compact constituent
simultaneously. The reduced points form one $M$-orbit and
the paths at a fixed reduced point form one orbit under its
fixer \cite[Theorems~1.1.2 and 2.3.1]{YYsc}. Once the paths
agree, the compact constituents are conjugate under the full
path stabilizer \cite[Corollary~2.1.2]{YYsc}. Indeed the compact
part is normal and, together with the central lattice
$\Gamma_M$, has finite index in that stabilizer. These operations
can translate an enlarged point along its flat, leaving the flat
unchanged. The unramified twist affects none of these compact data.

Changing the embedding of $\BB(M)$ in $\BB(G)$ only translates
the image of the fiber over $\bar x_M$ by a vector in
$\avec_M$ \cite[\S3.1]{KY}. We therefore have the same
$\Pi,\mu,A,\xi$ as for the fixed datum in
Lemma~\ref{ky:levi}. At each point of $\Pi$ the label on $D$ is
determined by $\eta=\Ind_A^D\xi$. An isomorphism of the labels
gives isomorphic pure lifts by Lemma~\ref{lem:pure}. An intertwiner
of these lifts respects the path projectors and the signed
averages, so the choices of copies do not affect the resulting
pairs. In addition, translating the diagram as in
\cite[\S3.6]{KY} leaves $C_M,C_{M,+},\phi_M$ fixed, hence also
the path $\mu$ by the isotypic induction at each cut.

If $M\ne G$, move from the matched point by a small positive
multiple of a velocity in the open cone defining $P$.
Choose the velocity to avoid the hyperplanes through the point
in both Lemma~\ref{lem:subdivision} and \cite[Lemma~3.6]{KY}.
The two arrangements are locally finite, and the latter
hyperplanes are proper since the relevant roots are nonzero
on $\bA$. Proposition~\ref{prop:move} identifies the pair at
the new point with $(J_0,\lambda_0)$, including the subgroup.
There the translated diagram is Kim--Yu generic and
part~\textup{(i)} applies. If $M=G$ the Levi comparison itself
suffices.
\end{proof}

Consequently the same family is obtained by retaining only
outputs for which the full path space gives the cover.
If \eqref{ky:Z} and \eqref{ky:H} hold but some $B_i(s_i)\ne0$,
an arbitrarily small generic displacement as above preserves the
pair. If \eqref{ky:Z} holds and some $E_i(x)\ne0$, the
unpolarized type cannot be a Kim--Yu pair with full initial
compact fixer for this component. Its dimension exceeds
$\dim\xi$, which is constant throughout the family by the same
conjugacy argument.

\begin{ex}[Two half-depth walls in the same apartment]\label{ex:kygl3}
Take $p\ge5$ and
\[
 G=\GL_3(F),\qquad G^0=\GL_2(F)\times F^\times,\qquad
 M^0=M=T
\]
with the first two coordinates forming the block and $T$ diagonal.
Here $M^0=M^1$ as allowed in \cite[\S2.4]{KY}.
Use the trivial representation of $T(\cO_F)$ and the depth-one
character $\chi_0(g,a)=\chi(\det g)$ of $G^0$, with no final
twist. Choose a character $\chi:F^\times\to\C^\times$ trivial
on $1+\fp_F^2$ and satisfying
$\chi(1+\varpi_F u)=\psi(\bar u)$ for a nontrivial additive
character $\psi$ of $\bk$. In the trace pairing the leading matrix
is $\operatorname{diag}(1,1,0)$ after removing the depth factor.
Its differences across the two blocks are units, and its Weyl
stabilizer is exactly the Weyl group of $G^0$. The prescribed
Levi character is $(\chi,\chi,1)|_{T(\cO_F)}$.

A root $e_a-e_b$ jumps at $1/2$ precisely when
$x_a-x_b\in\tfrac12+\Z$. The only roots tested at zero in $G^0$
are $\pm(e_1-e_2)$. Thus the following two points both satisfy
\eqref{ky:Z}, and neither is Kim--Yu generic.
\[
\begin{array}{ccccc}\toprule
 x & \text{roots jumping at }1/2 & \dim_{\bk} B_0(1/2)
     & \dim_{\bk} E_0(x) & [J:J_0]\\ \midrule
 (0,1/2,1/4)&\pm(e_1-e_2)&2&0&1\\
 (0,1/3,1/2)&\pm(e_1-e_3)&0&2&q\\ \bottomrule
\end{array}
\]
At the first point the jumping root groups in $G^0_{x,1/2}$
already belong to $G^0_{x,0+}$. For a direct check, translate
$x_2$ slightly. The first factor of $C$ in \eqref{ky:groups}
stays fixed and the roots outside $G^0$ have no half-depth jump.
Hence $C$ stays fixed and so does $J=T(\cO_F)C$. The Levi
character and triviality on the signed factors determine the
same character of $J$ as at the nearby generic point.
At the second point two new one-dimensional root grades pair
perfectly. The space of dimension $q$ must be replaced by a
line to give the prescribed cover.
\end{ex}

In the one-step case $G^0=M^0$, the earlier grade $B_0(s_0)$
is always zero and \eqref{ky:Z} is automatic. Here Kim--Yu genericity
is exactly the condition for avoiding polarization. This explains
the agreement in the toral example in \S\ref{sec:toral}.

\subsection{Smaller initial compact subgroups}\label{ky:smaller}

Kim and Yu allow a compact open subgroup $B$ of $M^0$ containing
the maximal parahoric $P_0=M^0_{y,0}$ as a normal subgroup
\cite[\S7.1]{KY}. Then $B\subseteq D_0$. Indeed $P_0$ fixes
only the given reduced vertex, since a second fixed point would
give a fixed direction in the spherical building of the reductive
quotient. A proper parabolic cannot contain the entire finite
reductive group. Thus the normalizer fixes the vertex, and
compactness kills the central translation.

For a generic diagram write $\lambda_{B,\zeta}$ for the
Kim--Yu representation constructed from an allowed irreducible
$\zeta$ on $B$. Its group is $BC$. Induction gives the relation
with the full initial fixer.
\begin{equation}\label{ky:ind}
 \Ind_{BC}^{D_0C}\lambda_{B,\zeta}\simeq
 \bigoplus_{\zeta'\in\Irr D_0}
       \dim\Hom_B(\zeta,\zeta'|_B)\ \lambda_{D_0,\zeta'} .
\end{equation}
Only terms of positive multiplicity are included. In fact
$C\cap D_0=M^0_{y,0+}$ by the positive filtration intersection,
and $D_0$ normalizes $C$. The positive factor on $D_0C$ restricts
to the same construction on $BC$. This follows by restricting the
actions at each step of \cite[\S7.4]{KY}. The initial factor is
inflated through the quotient by $C$. The tensor identity and
reciprocity now give \eqref{ky:ind}. Each $\zeta'$ occurring is
allowed, since it contains a cuspidal constituent on $P_0$ and
the others are its conjugates. In the remark following
\cite[\S7.1, condition~(iii)]{KY}, normality gives one orbit
of constituents. They need not form a single isomorphism
class, as the next example shows for the full fixer.

\begin{ex}\label{ex:kysmall}
Even for a single component the pair on a smaller group need
not occur in the common construction. Take
$G=M=G^0=\cD^\times/F^\times$ at depth zero, where $\cD$ is
a quaternion division algebra over $F$. The building is a point and $G$ is
compact. The connected parahoric $B=\cO_{\cD}^\times/\cO_F^\times$
has index two, and its reductive quotient is
$\bk_E^\times/\bk^\times$. Here $\bk_E$ is the residue field of the unramified quadratic extension $E/F$. Write
$\cD=E\oplus E\Pi_{\cD}$ with
$\Pi_{\cD}^2=\varpi_F$ and conjugation by $\Pi_{\cD}$ the Galois
involution on $E$. Over $E$ the point is the midpoint of the
standard edge. Write $\sigma$ for the nontrivial element of $\Gal(E/F)$. The matrices
$\left(\begin{smallmatrix}a&b\\\varpi_F b^\sigma&a^\sigma\end{smallmatrix}\right)$
for $a+b\Pi_{\cD}$ identify the units with the rational subgroup of
the upper Iwahori modulo scalars, whereas $\Pi_{\cD}$ interchanges
the two vertices. This gives the connected parahoric by unramified descent.
Reduction of units gives $a+b\Pi_{\cD}\mapsto\bar a$ modulo $\bk^\times$ and hence the asserted quotient.

Take a character $\zeta$ of that quotient of order $q+1$.
It is cuspidal since the quotient is the group of rational
points of a torus. Conjugation by $\Pi_{\cD}$ acts by the
$q$th power, hence inverts $\zeta\ne\zeta^{-1}$. Thus
$\Ind_B^G\zeta$ is irreducible by the index-two criterion.
By reciprocity this is the only irreducible representation
containing $\zeta$. Thus $(B,\zeta)$ is a Kim--Yu type for a
single component. The common construction gives
$(G,\Ind_B^G\zeta)$, since the positive path is trivial and the
point fixer is $G$. This is exactly the distinction in \eqref{ky:ind}.
Here the restriction to $B$ is $\zeta\oplus\zeta^{-1}$.
\end{ex}

Theorem~\ref{main:C}\textup{(iii)} concerns one component and
requires no exhaustion theorem. If $\bG$ splits tamely and $p$
is odd and prime to the order of the absolute Weyl group, every
irreducible smooth representation contains a Kim--Yu type
\cite[Theorem~7.12]{Fin}. Even if one starts with a smaller
initial group, reciprocity and \eqref{ky:ind} show that the
representation contains a type with full initial fixer. Thus
in this range the comparison of families holds in every
Bernstein component.

\section{A toral example in the general linear group}\label{sec:toral}

We illustrate Theorem~\ref{main:C} in a case in which the
Kim--Yu condition on embeddings is sharp. We calculate the
three compact subgroups of $M$ and the two
radical factors of $J$ in an example. The two inclusions in
$A\subset A_1\subset D$ will be strict. The first index can be
arbitrarily large even with $M$ and the point $\bar x_M$ fixed.

\subsection{The inducing pair in the Levi subgroup}

In this section $E$ denotes a field and $B$ a matrix.
Suppose $p$ is odd. Let $E/F$ be unramified of degree $n\ge2$,
$\varpi$ a uniformizer of $F$, and $q=|\bk|$. Use an
$\cO_F$-basis of $\cO_E$ to embed $E$ by multiplication in
$\Mat_n(F)$. Put
\[
 G=\GL_{n+1}(F),\qquad M=\GL_n(F)\times F^\times,\qquad
 T=E^\times\times F^\times .
\]
Take $x_M\in\BB(M)$ given by the lattice functions
$t\mapsto\varpi^{\lceil t\rceil}\cO_E$ and
$t\mapsto\varpi^{\lceil t\rceil}\cO_F$.
Thus $D=\GL_n(\cO_F)\times\cO_F^\times$
and $F_0=Z(M)D$.

Choose an integer $r\ge3$ and put $s=r/2$, $m=\lceil s\rceil$.
Let $\beta$ generate the residue field $\bk_E$ of $E$ over
$\bk$ and let $B\in\Mat_n(\bk)$ be its multiplication matrix
in the reduction of our chosen basis. For a nontrivial additive character $\psi$
of $\bk$ take a character $\chi_E$ of $E^\times$ satisfying
\[
 \chi_E(1+\varpi^r z)=
 \psi\bigl(\Tr_{\bk_E/\bk}(\beta\bar z)\bigr)
 \qquad(z\in\cO_E).
\]
Such a character exists by extension in the finite abelian group
$\cO_E^\times/(1+\fp_E^{r+1})$ and a choice of value at $\varpi$.
The trace pairing of the residue fields is nondegenerate by
separability. Thus the displayed character on the last quotient
is nontrivial, even when $p\mid n$.

Fix an additive character $\Psi$ of $F$ inducing $\psi$ on
$\cO_F$. The character $\chi=\chi_E\boxtimes\one$ of $T$ is
generic of depth $r$ for both $M$ and $G$ in the sense of
\cite[\S\S8--9]{Yu}. Indeed, for a lift $\widetilde\beta\in\cO_E$
of $\beta$, the functional realizing its depth-$r$ restriction
via $\Psi$ is
\[
 (z,u)\longmapsto\varpi^{-r}\Tr_{E/F}(\widetilde\beta z)
                   \qquad ((z,u)\in E\oplus F=\Lie(\bT)(F)).
\]
Over $E$ the entries of its leading diagonal form are the $n$
conjugates of $\beta$ and $0$. They are distinct, so the value
of the functional on each coroot has valuation $-r$, and the
Weyl stabilizer of the leading form is trivial. This verification
is independent of the point in $\BB(T)$.

Use the one-step datum $T\subset M$ with depths $(r,r)$, character $\chi$,
trivial depth-zero representation and trivial final character.
The torus $T$ is elliptic modulo $Z(M)$ and its reduced point
fixer is $T$ itself. The point $x_M$ lies in the image of
$\BB(T)$. Indeed $\cO_E\otimes_{\cO_F}\cO_E\simeq
\prod_{\sigma\in\Gal(E/F)}\cO_E$ by unramifiedness. The lattice
function after extension to $E$ thus splits along the eigenlines
of $T$ with equal shifts on each Galois orbit. We obtain a
supercuspidal representation $\rho=\rho_E\boxtimes\one$ of
depth $r$ by \cite[Theorems~3.4.1 and 3.4.2]{YYsc}.
See also \cite[Theorem~15.1 and Remark~15.2]{Yu}. The last
factor acts trivially since it is central and its character at
each step is trivial. Put
\[
 U^j=1+\fp_F^j\Mat_n(\cO_F)\quad(j\ge1),\qquad
 T_0=\cO_E^\times\times\cO_F^\times .
\]
By \cite[Theorem~3.4.1]{YYsc} we may take the path $\mu$ of the
inducing copy at $\bar x_M$. Then $\kappa$ is Yu's inducing
representation and
\[
 \Kref=T M_{x_M,s}=(E^\times U^m)\times F^\times,\qquad
 A=T_0 M_{x_M,s}=(\cO_E^\times U^m)\times\cO_F^\times .
\]
Since $E/F$ is unramified, $\Kref=Z(M)A$. Thus
$\xi=\kappa|_A$ is irreducible.
The depth-zero factor has dimension one. The only possible
Heisenberg space is at $s$, with dimension over $\bk$ given by
the difference of the graded Lie algebra dimensions in
\cite[Theorem~3.4.1]{YYsc}. Both graded pieces vanish for
nonintegral $s$. For integral $s$ they have dimensions $n^2+1$
and $n+1$ for $M$ and $T$, respectively. Taking the square root
of the order of the Heisenberg space gives $\dim\xi=1$ for odd
$r$ and $\dim\xi=q^{(n^2-n)/2}$ for even $r$.

Formula \eqref{eq:A1} and reduction modulo $\fp_F$ give
\begin{equation}\label{toral:indices}
 A_1=(\cO_E^\times U^1)\times\cO_F^\times,\qquad
 [A_1:A]=q^{(n^2-n)(m-1)},\qquad
 [D:A_1]=\frac{|\GL_n(\bk)|}{q^n-1}.
\end{equation}
Indeed $A_1=A N_M$ and $I_M=Z(M)A_1$. For the first index
divide $|U^1/U^m|$ by $|(1+\fp_E)/(1+\fp_E^m)|$. Both indices
are greater than one.

In this example we can also read off $A_1$ from the last
nontrivial class. Consider the scalar character of $M_{x_M,r}$
on the inducing copy,
\begin{equation}\label{toral:character}
 (1+\varpi^r X,1+\varpi^r z)
   \longmapsto \psi\bigl(\tr(B\bar X)\bigr).
\end{equation}
Here $X\in\Mat_n(\cO_F)$ and $z\in\cO_F$. Indeed the extension
of $\chi$ at depth $r$ uses projection to the Lie algebra of
$T$ along the root spaces. The trace pairing with $(B,0)$
vanishes on those spaces and on the torus gives the specified
field trace. Since $[N_M,M_{x_M,r}]\subseteq M_{x_M,r+}$,
the character is $N_M$-invariant. The inducing copy is
contained in the $\mu_1$-isotype, so this character occurs in
$\mu_1$ and acts on all of it by irreducibility. An element of
$A_1$ must therefore stabilize \eqref{toral:character}, hence
centralize $B$ on reduction. Indeed the trace pairing is
nondegenerate and a nonzero $\bk$-linear functional takes all
values in $\bk$. The centralizer in $\GL_n(\bk)$
is $\bk_E^\times$, since $\bk[B]=\bk_E$ acts on its regular
module. Thus the stabilizer of \eqref{toral:character} in $D$
is already $A_1$.

\subsection{The two radical factors}

Let $P$ be the upper block parabolic. Write $u_+(v)$ and
$u_-(w)$ for the matrices obtained by inserting a column $v$
and a row $w$, respectively, in the off-diagonal blocks of the
identity. Write a point of $\Pi$ by the lattice function
\[
 t\longmapsto
 \varpi^{\lceil t-a_1\rceil}\cO_E
       \oplus\varpi^{\lceil t-a_2\rceil}\cO_F
\]
and put $a=a_1-a_2$. Then $u_+(v)$ and $u_-(w)$ have depths
$b+a$ and $c-a$ if the minimum valuations of the entries of
$v$ and $w$ are $b$ and $c$, respectively. Indeed a map of
the last summand into the first shifts the filtration by
$b+a_1-a_2$, and the reverse map by $c+a_2-a_1$. Take $x$ with
$0<a<1$, $a\ne\half$. The three sets of levels
$\Z,\Z+a,\Z-a$ are disjoint. Choose $x$ off any auxiliary cuts as well,
so that $x$ belongs to a chamber $C$.

\begin{prop}\label{toral:product}
For this choice of $x$ the group of Theorem~\ref{main:B} is
\[
 \begin{aligned}
 J&=A G_{x,s},\\
 J^+&=u_+\bigl((\fp_F^{\lceil s-a\rceil})^{n\times1}\bigr),&
 J^-&=u_-\bigl((\fp_F^{\lceil s+a\rceil})^{1\times n}\bigr).
 \end{aligned}
\]
The two exponents add up to $r+1$.
\end{prop}
\begin{proof}
Write $\gamma(t)$ for the class on $G_{x,t}$ in the lifted
path, $0<t\le r$. The path ends with the trivial class on
$G_{x,r+}$. Each $\gamma(t)$ thus has a nonzero $G_{x,r+}$-fixed
vector, hence is trivial on this normal subgroup. The class
$\gamma(r)$ is the inflation of
\eqref{toral:character}, since only the diagonal blocks contribute
to the quotient at $r$. Now $G_{x,s}$ acts by inner
automorphisms on the groups at cuts $t\le s$. At cuts $t>s$
its commutators with $G_{x,t}$ lie in $G_{x,r+}$. Thus
$G_{x,s}\subset J$.

For the reverse inclusion on the upper radical, take
$u_+(v)\in N^+$ of depth $0<t=b+a<s$. Write
$v=\varpi^b v_0$ and take $w=\varpi^{r-b}w_0$ with $w_0$
an integral row primitive modulo $\fp_F$. Then $u_-(w)$ has
depth $r-t$. The commutator of two elements of $G_{x,r-t}$
lies in $G_{x,2(r-t)}\subseteq G_{x,r+}$ since $2(r-t)>r$.
Thus $\gamma(r-t)$ is a character. Its restriction to
$G_{x,r}$ is $\gamma(r)$, by occurrence
on the same path. Modulo $G_{x,r+}$ we have
\[
 u_+(v)u_-(w)u_+(v)^{-1}u_-(w)^{-1}
     \equiv 1+\diag(vw,-wv).
\]
Indeed the omitted products have at least one further factor
of positive depth. The value of the character is therefore
$\psi(\bar w_0 B\bar v_0)$. Since $B$ is invertible and
$\bar v_0\ne0$, we can choose $\bar w_0$ to make this value
different from $1$. Conjugation by $u_+(v)$ therefore changes
the value of $\gamma(r-t)$ on $u_-(w)$, so $u_+(v)\notin J$.

For a row of depth $0<c-a<s$ pair it with a column of valuation
$r-c$. The commutator in the reversed order gives
$\psi(-\bar w_0 B\bar v_0)$, and now we can vary $\bar v_0$.
This proves $J^\pm=G_{x,s}^\pm$. Since $G_{x,s}\cap M\subset A$,
Proposition~\ref{prop:descent} gives $J=A G_{x,s}$. Neither
$s-a$ nor $s+a$ is integral, and their sum is $r$. Taking the
two ceilings therefore gives sum $r+1$.
\end{proof}

For $n=2$ and $r=3$ the first index in \eqref{toral:indices}
is $q^2$. The exponents of the column and row are $(2,2)$
for $a<\half$ and $(1,3)$ for $a>\half$. The pair $(A,\xi)$
is the same on the two sides.

\needspace{32\baselineskip}
\subsection{The tame type on and off the walls}\label{toral:wall}

In \cite[\S7.2]{KY} take $G^0=M^0=T$, $G^1=G$, depths $(r,r)$,
characters $(\chi,\one)$ and the trivial representation of the
full compact fixer $T_0$. The split part of $T$ has centralizer
$M^1=M$. The torsion prime hypothesis of \cite[\S2.3]{KY}
holds since any set of roots $e_i-e_j$ spans a saturated
sublattice. Indeed, join $i$ to $j$ for each such root. By
telescoping along paths one obtains all integral vectors of
coordinate sum zero on each connected component.

Allow any $a\in\R$ on the flat. Since $G^0=M^0$, \eqref{ky:Z}
is automatic and $B_0(s)=0$. Thus \eqref{ky:H} is precisely
Kim--Yu genericity. The column and row grades at $s$ are both
$\bk^n$ if $s-a\in\Z$ and both zero otherwise, since
$(s-a)+(s+a)=r\in\Z$. Hence
\begin{equation}\label{toral:ratio}
  [J:J_0]=
  \begin{cases}
       1 &\text{if }s-a\notin\Z,\\
       q^n &\text{if }s-a\in\Z .
  \end{cases}
\end{equation}

Indeed \eqref{ky:pair} gives $J=A G_{x,s}=T_0G_{x,s}$ for every
$a$. The two exponents in Proposition~\ref{toral:product}
still apply, but on a wall both arguments of the ceilings
are integers, so their sum is $r$.
Off the indicated walls Theorem~\ref{main:C} identifies the pair
with the Kim--Yu pair, restricting to $\xi$ on $A=T_0M_{x_M,s}$.

On a wall choose $P$ upper block triangular. By \eqref{eq:ratio}
and Lemma~\ref{ky:positive}, the upper factor is unchanged and
the lower factor is cut at $s+$. Thus
\[
 J_0=
 u_-\bigl((\fp_F^{s+a+1})^{1\times n}\bigr)\,
 A\,u_+\bigl((\fp_F^{s-a})^{n\times1}\bigr).
\]
Here an integral power of $\fp_F$ can be a fractional ideal.
Indeed the lower group at depth $s$ maps onto the entire
negative summand in $E_0(x)$ with kernel the lower group at
$s+$, by reducing the row modulo $\fp_F^{s+a+1}$. In
particular its index over this kernel is $q^n$, in agreement
with \eqref{toral:ratio}. For small $\epsilon>0$ we have
\[
 \lceil s-(a+\epsilon)\rceil=s-a,\qquad
 \lceil s+(a+\epsilon)\rceil=s+a+1 .
\]
Thus $J_0$ is the group at $a+\epsilon$. Choose a velocity in
the flat increasing $a$ at unit speed and avoiding the auxiliary
walls through $x$ as in \S\ref{sec:ties}. Proposition~\ref{prop:move}
identifies the representation as well. The opposite choice
gives the pair at $a-\epsilon$. In particular, for $r$ even it is the
integral values of $a$ which require polarization, and for
$r$ odd it is the half-integral values outside $\Z$.

\chapter{Recovering the terminal cosheaf}\label{ch:reconstruction}

Theorem~\ref{main:D} describes the support of the terminal
cosheaf. We now recover its spaces and maps from the pairs
of Theorem~\ref{main:A}. As in \S\ref{sec:twelve}, even a selected
class at $x$ can occur in components which the common rule
obtains at other points. At a given point $x$
the restriction of an irreducible representation to $K_x$ may
contain many summands selected by opposition. We show that each
of them contains a type on a chamber incident to $x$. This gives
the converse to the construction on the open chambers.

Throughout this chapter $K_x=\Stab_G(x)$ for $x\in\BB(G)$, and
$N_x=G_{x,0+}$. Recall from \S\ref{sec:opposition} that an irreducible
representation of $K_x$ is \emph{selected} if one of its
$N_x$-constituents is selected.
This is then true of all its $N_x$-constituents, since they are
conjugate under $K_x$ and the opposition test is equivariant.
Thus, for every smooth $Y$,
\begin{equation}\label{rec:selected}
 \T_x^G(Y)=
 \bigoplus_{\substack{\sigma\in\Irr K_x\\ \sigma\ \mathrm{selected}}}
                  Y[\sigma].
\end{equation}
We use the same convention for Levi subgroups.

\section{A chamber incident to a given point}\label{rec:incident}

Suppose $\sigma\in\Irr K_x$ is selected. The choice of a Levi
subgroup will depend on $\sigma$. For a parabolic subgroup $Q$,
write $U_Q$ for its unipotent radical. Among the $Q$ such that
\begin{equation}\label{rec:survive}
                       \sigma^{K_x\cap U_Q}\ne0
\end{equation}
choose one with Levi factor of least algebraic dimension. We
allow $Q=G$. In particular this choice always exists. We will
use the minimality once, to verify the radical test inside the
Levi.

\begin{lem}\label{rec:choice}
There are a Levi factor $M'$ of the chosen $Q$, a point
$x'\in\BB(M')$ mapping to $x$ under a compatible embedding,
and an irreducible supercuspidal representation $\rho'$ of $M'$
with the following properties.
\begin{enumerate}[label=\textup{(\roman*)}]
\item The terminal costalk of $\rho'$ at $x'$ contains an
irreducible representation $\eta'$ of $D'=\Stab_{M'}(x')$.
\item In the flat $\Pi'$ over the reduced image of $x'$ there is a
chamber $C'\in\Ch(\Pi')$ with $x\in\ol{C'}$ such that the pure
lift $\Lambda'_{C'}$ of $\eta'$ satisfies
\[
           S'_{C'}\subseteq K_x,\qquad
           \Hom_{S'_{C'}}(\Lambda'_{C'},\sigma)\ne0 .
\]
\end{enumerate}
\end{lem}
\begin{proof}
If $Q=G$, every proper parabolic fails \eqref{rec:survive}.
Apply Lemma~\ref{lem:complete} to $\sigma$ and take $x'=x$,
$\eta'=\sigma$. The group on every chamber of $x+\avec_G$
is $K_x$ and the lift is $\sigma$ itself. Take any such chamber
whose closure contains $x$.

Suppose $Q\ne G$. Choose an apartment through $x$ and a
direction $v$ in its reduced image defining $Q$, as in the
proof of Lemma~\ref{local:retract}. The choice gives a
preliminary Levi factor and an opposite to $Q$.
Put
\[
     U'=U_Q,\qquad B=K_x\cap U',\qquad N=N_x,\qquad
     B_+=N\cap U'.
\]
We have $B=G_{x,0}\cap U'$ by \S\ref{sec:signs}. Equip the space
of $\sigma$ with an invariant Hermitian form. Take $0\ne z\in\sigma^B$
and an $N$-class $\tau$ for which
\[
                         w=p_\tau z\ne0 ,
\]
where $p_\tau$ is orthogonal projection onto the full $\tau$-isotype.
Since $p_\tau$ commutes with $N$, $w$ is $B_+$-fixed. We need
not have $w\in\sigma^B$.

\smallskip
\noindent\emph{Choosing the opposite.}
The germ of $v$ is admitted for $\tau$ at $0+$. By selection it
has an admitted opposite. The action of $B$ on all the opposites
of this germ is transitive, by \cite[\S1.2.2 and the proof of
Lemma~5.3.2]{YYsc}. Change the apartment by an element of $B$ carrying
the preliminary opposite germ to the admitted one. This keeps
$Q$ and $x$ fixed. Denote the resulting Levi factor by $M'$ and
the opposite radical by $\bar U'$. Take the preimage $x'$ of
$x$ in the corresponding enlarged apartment of $M'$, and put
\[
 D'=K_x\cap M',\qquad N'=N\cap M',\qquad B_-=N\cap\bar U' .
\]
Thus $N'=M'_{x',0+}$ and $D'=\Stab_{M'}(x')$. The class $\tau$
is pure for the factorization $N=B_-N'B_+$. Its label
$\theta=\tau^{B_+}$ is selected by Theorem~\ref{local:transfer}.

\smallskip
\noindent\emph{The first step.}
Averaging over $B_-$ is injective on the $B_+$-fixed space of
each copy of $\tau$ by Lemma~\ref{lem:pure}. Thus $e_{B_-}w\ne0$.
To average next over $B$ we use the $B$-invariance of $z$.
We obtain
\begin{equation}\label{rec:pairing}
 \langle z,e_Be_{B_-}w\rangle
     =\langle z,e_{B_-}w\rangle
     =\langle w,e_{B_-}w\rangle
     =\|e_{B_-}w\|^2>0 .
\end{equation}
Here $e_{B_-}w$ is still in the $\tau$-isotype. In particular
the initial projection to that isotype did not destroy the
nonvanishing needed for the larger group.

Write $\Pi'$ for the image of $x'+\avec_{M'}$. Move a sufficiently
small distance in $\Pi'$ from $x$ in a direction defining $Q$.
We may choose the direction so that the initial open segment belongs to an
open region $O$ of the subdivision of $\Pi'$ at level zero.
Indeed, the directions giving $Q$ form an open set in
$\avec_{M'}$, and only finitely many hyperplanes of this
subdivision meet a neighborhood of $x$. For $y$ on this initial
segment the first-step formula
\cite[(1.2.3)]{YYsc} with the radical factorizations gives
\begin{equation}\label{rec:first}
              N_y=B_-N'B,\qquad S'=N_yD'=B_-D'B\subseteq K_x .
\end{equation}
Both groups are constant on $O$.

\smallskip
\noindent\emph{The new label.}
Choose an irreducible $D'$-submodule $E$ in the $D'$-span of
$e_Be_{B_-}w$ and write $\eta'$ for its class. Both averages commute with $D'$. The vector $w$ lies in
$(\sigma[\tau])^{B_+}$, which is $\theta$-isotypic for $N'$
by Lemma~\ref{lem:pure}. Since $D'$ normalizes $N'$, the $N'$-constituents of this span belong to the
$D'$-orbit of $\theta$. Hence $\eta'$ is selected. The image of $e_Be_{B_-}$ is $D'$-stable and contains $E$.
Since the $\eta'$-projector commutes with both averages, we get
\begin{equation}\label{rec:middle}
              E\subseteq e_B e_{B_-}\sigma[\eta']
                     \subseteq \sigma^B .
\end{equation}
By Lemma~\ref{lem:pure} for the group in \eqref{rec:first},
this puts $E$ in the isotype for the pure lift of $\eta'$ to
$S'$.

It remains to prove that $\eta'$ occurs in a supercuspidal
terminal costalk. Suppose $U_0$ is the radical of a proper
parabolic of $M'$ and $E^{D'\cap U_0}\ne0$. The inverse image
of that parabolic under $Q\to M'$ has radical $U'U_0$, and
\[
                      K_x\cap(U'U_0)=B(D'\cap U_0).
\]
Indeed, if $uu_0$ fixes $x$ with $u\in U'$ and $u_0\in U_0$,
then by Lemma~\ref{local:retract}
\[
                  x'=q_Q(uu_0x)=u_0q_Q(x)=u_0x'.
\]
Hence $u_0\in D'$ and $u\in B$. The reverse inclusion is
immediate. By \eqref{rec:middle} any nonzero vector of
$E^{D'\cap U_0}$ is fixed also by $B$. Thus the inverse image
parabolic satisfies \eqref{rec:survive} with a Levi of strictly
smaller dimension, contrary to the choice of $Q$. Now apply
Lemma~\ref{lem:complete} to $\eta'$ in $M'$ to obtain $\rho'$.
Refine $O$ at the levels needed for $\rho'$.
By local finiteness there is a chamber $C'$ in $O$ with
$x\in\ol{C'}$. Its group is $S'$ by \eqref{rec:first}, and its
pure lift of $\eta'$ is unchanged. This gives \textup{(ii)}.
\end{proof}

\section{The block of a selected summand}\label{rec:block}

A compact pair is \emph{typical} for a block if every irreducible
representation containing the pair belongs to the block. We
will distinguish this property from the assertion that the pair
is a type, which also requires occurrence in every irreducible
of the block.

\begin{prop}\label{rec:typical}
For each selected $\sigma\in\Irr K_x$ there is exactly one
inertial class $\s(\sigma)$ for which $(K_x,\sigma)$ is typical.
In fact $\cind_{K_x}^G\sigma$ is a nonzero direct summand of a
compact projective generator of that block. For any choice in
Lemma~\ref{rec:choice} one has $\s(\sigma)=[M',\rho']_G$.
\end{prop}
\begin{proof}
Since $S'_{C'}\subseteq K_x$ is open, compact reciprocity and
semisimplicity give
\[
 \sigma\ \mid\ \Ind_{S'_{C'}}^{K_x}\Lambda'_{C'},\qquad
 \cind_{K_x}^G\sigma\ \mid\ \cind_{S'_{C'}}^G\Lambda'_{C'} ,
\]
where $\mid$ denotes a direct summand. To apply the construction
of Chapter~\ref{ch:levi}, realize $\eta'$ on a $D'$-subspace
$E'$ of the canonical space of $\rho'$. The path projectors
preserve $E'$ since they are formed in subgroups of $D'$.
Choose a path with nonzero summand in $E'$ and, in this summand,
an irreducible subspace for the path stabilizer in $D'$.
Its $D'$-span is all of $E'$. Thus Lemma~\ref{lem:input}
recovers precisely $\eta'$. By Proposition~\ref{prop:descent}
and Corollary~\ref{cor:generator}, $\cind_{S'_{C'}}^G\Lambda'_{C'}$
is a projective generator of $[M',\rho']_G$. It is compact
since $\Hom_{S'_{C'}}(\Lambda'_{C'},-)$ commutes with direct sums.

The summand $\cind_{K_x}^G\sigma$ is generated by the copy of
$\sigma$ supported on $K_x$. It has a simple quotient, and every
irreducible containing $\sigma$ is such a quotient. All these
quotients belong to the indicated block. This proves both
uniqueness and independence of the choices.
\end{proof}

\begin{ex}\label{rec:vertex}
At the standard vertex in the reduced building of $\GL_2(F)$
take any enlarged lift $x$. Then $K_x=\GL_2(\cO_F)$ and
$\sigma=\one$ is selected. Since it occurs in the trivial
representation of $G$, its block is $[T,\one]_G$ for the diagonal
torus $T$. It is not a type. Indeed the space of locally constant
functions on $\mathbf P^1(F)$ is the unnormalized induction of
$\one$ from the upper triangular subgroup. All its irreducible
subquotients belong to $[T,\one]_G$, since the normalizing twist
is unramified. The $K_x$-invariants are the constants by
transitivity. The quotient by the constants is nonzero and has
no $K_x$-invariants by compact exactness. Any simple quotient of
a nonzero cyclic submodule of this quotient gives the required
irreducible.
\end{ex}

\section{Reconstruction from the types}\label{rec:proof}

Fix again $\s=[M,\rho]_G$, the compact constituent $\eta$ at
$x_M$ and the flat $\Pi=\iota(x_M+\avec_M)$. Write $Y_\s$
for the Bernstein summand of $Y$ in this block. We use the
chambers of Lemma~\ref{lem:subdivision}. Incidences with their
closures are taken on a common subdivision of $\BB(G)$.

\begin{thm}\label{rec:sum}
For every smooth $Y$ and every $x\in\BB(G)$ one has
\begin{equation}\label{rec:formula}
 \T^G_x(Y_\s)=
 \sum_{\substack{C\in\Ch(\Pi),\ g\in G\\x\in g\ol C}}
                 Y(g)Y[\lambda_C]
   =
 \sum_{\substack{C\in\Ch(\Pi),\ g\in G\\x\in g\ol C}}
                 Y(g)Y[\Lambda_C].
\end{equation}
The sums are taken inside $Y$. They give equal equivariant
cosheaves, with the inclusions as maps to faces.
\end{thm}
\begin{proof}
We prove Theorem~\ref{main:E} in this form. In the induction
isomorphism of Proposition~\ref{prop:descent}, restriction to
the inducing copy gives an isomorphism
\[
 \Hom_{S_C}(\Lambda_C,Y)\ \iso\ \Hom_{J_C}(\lambda_C,Y).
\]
Thus $Y[\lambda_C]\subseteq Y[\Lambda_C]$, and its
$S_C$-translates span $Y[\Lambda_C]$. Each $s\in S_C$ fixes
$\ol C$ pointwise. Consequently the incidence $x\in g\ol C$
allows the replacement of $g$ by $gs$, proving the equality
of the two sums. Denote their common value by $V_x$.

For $y\in C$, all $N_y$-constituents of $\Lambda_C$ are
selected. Indeed by Lemma~\ref{lem:pureN} they are pure lifts
of the constituents of $\eta|_{N_y\cap M}$. These are selected
in $M$ since $\eta$ lies in the terminal costalk of $\rho$,
so Theorem~\ref{local:transfer} applies. Further,
$Y[\Lambda_C]$ lies in $Y_\s$ since its copies are the
restrictions of maps from the corresponding block generator.
We conclude that
\[
                    Y[\Lambda_C]\subseteq\T_y^G(Y_\s).
\]
By the incidence inclusions of Proposition~\ref{local:extension}
this holds also on $\ol C$. Translating proves $V_x\subseteq
\T_x^G(Y_\s)$.

Conversely, take any irreducible $K_x$-summand $\sigma$ in
$\T_x^G(Y_\s)$. Its compact induction maps nontrivially to
$Y_\s$. By Proposition~\ref{rec:typical} the data produced by
Lemma~\ref{rec:choice} satisfy $[M',\rho']_G=\s$.

We explain why the incident type of that lemma can be used in
the sum defining $V_x$. Conjugate the Levi and remove an
unramified twist so as to compare the two constructions in $M$
for $\rho$. The twist does not change any compact restriction.
By \cite[Theorems~1.1.1 and 1.1.2]{YYsc} the canonical reduced
points lie in one $M$-orbit. After this untwisting and matching
of points, the two canonical spaces are isomorphic under the
reduced point stabilizer. The compact constituents in this representation
form a single orbit under that stabilizer by
\cite[\S1.7.4]{YYsc}. A further element of the stabilizer therefore
matches $\eta$ with the chosen $\eta'$. It may translate an
enlarged point along its flat, which preserves the flat and its
compact fixer.

It follows that a single $g\in G$ carries $(M,\Pi,D,\eta)$ to
$(M',\Pi',D',\eta')$, up to isomorphism on the last entry.
Here we use that a change of compatible embedding translates
the apartment map by a vector in the central space of the Levi.
The groups and pure lifts are constant on each open chamber.
If we have used different subdivisions of the matched flat,
choose in a common refinement a full-dimensional open cell
inside $C'$ with $x$ in its closure. Such cells exist by local
finiteness. It lies in some $gC$ with $C\in\Ch(\Pi)$, and the
two pure pairs coincide there by uniqueness. Thus
$x\in g\ol C$ and $\sigma$ contains a nonzero subspace of
$Y(g)Y[\Lambda_C]$. The space $V_x$ is $K_x$-stable by its
definition. It therefore contains $\sigma$. Now use
\eqref{rec:selected}.

Finally, for every translate of a closed chamber, a cell
contained in it has all its faces in it. Each summand at that
cell maps by inclusion to the space at every face. Translation
acts by $Y(g)$, and the equality is natural in $Y$.
\end{proof}

In particular the sum in \eqref{rec:formula} is independent of
the choices of compact constituent and path for the inertial
class. The independence here is that of an actual subspace of
$Y$. It does not require comparing individual types for distinct
choices.

Recall that a subcomplex is \emph{pure of dimension $d$} if
each of its cells is a face of a $d$-cell in it. We call these
$d$-cells its top cells.

\begin{cor}\label{rec:top}
Let $\pi$ be irreducible in the block of $\s$. The support of
$\T^G(\pi)$ is pure of dimension $d_M$. On the subdivision
without inversions, if $x$ belongs to an open top cell of this
support, each irreducible $K_x$-constituent of $\T_x^G(\pi)$
gives an $\s$-type.
\end{cor}
\begin{proof}
Every $\Lambda_C$ occurs in $\pi$ by Theorem~\ref{main:B} and
the induction identity. Hence the support is the union of the
$g\ol C$ by \eqref{rec:formula}, proving purity. A closed
chamber contributing at $x$ contains the entire open cell of
$x$. Since that cell has dimension $d_M$, it lies in the
relative interior of the closed chamber.

After conjugation take $x\in C$. We have $S_C\subseteq K_x$.
Conversely $K_x$ fixes the open cell of $x$ pointwise, since
there are no inversions. This cell is open in $\Pi$ by equality
of dimensions. Thus $K_x$ fixes every germ of $\Pi$ at $x$,
giving $K_x=N_xD=S_C$ by Lemma~\ref{lem:germs} when $M\ne G$,
and directly when $M=G$. Apply this equality to each contributing
chamber. In the \emph{last} sum of \eqref{rec:formula},
$\pi(g)\pi[\Lambda_C]$ is therefore the full isotypic space for
$\,{}^g\Lambda_C$ on $K_x=gS_Cg^{-1}$. This representation is an
$\s$-type by Proposition~\ref{prop:detect}. The assertion follows
by semisimplicity. No stability under $K_x$ is needed for the
individual spaces $\pi(g)\pi[\lambda_C]$ in the first sum.
\end{proof}

\section{The two augmentations}\label{rec:two}

We give a cosheaf description of the relation between a single
generator and \eqref{rec:formula}. Fix $C\in\Ch(\Pi)$ and take
$(H,V)$ to be either $(J_C,\lambda_C)$ or $(S_C,\Lambda_C)$,
writing $V$ also for the space of the representation. For
$gH\in G/H$ let $[g,V]$ be the fiber of the associated
equivariant cosheaf on the discrete set $G/H$. Its elements
are written $[g,w]$, with $[gh,w]=[g,V(h)w]$. At a cell $a$
of $\BB(G)$ put
\[
    \cP_C(H,V)_a=
       \bigoplus_{\substack{gH\in G/H\\a\subseteq g\ol C}}
                          [g,V].
\]
Keep each summand with its label on passing to a face. This
construction is well defined since $H$ fixes $\ol C$ pointwise.
It is smooth, since each vector has only finitely many entries,
each with an open stabilizer. For cellular chains we use the
orientation lines and boundary convention of
\S\ref{resol:cellular}.

\begin{prop}\label{rec:labeled}
The two choices of $(H,V)$ give isomorphic equivariant cosheaves.
Their cellular homology with finite supports is $\cind_H^G V$ in
degree zero and vanishes in positive degrees. For every smooth $Y$
there is a natural epimorphism of cosheaves
\begin{equation}\label{rec:evaluate}
 \bigoplus_{C\in\Ch(\Pi)}
    \cP_C(J_C,\lambda_C)\otimes_\C\Hom_{J_C}(\lambda_C,Y)
           \longrightarrow \T^G(Y_\s),
 \qquad [g,w]\otimes f\longmapsto Y(g)f(w).
\end{equation}
\end{prop}
\begin{proof}
All the cosets over $gS_C$ have the same closed chamber.
Adding their fibers with their labels gives the fiber of the
induced representation. Proposition~\ref{prop:descent} identifies
this with $[g,\Lambda_C]$, compatibly with the face maps.
The chain complex is the direct sum over $gH$ of the ordinary
cellular complexes of the convex polytopes $g\ol C$ with
constant coefficients $[g,V]$. Addition in each label gives
the asserted homology, since the sum of the labeled fibers is
the usual compact induction. In \eqref{rec:evaluate} $G$ acts
trivially on the multiplicity spaces. Intertwining makes the map
well defined. Surjectivity is \eqref{rec:formula}.
\end{proof}

In the source of \eqref{rec:evaluate} equal vectors carrying
different labels remain distinct. In the target, all relations
among their images in $Y$ have been imposed at each cell.
The homology calculation for the source therefore leaves open
the exactness of the augmented complex for the target.
We prove this in Chapter~\ref{ch:resolution}. First we return
to Jacquet projection.

\section{Jacquet restriction in stages}\label{rec:stages}

The proof of Lemma~\ref{local:lift} used two properties of a
finite-dimensional isotype. It is stable under the split center
of $M$, and its lifts can be chosen with a common open stabilizer.
In an infinite-dimensional isotype the span of finitely many
vectors need not have the first property. We use the chamber
types to find generating subspaces with both properties, taking
the common stabilizer only in the opposite radical $\bar U$.

The lifting assertion below is a form of Bernstein's generalized
Jacquet lemma \cite[VI.9.1]{Ren}. We give a proof from the covers
and explain the equivalence afterwards. The proof of the cover
theorem used only the finite-dimensional case of
Lemma~\ref{local:lift}.

\begin{prop}\label{rec:all}
Let $P=MU$ with opposite $\bar P=M\bar U$. Let $j$ be the composite
of $j_P:Y\to r_P^G Y$ with any quotient $r_P^G Y\twoheadrightarrow W'$,
where $Y$ is smooth. For every compact subgroup $C$ of $\bar U$,
\[
                         j(Y^C)=W'.
\]
Consequently \eqref{local:isotype} holds without the finiteness
assumption, and
\[
                   j(\T_x^G(Y))=\T^M_{q_P(x)}(W')
                   \qquad(x\in\BB(G)).
\]
In particular \eqref{local:quotient} holds without the
admissibility hypothesis.
\end{prop}
\begin{proof}
Fix a Bernstein component $[L,\rho]_M$ of $M$. Choose a compact
constituent $\eta_L$ of the canonical inducing space of $\rho$
as in Lemma~\ref{lem:input}, and write $D_L$ for the compact
fixer in $L$ on which it acts. Identify $\BB(M)$ with its image
in $\BB(G)$. Use the composite embedding for $\BB(L)$ in
$\BB(G)$. The flat above the canonical point of $\rho$ is then
the same for both constructions. Choose $y$ on this flat in a
chamber for each construction. Such points exist by local
finiteness of the two arrangements on the flat. Put
\[
     S_{G,L}=N_y^G D_L,\qquad S_{M,L}=N_y^M D_L,
\]
and let $\Lambda_G,\Lambda_M$ be the respective pure lifts of
$\eta_L$.

\smallskip
\noindent\emph{Comparing the two lifts.}
Choose a parabolic $R=LV$ of $M$ and put $Q=RU$.
Let $\bar R=L\bar V$ be the opposite of $R$ relative to $L$. Then
\[
          S_{G,L}=(N_y^G\cap\bar U)\, S_{M,L}\, (N_y^G\cap U),
          \qquad \Lambda_G^{N_y^G\cap U}\simeq\Lambda_M .
\]
For the first equality use \eqref{eq:products} and the fact that
$D_L$ fixes $y$ and lies in $M$. The reverse product holds as well.
For the isomorphism note that
\[
 N_y^G\cap VU=(N_y^M\cap V)(N_y^G\cap U),
 \qquad
 N_y^G\cap\bar V\bar U=(N_y^M\cap\bar V)(N_y^G\cap\bar U)
\]
by the same factorization. Thus the fixed spaces of $\Lambda_G$
under $N_y^G\cap U$ and $N_y^G\cap\bar U$ are both nonzero.
They afford the same irreducible representation of $S_{M,L}$
by \cite[Lemma~1.3.1]{YYsc}, the deep filtration subgroups again
giving factorized normal neighborhoods. Its fixed spaces
under $N_y^M\cap V$ and $N_y^M\cap\bar V$ both afford $\eta_L$,
as is seen by using the first realization for $V$ and the
second for $\bar V$. Lemma~\ref{lem:pure} in $M$ identifies
this representation with $\Lambda_M$.

Choose an $S_{M,L}$-isomorphism $i:\Lambda_M\to\Lambda_G^{N_y^G\cap U}$.
Since $\delta_P$ is trivial on $S_{M,L}$, we get a map
\[
       \Hom_{S_{G,L}}(\Lambda_G,Y)\longrightarrow
           \Hom_{S_{M,L}}(\Lambda_M,r_P^G Y),\qquad f\longmapsto j_P f i .
\]
In \eqref{eq:neutral} choose $c_R:\eta_L\xto\Lambda_M^{N_y^M\cap V}$
and put $c_Q=i c_R$. The first radical identity above identifies
its image with $\Lambda_G^{N_y^G\cap VU}$. Under
$r_R^M r_P^G Y\simeq r_Q^G Y$ we have $j_R j_P=j_Q$ on vectors,
since taking coinvariants in stages gives the $VU$-coinvariants
and $\delta_Q|_L=\delta_R\,\delta_P|_L$
\cite[Proposition~2.3(c)]{BZ}. Consequently
\[
              b_R(r_P^G Y)(j_P f i)=j_Q f c_Q=b_Q(Y)(f).
\]
Both $b_R$ and $b_Q$ are isomorphisms by Theorem~\ref{thm:all},
applied twice with the same supercuspidal data in $L$. Hence
$f\mapsto j_P f i$ is an isomorphism.

By compact exactness we can project further onto
$\Hom_{S_{M,L}}(\Lambda_M,W')$. Put $C_0=N_y^G\cap\bar U$.
We claim that
\[
                         W'[\Lambda_M]\subseteq j(Y^{C_0}).
\]
Indeed, evaluation expresses the left side as the sum of
the images $j f i(\Lambda_M)$. The space $i(\Lambda_M)$ is
fixed by the forward radical factor. To obtain lifts fixed by
the opposite factor use \cite[Lemma~1.3.1]{YYsc} and $U$-invariance
of $j$, which give
\[
 j f i(\Lambda_M)
     =j f\bigl(e_{N_y^G\cap U}\Lambda_G^{C_0}\bigr)
     =j f(\Lambda_G^{C_0})\subseteq j(Y^{C_0}).
\]

\smallskip
\noindent\emph{Prescribing the stabilizer.}
The spaces $W'(m)W'[\Lambda_M]$, $m\in M$, span the summand of
$W'$ in our component by Corollary~\ref{cor:generator} in $M$.
Each is stable under $A_M$ and lies in $j(Y^{m C_0m^{-1}})$.
For a vector $w$ in one such space choose $z\in A_M$ such that
$z^{-1}Cz\subseteq m C_0m^{-1}$. This is possible by contraction
as in \S\ref{sec:unit}, since $C_0$ is open in $\bar U$.
Lift $\delta_P(z)^{-1/2}W'(z^{-1})w$ to a vector $v$ fixed by
$m C_0m^{-1}$. Then $Y(z)v$ is fixed by $C$ and maps to $w$.
Summing over $m$ and over the components proves $j(Y^C)=W'$.

In the notation of Lemma~\ref{local:lift} take $C=Q^-$.
Since $B$ normalizes $Q^-$ and $j$ is $B$-equivariant, projection
to the $\beta$-isotype gives $j(e_{Q^-}Y[\beta])=W'[\beta]$.
Now $j e_{Q^+}=j$ and \eqref{eq:two} give \eqref{local:isotype}.
The proof of Theorem~\ref{local:image} applies with this
stronger assertion.
\end{proof}

\smallskip
\noindent\emph{Comparison with the generalized Jacquet lemma.}
For a compact open subgroup $K$ with Iwahori decomposition
$K=(K\cap U)(K\cap M)(K\cap\bar U)$ the usual statement is
\[
                 j_P(Y^K)=(r_P^G Y)^{K\cap M}.
\]
Indeed, by Proposition~\ref{rec:all} a vector on the right has
a $(K\cap\bar U)$-fixed lift. Average the lift over $K\cap P$.
The image is unchanged, and this average equals the $K$-average
since $K\cap P$ acts transitively on $K/(K\cap\bar U)$.

Conversely, given $w\in r_P^G Y$, take $K=G_{y,t}$ at a
point $y$ of the embedded Levi building, with $t>0$ so large
that $K\cap M$ fixes $w$. For $z\in A_M$ as in \S\ref{sec:unit},
the groups $K_n=z^nKz^{-n}$ have the same intersection with
$M$ and still have Iwahori decompositions. For large $n$ we have
$C\subseteq K_n\cap\bar U$, by contraction of $C$ under $z^{-1}$.
The displayed equality for $K_n$ gives a $C$-fixed lift of $w$.
Composition with any quotient gives the first assertion of
Proposition~\ref{rec:all}.

\chapter{A resolution of the block}\label{ch:resolution}

Let $\s=[M,\rho]_G$. We shall resolve $Y_\s$ by the chains
of the cosheaf recovered in Theorem~\ref{main:E}. This is a
resolution by projectives in the block. Its length is bounded
by the dimension $d_M$ of the flat $\Pi$. If a central character
is fixed, we can work on the reduced building and save $d_G$
degrees. Both bounds are attained on every irreducible of
the block.

For resolutions by coefficient systems on the building see
Schneider and Stuhler \cite[Corollary~II.3.2]{SS}. For the method of
consistent systems of idempotents see Meyer and Solleveld
\cite[Definition~2.1 and Theorem~2.4]{MS}. Here the natural
idempotents are given at all points and satisfy the segment
identity of \cite[(1.4.1)]{YYsc}. We give a proof of the required
homology assertion directly from this identity and the relations
on faces. This allows us to use the apartment subdivisions
already needed for the types.

\section{The projectors in a block}\label{resol:projectors}

For $x\in\BB(G)$ let $\cS_x^\s$ be the set of selected classes
$\sigma\in\Irr K_x$ with $\s(\sigma)=\s$ in the notation of
Proposition~\ref{rec:typical}. This set is finite. Indeed,
$\sigma$ occurs in an irreducible $\pi$ of the block and
$\pi[\sigma]\subseteq\T_x^G(\pi)$. The latter is contained in
$\pi^{G_{x,r+}}$ by \cite[Theorem~1.1.1]{YYsc}, where $r=\depth\pi$.
We have $r=\depth\rho$ by Corollary~\ref{cor:depth} applied to
a Jacquet quotient of $\pi$ which is an unramified twist of $\rho$.
As $G_{x,r+}$ is normal in $K_x$, it follows that
$\sigma$ factors through the finite group $K_x/G_{x,r+}$.

Fix a Haar measure on $G$. Write $\cH(G)$ for the convolution
algebra of locally constant compactly supported complex functions
on $G$. Define
\begin{equation}\label{resol:compact}
 p_x^\s=\sum_{\sigma\in\cS_x^\s}p_{K_x,\sigma}\in\cH(G),\qquad
 p_{K_x,\sigma}(h)=
    \frac{\dim\sigma}{\vol(K_x)}\tr\sigma(h^{-1})\quad(h\in K_x),
\end{equation}
extending each term by zero. We use the same notation for the
operator on a smooth representation. For every $Y$ we have
\begin{equation}\label{resol:images}
            p_x^\s Y=\T_x^G(Y_\s)
                      =\bigoplus_{\sigma\in\cS_x^\s}Y[\sigma].
\end{equation}
In fact every map from $\cind_{K_x}^G\sigma$ to $Y$ takes
values in $Y_{\s(\sigma)}$ by Proposition~\ref{rec:typical}.
Apply this and compact reciprocity to \eqref{rec:selected}.

\begin{lem}\label{resol:relations}
The idempotents $p_x^\s$ are constant on the open cells of
Lemma~\ref{lem:subdivision} before barycentric subdivision.
Writing $p_a^\s$ for the value on a cell $a$, we have in $\cH(G)$
\begin{equation}\label{resol:segment}
 \begin{aligned}
     p_a^\s p_b^\s=p_b^\s p_a^\s&=p_b^\s &&(a\le b),\\
          p_z^\s p_y^\s p_x^\s&=p_z^\s p_x^\s
                            &&(y\in[x,z]).
 \end{aligned}
\end{equation}
\end{lem}
\begin{proof}
On an irreducible outside the block all operators vanish. On
an irreducible in the block the terminal projector acts by zero
or one on each full $K_x$-isotype by \cite[Lemma~1.4.2]{YYsc}.
Its image agrees with \eqref{resol:images}, so it is precisely
$p_x^\s$. The assertions on such a module are therefore the
cell constancy and the identities of \cite[(1.4.1) and (1.4.3)]{YYsc}.
Projection to the reduced building takes a segment to a segment
or a point, and the subdivision refines the pullback of the one
used there.

To deduce the identities in the algebra we need separation by
the smooth irreducibles. We include the argument, since an
operator which vanishes on every simple subquotient of a module
need not vanish on the module.

Given $0\ne f\in\cH(G)$, take a compact open $B$ such
that $f=e_B*f*e_B$, with $e_B$ the normalized characteristic
function. Left convolution by $f$ gives a bounded operator $T$
on $L^2(G)$ with $Te_B=f$. Indeed $\|T\|\le\|f\|_1$ since
left translations are unitary. Put $c=\|T\|^2>0$ and
$h=f^*\ast f-c e_B$, where $f^*(g)=\overline{f(g^{-1})}$.
Here we use unimodularity. Since $T$ factors through left
averaging by $B$, there are left $B$-invariant unit vectors
$u_n$ with $\|Tu_n\|^2\to c$. Then
\[
       \|h*u_n\|^2=\|(T^*T-c)u_n\|^2
                \le 2c(c-\|Tu_n\|^2)\longrightarrow 0 .
\]
If $e_B=g*h$ with $g\in\cH(G)$, then $u_n=e_B*u_n=g*(h*u_n)$
would tend to zero by boundedness of convolution by $g$.
Thus $e_B\notin\cH(G)*h$. Since $e_B*h=h=h*e_B$, we obtain a
nonzero smooth $G$-module
\[
                 (\cH(G)*e_B)/(\cH(G)*h)
\]
under left translation. It is generated by the class of $e_B$,
as every element of $\cH(G)*e_B$ is a finite linear combination
of translates of $e_B$. In a simple quotient that class survives
and $f^*\ast f$ acts on it by $c$. In particular $f$ acts
nontrivially. This proves separation and hence the lemma.
\end{proof}

\section{A cellular lemma}\label{resol:cellular}

For a cell $a$ of dimension $k$, put
$\orline(a)=H_k(\ol a,\ol a\setminus a;\C)$, its complex
orientation line. We take cellular chains with finite support.
On choosing orientations, the boundary from a cell to any of
its facets is the face map times the incidence number $[a:b]$.
At a vertex use its canonical generator.

\begin{lem}\label{resol:chain}
Let $X$ be a locally finite Euclidean building, possibly with a
Euclidean factor, with a subdivision of its facets into bounded
polytopes given in each apartment by a locally finite arrangement
of affine hyperplanes. Let
$p_x$ be idempotents on a vector space $V$, constant on open
cells, satisfying \eqref{resol:segment} without the superscript.
Give $V_a=p_aV$ the face maps by inclusion. The cellular complex
of these spaces, augmented by addition into $\sum_a V_a$, is exact.
\end{lem}
\begin{proof}
Fix a finite subcomplex $S$. We will fill cycles supported on $S$
by chains in $X$. First we express the identity on every $V_a$
for $a\in S$ by one finite linear combination of the $p_b$.
This gives a way to replace a coefficient at any vertex of $S$
by a zero-chain depending only on the coefficient. We then
construct a homotopy realizing this replacement in degree zero
and contracting the positive degrees.

\smallskip
\noindent\emph{The first cell of a segment.}
For cells $a,b$, take $x\in a$ and $y\in b$. Denote by
$\delta_a(b)$ the open cell containing $(1-t)y+tx$ for all
sufficiently small $t>0$, computed in a common apartment.
Local finiteness gives such a cell. For each defining hyperplane,
take the sign of an affine equation for it, with zero denoting
incidence. The sign of $\delta_a(b)$ is that of $b$ if this is
nonzero, and otherwise that of $a$. Thus it is independent of
$x,y$ in the apartment. Every apartment through $x,y$ contains
both cells since the subdivision refines the building facets.
Independence of the apartment now follows from uniqueness of
the segment. We obtain
\begin{equation}\label{resol:delta}
 b\le\delta_a(b),\qquad
 \delta_a(a')=a,\qquad \delta_a\delta_{a'}=\delta_a
                  \quad(a'\le a).
\end{equation}
For the composition take an apartment containing $a,b$, hence
also $a'$, and use that every nonzero sign of $a'$ is a sign
of $a$. If $v\in V_a$ and $t=\delta_a(b)$, we have
\begin{equation}\label{resol:evaluate}
                 p_bv=p_tv .
\end{equation}
Indeed $p_bp_tp_a=p_bp_a$ by the segment relation and $p_bp_t=p_t$
by the face relation.

\smallskip
\noindent\emph{Weights independent of the starting cell.}
Take a closed metric ball $B$ containing $S$ in its interior.
It is compact since a locally finite Euclidean building is a
complete locally compact length space. Define integers $m_b$ by increasing dimension, imposing
\begin{equation}\label{resol:ball}
     \sum_{b\le t}m_b=\one_{\{\ol t\cap B\ne\varnothing\}}
                              \qquad\text{for every cell }t .
\end{equation}
They vanish if $\ol b$ misses $B$. Hence they have finite
support, by compactness of the ball and local finiteness.
The recursion is on the face poset of the whole subdivision,
so $b$ can lie outside $S$. The property we need is
\begin{equation}\label{resol:fibers}
          \sum_{b:\ \delta_a(b)=t}m_b=\one_{\{t=a\}}
                             \qquad(a\in S).
\end{equation}

Indeed, for $v\in V_a$, \eqref{resol:evaluate} and
\eqref{resol:fibers} will give
\[
       \sum_b m_b p_b v
          =\sum_t\biggl(\sum_{\delta_a(b)=t}m_b\biggr)p_t v
          =p_a v=v .
\]
For the homotopy we need cancellation separately for each $t$.
For example, on a subdivided line, give weight $1$ to every
vertex in the interior of $B$ and consider a closed edge in
that interior. Its two vertices have total weight $2$, so
\eqref{resol:ball} gives the edge weight $-1$. For $a$ to the
left of the edge, the edge and its right endpoint give the same
first cell towards $a$. Their weights cancel in \eqref{resol:fibers}.
In higher dimensions the faces to be removed are detected by
visibility.

To prove \eqref{resol:fibers}, observe that a term on the left
requires $b\le t$ and $\delta_a(t)=t$ by \eqref{resol:delta}.
If either $\delta_a(t)\ne t$ or $\ol t$ misses $B$, both
sides vanish, since $\delta_a(a)=a$ and $a\subset B$.
We may therefore suppose $\delta_a(t)=t$ and $\ol t$ meets $B$.
In an apartment for
$a,t$ fix $x\in a$. The sign rule puts $x$ in the affine
span of $t$. In this span let $F_1,\ldots,F_l$ be the closed
facets of $\ol t$ for which $x$ lies on the supporting hyperplane
or on the exterior side. For $b\le t$, moving from $b$ towards
$x$ enters $t$ precisely when $b$ is contained in none of
$F_1,\ldots,F_l$. Indeed, all the facet inequalities that are
equalities at $b$ must become strict. If $x\in t$ we have
$a=t$ and $l=0$, which gives \eqref{resol:fibers} by
\eqref{resol:ball}.

Suppose $x\notin t$. We show that the sum of $m_b$ over the
cells in $\bigcup_i F_i$ is one. For $z\in t$ put
$x'=x+\epsilon(x-z)$ with $\epsilon>0$ sufficiently small.
Since $x$ is interior to $B$, we have $x'\in B$. A facet
inequality that is an equality at $x$ fails strictly at $x'$,
and the strict inequalities at $x$ retain their signs.
The facets $F_i$ are then exactly those strictly visible from
$x'$, meaning that $x'$ lies strictly on their exterior side.
In particular $x'\notin\ol t$. For every $b\le t$ with
$\ol b\cap B\ne\varnothing$ choose one point of this intersection.
Let $L$ be the convex hull of these points and $x'$ in the
apartment. Since the intersection of the ball with this apartment
is convex, $L\subseteq B$, and the same closed faces of $\ol t$ meet $L$ as meet $B$.

Write $F_I=\bigcap_{i\in I}F_i$ for nonempty
$I\subseteq\{1,\ldots,l\}$. By inclusion-exclusion and
\eqref{resol:ball},
\[
 \sum_{b\subseteq\bigcup_i F_i}m_b
   =\sum_{\varnothing\ne I\subseteq\{1,\ldots,l\}}
          (-1)^{|I|+1}\one_{\{F_I\cap L\ne\varnothing\}}
   =\chi\Bigl(L\cap\bigcup_i F_i\Bigr).
\]
Indeed each nonempty $F_I$ is a closed face, and its intersection
with $L$ is empty or a compact convex polytope. The last
equality is inclusion-exclusion for the Euler characteristic.
To compute it, consider the rays from $x'$ meeting $L\cap\ol t$. Their first points of
contact with this polytope form exactly $L\cap\bigcup_i F_i$.
The segment up to a contact point lies in $L$, so the first
contact with $\ol t$ must occur on a visible facet. Conversely
every point of $L$ on such a facet is the first contact on
its ray. Projection along the rays to a hyperplane strictly
separating $x'$ from $L\cap\ol t$ is therefore a continuous
bijection from the displayed compact set onto a nonempty convex
section of the cone from $x'$ over $L\cap\ol t$. It is a
homeomorphism, and the Euler characteristic is one. Subtracting
this sum from \eqref{resol:ball} proves \eqref{resol:fibers}.

\smallskip
\noindent\emph{Filling with a fixed coefficient.}
To keep the coefficients in the right spaces during the filling,
form for every $a$ the auxiliary chain complex
\[
 R_\bullet(a)=
        \bigoplus_{t:\,\delta_a(t)=t} C_\bullet(\ol t;\C).
\]
A face shared by two closed cells occurs separately in their
two summands. This distinction allows us to fill a cycle in
$\ol t$ using just the coefficient $p_tv$, which lies in all
the required face spaces. Write $[t;\xi]$ for a chain $\xi$ in the summand
indexed by $t$.
For $a'\le a$ define $u_{aa'}:R_\bullet(a')\to R_\bullet(a)$ by
\[
                 [t;\xi]\longmapsto[\delta_a(t);\xi].
\]
Use the inclusion of closed cells on the right. These chain
maps compose by \eqref{resol:delta}. For $v\in V_a$ we can
evaluate a chain in $R_\bullet(a)$ by giving every cell of
$\xi$ the coefficient $p_tv$ in the summand $[t;\xi]$.
This is a chain map into the coefficient complex, since $V_t$
is contained in the costalk at each of its faces. For $a'\le a$
and $v\in V_a\subseteq V_{a'}$, evaluation at $a'$ is evaluation
at $a$ after $u_{aa'}$, by \eqref{resol:evaluate}.

Choose a vertex $q_b$ of $\ol b$ for every $b$ with $m_b\ne0$.
In the sums below we omit $b$ with $m_b=0$. For a vertex
$a\in S$ choose $H_a\in R_1(a)$ satisfying
\[
         \partial H_a=[a;a]-\sum_b m_b[\delta_a(b);q_b].
\]
Such a chain exists. Each $q_b$ belongs to $\ol{\delta_a(b)}$,
and \eqref{resol:fibers} gives augmentation zero in each
summand, whose underlying polytope is connected. For an oriented
$k$-cell $a\in S$, $k>0$, choose inductively $H_a\in R_{k+1}(a)$
with
\begin{equation}\label{resol:fill}
      \partial H_a=[a;a]-
        \sum_{a'\prec a}[a:a']\,u_{aa'}H_{a'} ,
\end{equation}
where $\prec$ denotes a facet. To see that the right side is
a cycle, take its boundary. The facet terms cancel by
$\delta_a(a')=a$. For $k>1$ the remaining terms cancel by
composition of the $u$'s and the cellular boundary identity.
For $k=1$ the two sums involving the $m_b$ agree by
$\delta_a\delta_{a'}=\delta_a$ and have opposite signs.
Each summand of $R_\bullet(a)$ has zero positive homology by
convexity. Only finitely many summands occur on the right, so
we can take the fillings in their direct sum.

On a generator at $a$ with coefficient $v$, evaluate $H_a$
at $v$. By the compatibility of evaluation and
\eqref{resol:fill}, this gives a chain homotopy from the
inclusion of the complex on $S$ into the one on $X$ to the map
which is zero in positive degrees and is addition followed by
\[
                       w\longmapsto
                 \sum_b m_b\, (p_bw)\otimes q_b
\]
in degree zero. Here $p_bw\in V_b\subseteq V_{q_b}$, and the
formula on each vertex follows from \eqref{resol:evaluate}.
Thus every cycle of positive degree supported on $S$ bounds
in $X$, as does every zero-chain of sum zero. All chains under
consideration have finite support. Finally the image of addition
is $\sum_a V_a$, since every costalk is contained in the costalk
at each of its vertices.
\end{proof}

\section{The augmented complex}\label{resol:augmented}

Take the barycentric subdivision of the hyperplane subdivision
in Lemma~\ref{lem:subdivision} to remove inversions. On it put
\begin{equation}\label{resol:terms}
 C_i(Y,\s)=\bigoplus_{\dim a=i}\T_a^G(Y_\s)\otimes_\C\orline(a).
\end{equation}
Use the action on the coefficients and transport of orientations.

\begin{thm}\label{resol:complex}
For every smooth $G$-module $Y$, addition of the vertex
coefficients gives a functorial projective resolution in the
block of $\s$,
\begin{equation}\label{resol:sequence}
  0\longrightarrow C_{d_M}(Y,\s)\longrightarrow\cdots
       \longrightarrow C_0(Y,\s)\longrightarrow Y_\s
       \longrightarrow0 .
\end{equation}
When $d_M=0$ the only chain group is $C_0(Y,\s)$.
Each term is also projective in $\Rep(G)$.
\end{thm}
\begin{proof}
For exactness start with the original hyperplane subdivision.
The sign rule in Lemma~\ref{resol:chain} uses this arrangement
of entire hyperplanes. By \eqref{resol:images} and
Lemmas~\ref{resol:relations} and \ref{resol:chain}, the complex
is exact when augmented to the span of the costalks. This span
is $Y_\s$. Indeed, fix a chamber $C$. Every map from the
generator $\cind_{J_C}^G\lambda_C$ to $Y_\s$ takes the identity
copy into the costalk at any point of $C$, by
Theorem~\ref{rec:sum}. The translates of these images span
$Y_\s$ by Corollary~\ref{cor:generator}. Also by
Theorem~\ref{rec:sum}, only cells contained in the translates of
the closed chambers can contribute. This gives the bound $d_M$.

The subdivision map replaces each oriented cell by the sum of
its oriented pieces of the same dimension with the old coefficient.
It commutes with the boundary, since interior faces cancel
and the old face inclusions are unchanged. Filter both complexes
by the skeleta of the original subdivision. In filtration degree
$k$ the map on the associated quotients is the sum over old
$k$-cells $a$ of the subdivision maps for the pair
$(\ol a,\ol a\setminus a)$, tensored with $\T_a^G(Y_\s)$.
These maps identify the orientation lines in degree $k$ and
the other homology groups vanish. The filtration is finite, so
the subdivision map induces an isomorphism on homology. It respects
augmentation.

For $x\in a$ the stabilizer of $a$ is $K_x$, since $a$ is the
unique open cell through $x$ and there are no inversions.
Choosing representatives $a$ for the orbits on the set $\Sigma_i$
of $i$-cells and $x=x(a)\in a$, we obtain
\[
 C_i(Y,\s)\simeq
 \bigoplus_{a\in G\backslash\Sigma_i}
 \cind_{K_x}^G\bigl(\T_x^G(Y_\s)\otimes_\C\orline(a)\bigr).
\]
As $K_x$ acts trivially on $\orline(a)$, the inducing module
is a direct sum of members of $\cS_x^\s$ by \eqref{resol:images}.
Their compact inductions are projective in $\Rep(G)$ by compact
reciprocity and semisimplicity, and lie in the block by
Proposition~\ref{rec:typical}. This holds also
for direct sums. All maps in \eqref{resol:sequence} are natural
and equivariant. The choices in Lemma~\ref{resol:chain} enter
only the proof of exactness.
\end{proof}

\subsection{Fixing a central character}

Write $Z=Z(G)$ and let $\Rep_\omega(G)$ denote the category of
smooth representations on which $Z$ acts through the smooth
character $\omega$. The assignment $Y\mapsto Y_\s$ preserves
this category. The group $K_x$, its selected classes and the
projector $p_x^\s$ depend only on $\bar x\in\cB_G$. The segment
identities descend as well, by lifting segments with constant
central coordinate.

\begin{cor}\label{resol:central}
For $Y\in\Rep_\omega(G)$ the augmented complex of the descended
terminal cosheaf of $Y_\s$ on $\cB_G$ is a projective resolution
in $\Rep_\omega(G)$, of length at most $d_M-d_G$. Its terms lie
in the block of $\s$.
\end{cor}
\begin{proof}
On the reduced building use the subdivision of
\cite[Proposition~1.6.2]{YYsc}, then remove inversions. Cell
constancy and the face relations before this last subdivision
follow as in Lemma~\ref{resol:relations}, since the terminal
projectors on irreducibles are already constant there.
Lemma~\ref{resol:chain} and the subdivision argument give
exactness, with the same span of coefficients. By
\eqref{rec:formula} the support is contained in the projection
of $G\Pi$, of dimension $d_M-d_G$. Indeed $G\Pi$ is the inverse
image of that projection and has dimension $d_M$ by
Theorem~\ref{local:support}.

The stabilizer of the cell through $\bar x$ is now
$F_x^G=G_{[\bar x]}$, compact modulo $Z$. Its coefficient space
is projective for $F_x^G$ with central character $\omega$.
Indeed, to lift an equivariant map through an epimorphism,
average any linear lift over $F_x^G/Z$. The central actions
cancel on maps, and evaluation at each vector gives a locally
constant integrand. Compact induction preserves the central
action and gives projectives by reciprocity. The projection
of each such induction onto the complementary Bernstein summand
is zero, since its inducing space contains only the $K_x$-classes
in \eqref{resol:images} and these are absent from that summand.
\end{proof}

For a supercuspidal $\pi$ the reduced complex has only degree
zero and gives the compact induction of \cite[Theorem~1.1.2]{YYsc}.
On the enlarged building each point of the canonical orbit has
instead a whole central flat above it, with a constant coefficient
space. Its cellular chains account for the extra degrees.

\section{The length for an irreducible representation}\label{resol:length}

\begin{thm}\label{resol:sharp}
For every irreducible $\pi$ in the block of $\s$, with central
character $\omega$, one has
\[
        \pd_{\Rep(G)}\pi=d_M,\qquad
        \pd_{\Rep_\omega(G)}\pi=d_M-d_G .
\]
\end{thm}
\begin{proof}
The upper bounds follow from Theorem~\ref{resol:complex} and
Corollary~\ref{resol:central}. For the lower bounds put
$(Z_0,W)=(1,0)$ or $(Z,\avec_G)$, respectively. In both $G$
and $M$ prescribe only the action $\omega|_{Z_0}$ of $Z_0$.

Choose a parabolic $P$ with Levi $M$ such that
$V=r_P^G\pi$ has a supercuspidal quotient, as in the proof of
Theorem~\ref{local:support}. The normalized Jacquet functor
is exact and preserves projectives by adjunction to exact
parabolic induction \cite[Proposition~2.3(a),(b)]{BZ}. These functors
respect the prescribed central action since $\delta_P|_{Z_0}=1$.

Choose cocharacters of $\bA_M$ whose images form a basis of
$\avec_M/W$. Their values at $\varpi_F$ generate a free abelian
subgroup $\Xi\subseteq A_M$ of rank $l=\dim(\avec_M/W)$.
For every compact open $B\subseteq M$ we have $\Xi\cap Z_0B=1$.
Indeed $\nu_M$ modulo $W$ is injective on $\Xi$ and kills $B$
and $Z_0$. To check the last assertion when $Z_0=Z$, for $z\in Z$
choose $n>0$ and $a\in A_G$ with $\nu_G(z^n)=\nu_G(a)$, using
\S\ref{sec:fixers}. Then $z^na^{-1}$ belongs to the compact
kernel of $\nu_G$ on $Z$, so $n\nu_M(z)=\nu_M(a)\in\avec_G$.

Restriction to $\Xi$ takes projectives of the indicated category
for $M$ to projective $\C[\Xi]$-modules. To see this take
compact open subgroups $B$ small enough that $\omega$ is
trivial on $Z_0\cap B$. Extend $\omega|_{Z_0}$ trivially over
$B$ and compactly induce from $Z_0B$ to $M$. The resulting
modules generate, since every vector is fixed by some such $B$.
Since $\Xi$ is central in $M$, the stabilizer in $\Xi$ of
each coset in $M/Z_0B$ is $\Xi\cap Z_0B=1$. On each orbit choose
a nonzero vector in one inducing fiber. Its translates give a
basis for the sum of the fibers in that orbit, which is therefore
free over $\C[\Xi]$. Any projective is a direct summand
of a direct sum of these generators, proving the claim.

\needspace{21\baselineskip}
The nonzero module $V$ is admissible by
\cite[Theorem~2.5 and Proposition~2.3(e)]{BZ}. Take a nonzero
space of compact open fixed vectors in it. This finite-dimensional
space is $\Xi$-stable, so it contains a common eigenvector of
character $\chi$. For a basis $t_1,\ldots,t_l$ of $\Xi$, the
Koszul resolution of $\C_\chi$ over the Laurent polynomial ring
$\C[\Xi]$ uses the regular sequence $t_i-\chi(t_i)$. Indeed
each successive quotient is the Laurent polynomial ring in the
remaining variables. After tensoring with $V$ its top homology is
\[
  \Tor_l^{\C[\Xi]}(\C_\chi,V)
    \simeq \{v\in V:t_i v=\chi(t_i)v\text{ for all }i\}\ne0 .
\]
For $l=0$ this space is all of $V$. A shorter projective
resolution of $\pi$ would yield one of $V$ over $\C[\Xi]$
of length less than $l$, a contradiction.
\end{proof}

This proves the resolution assertion of the introduction.
In particular the block has global dimension $d_M$, since
\eqref{resol:sequence} applies to every object and the Bernstein
decomposition preserves projective dimension on the block.
The optimality concerns the length. We make no minimality assertion
about the individual differentials.
\appendix
\chapter{Jacquet projection at an arbitrary level}\label{ch:levels}

We prove the image and support formulas of Theorem~\ref{app:image}
at every level. The lifting in Proposition~\ref{rec:all} already
applies to every positive filtration group. What changes with the
level is the test for selection. At level zero we lifted an
irreducible representation of $M_{x_M,0+}$ to $G_{x,0+}$.
At level $s>0$ we lift a class of $M_{x_M,s+}$ to a class
of $G_{x,s+}$. It is the orbit of the latter class under
$G_{x,0+}$ that enters the admission test. We do not require
a representation of $G_{x,0+}$ above this class to be pure.

\section{The orbit at a strict cut}\label{app:orbit}

Fix $s\ge0$ and $x\in\BB(G)$. Put $N=G_{x,0+}$ and $H=G_{x,s+}$.
For $T\in\Irr H$ choose $\tau\in\Irr N$ over $T$, for instance
an irreducible constituent of $\Ind_H^N T$. For $t>s$ set
\[
             \Cdir_t^G(x,T;s)=\Cdir_t^G(x,\tau).
\]
This is well defined. Since $H$ is normal in $N$, the constituents
of $\tau|_H$ form the $N$-orbit of $T$, and $G_{x,t}\subseteq H$.
For a ray with radical $U$ the test is therefore
\[
 \tau^{G_{x,t}\cap U}\ne0
   \quad\Longleftrightarrow\quad
 ({}^nT)^{G_{x,t}\cap U}\ne0\quad\text{for some }n\in N .
\]
Different rays may require different members of the orbit.
Changing the ray within a germ merely permutes the tests on the
right. We call $T$ selected at $s$ if every
nonzero member of each of these cones has an admitted opposite.
The tests include the first interval just above $s$, where
$G_{x,t}=H$, and omit the cut $s$ itself.

For any smooth $Y$ put
\begin{equation}\label{app:costalk}
  E^G_{Y,x}(s)=\bigoplus_{T\ \mathrm{selected\ at}\ s}Y[T],
       \qquad S_Y^G(s)=\{x:E^G_{Y,x}(s)\ne0\}.
\end{equation}
For irreducible $Y$ this gives the pullback of the costalk at
level $s$ in \cite[\S1.6.2]{YYsc}. All the $H$-classes in a given
$N$-isotype have the same orbit, and any two $N$-classes sharing
an $H$-constituent determine the same orbit. Hence
\cite[Theorem~2.7.1]{YYsc} gives \eqref{app:costalk} on each
$N$-isotype. As in Proposition~\ref{local:extension}, after adding
the cuts $\psi(x)=s$ for the nonconstant candidate levels of
\S\ref{sec:generic}, this defines an exact functor on smooth modules
with values in equivariant cosheaves. In that argument the
two groups at the strict cut are contained in the two positive
groups used there, so the same compact group suffices. For
finitely many levels use a common subdivision. The inclusions as
$s$ increases follow on each $N$-isotype by removing tests.

\begin{lem}\label{app:average}
Suppose $x=\iota(x_M)$ and use the two signs for $P=MU$.
Put $H_M=H\cap M$ and let $T$ be the pure lift to $H$ of
$\theta\in\Irr H_M$. Take $\tau\in\Irr N$ over $T$ and
$\beta\in\Irr N_M$ over $\theta$, where $N_M=N\cap M$. For
$t>s$ write
\[
           Q=G_{x,t},\qquad M_t=M\cap Q .
\]
The $M_t$-constituents of $\tau^{Q^+}$ and of $\tau^{Q^-}$ are
the constituents of $\beta|_{M_t}$, ignoring multiplicities.
\end{lem}
\begin{proof}
We adapt the averaging argument of Lemma~\ref{local:product}.
Fix a copy of $T$ in $\tau$ and put $W=T^{H^-}$. This
space affords $\theta$ by purity. The average $e_{Q^+}$ is
injective on $W$, since $e_{H^+}e_{Q^+}=e_{H^+}$ and
$e_{H^+}$ is injective there by Lemma~\ref{lem:pure}. Thus
$\tau^{Q^+}$ contains every constituent of $\theta|_{M_t}$
and all their $N_M$-conjugates. These are exactly the
constituents of $\beta|_{M_t}$ by Clifford theory, since
$M_t\triangleleft N_M$ and $\theta$ occurs in $\beta|_{H_M}$.

We prove the reverse inclusion. As $N=N_MN^+N^-$,
the space $\tau^{Q^+}$ is spanned by the $N_M$-translates of
the images of
\[
       W\longrightarrow\tau^{Q^+},\qquad
       w\longmapsto e_{Q^+}\tau(ab)w,\qquad
       a\in N^+,\ b\in N^- .
\]
Indeed $W$ generates $\tau$ under $N$, and $N_M$ normalizes
$Q^+$. These maps are $M_t$-linear. Indeed for $m\in M_t$ we can
write $ma=q_+am$ and $mb=bq_-m$ with $q_\pm\in Q^\pm$, since
$Q$ is normal in $N$ and $M$ normalizes the two radicals. Thus
for $w\in W$,
\[
 \tau(m)e_{Q^+}\tau(ab)w
 =e_{Q^+}\tau(q_+abq_-)\tau(m)w
 =e_{Q^+}\tau(ab)\tau(m)w ,
\]
since $\tau(m)w\in W$ is fixed by $H^-\supseteq Q^-$.
All constituents of these images therefore occur in
$\theta|_{M_t}$, and passing to the translates gives the
required inclusion.
Interchange the two signs for the other assertion.
\end{proof}

\begin{prop}\label{app:transfer}
In Lemma~\ref{app:average}, $T$ is selected at $s$ if and only
if $\theta$ is selected at $s$. In this case
\[
 \dim\Cdir_t^G(x,T;s)=d_M-d_G+\dim\Cdir_t^M(x_M,\theta;s)
                                    \qquad(t>s).
\]
\end{prop}
\begin{proof}
The central directions are admitted at every $t>s$, by purity
of $T$ and independence of the parabolic in Lemma~\ref{lem:pure}.
Lemma~\ref{app:average} gives exactly the constituent equality
used in \eqref{local:test}, now for $\tau,\beta$ and $t>s$.
The rest of Lemma~\ref{local:product} is geometric and applies
unchanged. For descent apply the proof of
Theorem~\ref{local:transfer} to $\tau$ at each $t>s$.
Indeed, selection at $s$ gives opposition at every $u\ge t$,
precisely the hypothesis of \cite[Corollary~2.9.4]{YYsc}
for the common sphere at $t$.

For ascent a largest failing cut $t$ would satisfy $t>s$.
Opposition above $t$ gives convexity at $t$ by
\eqref{local:convex}. A full-dimensional plane in the Levi cone
at $t$ exists by local recognition for $\beta$ at $s$. The
addition of the central directions in the proof of
Theorem~\ref{local:transfer} gives a full-dimensional plane in
the ambient cone at $t$. Take $s\le u<t$ with
$G_{x,t'}=G_{x,t}$ for $u<t'\le t$. Local recognition for $\tau$
at $u$ now contradicts failure at $t$. Convexity and the local
product give the dimension equality.
\end{proof}

\needspace{29\baselineskip}
\section{The image and the support}\label{app:support}

\begin{thm}\label{app:image}
Let $j$ be the composite $Y\to r_P^G Y\twoheadrightarrow W'$
for a smooth $Y$ and any $M$-quotient $W'$. At every $s\ge0$ we have
\[
                  j(E^G_{Y,x}(s))= E^M_{W',q_P(x)}(s).
\]
For each $s$ these maps give an epimorphism of cosheaves with
the twist of \eqref{local:quotient}. For $s\le s'$ the two
epimorphisms commute with the inclusions on a common subdivision. For $\pi$ irreducible of inertial support
$[M,\rho]_G$ we have, in the enlarged buildings,
\[
                   S_\pi^G(s)=G\,\iota(S_\rho^M(s)).
\]
\end{thm}
\begin{proof}
Work first over $\BB(M)$. Take an irreducible $N$-summand
of class $\tau$ in the source costalk with nonzero image.
Fix $t>s$ so close to $s$ that $G_{x,t}=H$.
For $M\ne G$ the direction of $P$ is admitted at $t$,
since $j$ is unchanged by averaging over $H^+$. Choose an
admitted opposite at this cut and move it to the specified
opposite by $U\cap G_{x,0}$, transporting the summand as
well. This preserves its Jacquet image by $U$-invariance and
selection at $s$ by equivariance at $x$. For $M=G$ omit this step.

After transport both signed fixed spaces for $H$ are
nonzero. Apply the test following \cite[Lemma~1.3.4]{YYsc}
to $H\triangleleft N$ to obtain a pure $H$-constituent $T$
in this summand. For $M=G$ take any constituent. Its label
$\theta$ is selected at $s$ by Proposition~\ref{app:transfer}.
We do not need $j$ to be nonzero on that particular copy of
$T$. By Lemma~\ref{app:average} at this same $t$, every
$H_M$-constituent of the $H^+$-fixed space belongs to the
$N_M$-orbit of $\theta$. All are selected at $s$. Since that
fixed space has the same image as the summand, this proves the
inclusion in the target.

Conversely let $\theta$ be any selected $H_M$-class in the
target. Its pure lift $T$ to $H$ is selected at $s$ by
Proposition~\ref{app:transfer}. Apply \eqref{local:isotype}
with $Q=H$ in the generality of Proposition~\ref{rec:all}.
It gives $j(Y[T])=W'[\theta]$.
Retraction and compatibility with the incidence maps follow
as in Theorem~\ref{local:image}. Compatibility in $s$ holds
because the map on vectors is always $j$.

Choose a parabolic and a supercuspidal Jacquet quotient of $\pi$
equal to an unramified twist of $\rho$. Its costalks in
\eqref{app:costalk} are unchanged by twisting. Surjectivity
over the Levi building gives one inclusion of supports. For
the other, some translate of each nonzero costalk has nonzero
image in the quotient. Move the point of that translate into
the Levi building by $U$ and apply the inclusion just proved.
\end{proof}
\bookmarksetup{startatroot}

\par\bigskip
\noindent\begin{minipage}{\linewidth}
\small\raggedright
\textsc{Jiu-Kang Yu}\par
Hetao Institute of Mathematics and Interdisciplinary Sciences,
Shenzhen, P.~R.~China.\par
\emph{E-mail:} \href{mailto:jiukangyu@himis-sz.cn}{\texttt{jiukangyu@himis-sz.cn}}\par
\medskip
\textsc{Jun Yu}\par
School of Mathematical Sciences and Beijing International Center for
Mathematical Research, Peking University, No.~5 Yiheyuan Road,
Beijing 100871, China.\par
\emph{E-mail:} \href{mailto:junyu@bicmr.pku.edu.cn}{\texttt{junyu@bicmr.pku.edu.cn}}
\end{minipage}
\end{document}